\documentclass[11pt]{article}

\usepackage[english]{babel}
\usepackage[letterpaper,top=2.5cm,bottom=2.5cm,left=2.5cm,right=2.5cm]{geometry}
\usepackage[backend=bibtex,style=ieee]{biblatex}
\usepackage{amsmath}
\usepackage{amssymb}
\usepackage{amsthm}
\usepackage{mathabx}
\usepackage{palatino}

\usepackage{graphicx}
\graphicspath{{images/}}

\usepackage[inkscapeformat=pdf,inkscape=false]{svg}
\svgpath{{images/}}
\usepackage{caption}
\usepackage{subcaption}
\usepackage{tabularx}
\usepackage[ruled]{algorithm2e}
\usepackage{bold-extra}
\usepackage{verbatim}
\usepackage{tikz}
\usepackage{textcomp}
\usepackage{dashrule}
\usepackage{xcolor}
\usepackage{listings}
\definecolor{codegreen}{rgb}{0,0.6,0}
\definecolor{codegray}{rgb}{0.5,0.5,0.5}
\definecolor{codepurple}{rgb}{0.58,0,0.82}
\definecolor{backcolour}{rgb}{0.95,0.95,0.92}
\lstdefinestyle{mystyle}{
    backgroundcolor=\color{backcolour},
    commentstyle=\color{codegreen},
    keywordstyle=\color{magenta},
    numberstyle=\tiny\color{codegray},
    stringstyle=\color{codepurple},
    basicstyle=\ttfamily\footnotesize,
    breakatwhitespace=false,
    breaklines=true,
    captionpos=b,
    keepspaces=true,
    numbersep=5pt,
    showspaces=false,
    showstringspaces=false,
    showtabs=false,
    tabsize=2
}
\usepackage{hyperref}
\hypersetup{colorlinks=true, urlcolor=blue, linkcolor=blue, citecolor=blue}

\newenvironment{linenomath}{}{}

\newcommand{\mathR}{\mathbb{R}}

\newcommand{\inprod}[3]{\left< #1, #2 \right>_{#3}}

\title{Dynamical Low-Rank Approximation of the Non-Linear Vlasov--Poisson--Fokker--Planck Equation for Weakly Collisional Plasmas}

\author{
  Omar Malik\thanks{Corresponding author. Email: \href{mailto:omar.malik@rub.de}{omar.malik@rub.de}}
  \qquad
  Katharina Kormann\thanks{Email: \href{mailto:k.kormann@rub.de}{k.kormann@rub.de}}
  \\[1ex]
  \small Ruhr University Bochum, Department of Mathematics, Numerical Mathematics,\\
  \small Universit\"atsstra\ss e 150, 44801 Bochum, Germany
}

\date{}

\begin{document}

\maketitle

\begin{abstract}
High-dimensional problems have system sizes that increase exponentially with increasing resolution, such that resolutions in practical applications give rise to systems with exorbitant storage costs.
An example of such a system is that of a collisional plasma described by the kinetic, non-linear Vlasov--Poisson--Fokker--Planck (VPFP) equation in the Rosenbluth form, where the phase space consists of position and velocity.
Given $N_x$ and $N_v$ degrees of freedom along each of the $d_{\mathbf{x}}$ and $d_{\mathbf{v}}$ dimensions in position and velocity, respectively, the highest computational cost in solving the VPFP equation is due to evaluating the collision term, which is expressed as a convolution in velocity space, growing as $\mathcal{O}(N_x^{d_{\mathbf{x}}}N_v^{2d_{\mathbf{v}}})$ for a naive evaluation. 
We solve the 3D3V VPFP equation ($d_{\mathbf{x}} = d_{\mathbf{v}} = 3$) using dynamical low-rank approximation (DLRA), where the starting high-dimensional problem is projected into several lower-dimensional problems, the size of each of which is subject to the system rank $r$.
These lower-dimensional problems can then be solved using standard methods.
Several aspects are addressed to ensure the scalability of our method.
For example, the Rosenbluth form of the collision term admits efficient evaluation via solving auxiliary Poisson equations in velocity space.
Moreover, local basis functions are employed in velocity space, allowing for sparse tensor calculations, where the number of non-zero elements is a function of the parameter $k$.
Our scheme reduces the computational bottleneck to $\mathcal{O}(N_v^{d_{\mathbf{v}}}(r^3 + k^{d_{\mathbf{v}}} r^2) + N_x^{d_{\mathbf{x}}} r^3)$, where $k,r \ll \min\{N_x^{d_{\mathbf{x}}},N_v^{d_{\mathbf{v}}}\}$, and can be applied to problems with general boundary conditions.
We conclude with numerical experiments for classical benchmarks in plasma physics.
\end{abstract}


\section{Introduction} \label{sec:Introduction}
Consider a two-species plasma system that consists of a large number of charged particles, which belong to either species $\mathsf{s}_1$ or $\mathsf{s}_2$, and suppose the number of particles of species $\mathsf{s}_1$ and that of species $\mathsf{s}_2$ are equal.
Furthermore, let the particles interact with each other via electric forces in the absence of magnetic fields, and let the particles continually undergo pairwise collisions with each other, including both intra- and inter-species collisions.
Assume also that the plasma is dilute and that the particles only engage in Markovian, grazing collisions. (Grazing collisions result in small scattering angles.)
Typical plasmas satisfy these conditions and can consequently be modelled by the following two-particle kinetic equation:
\begin{equation} \label{eq:2-particle_coulomb}
\begin{split}
    \partial_t f^{\mu}(\mathbf{x},\mathbf{v},t) & + \mathbf{v} \cdot \nabla_{\mathbf{x}} f^{\mu}(\mathbf{x},\mathbf{v},t) + \frac{\kappa_{\mu}}{m_{\mu}} \left( \sum_{\nu} \kappa_{\nu} \mathbf{E}^{\nu}(\mathbf{x},t) \right) \cdot \nabla_{\mathbf{v}} f^{\mu}(\mathbf{x},\mathbf{v},t) = \sum_{\nu} C^{\mu \nu}[f^{\mu},f^{\nu}](\mathbf{x},\mathbf{v},t), \\
    \mathbf{E}^{\nu}(\mathbf{x},t) &= -\nabla_{\mathbf{x}} u^{\nu}(\mathbf{x},t), \quad -\Delta_{\mathbf{x}} u^{\nu}(\mathbf{x},t) = \int_{\Omega_{\mathbf{v}}} f^{\nu}(\mathbf{x},\mathbf{v},t) d\mathbf{v},
\end{split}
\end{equation}
where $\mu,\nu = \mathsf{s}_1,\mathsf{s}_2$ and $\mathsf{s}_1$ ($\mathsf{s}_2$) denotes a particle belonging to species $\mathsf{s}_1$ ($\mathsf{s}_2$); $\kappa_{\mu}$ and $m_{\mu}$ denote the charge and mass of particle $\mu$, respectively;
$f^{\mu}(\mathbf{x},\mathbf{v},t) \in \mathR$ denotes the distribution function of particle $\mu$ with $\mathbf{x} \in\Omega_{\mathbf{x}} \subset \mathR^{d_{\mathbf{x}}}$, $\mathbf{v} \in\Omega_{\mathbf{v}} \subset \mathR^{d_{\mathbf{v}}}$, and $t \in [0,t^{*}]$; and $\mathbf{E}^{\nu}(\mathbf{x}) \in \mathR^{d_{\mathbf{x}}}$ describes the average electric field at $\mathbf{x}$ exerted by particle $\nu$.
Note that $\mathbf{E}^{\nu}$ is expressed as the gradient of the average potential $u^{\nu}$ with respect to $\mathbf{x}$, where $u^{\nu}$ is the solution to a Poisson equation in $\mathbf{x}$ with right-hand side dependent on $f^{\nu}$.
The term $C^{\mu \nu}[f^{\mu},f^{\nu}]$ describes the effect of collisions between particles $\mu$ and $\nu$, where the collisionless case $C^{\mu \nu} = 0$ yields the Vlasov--Poisson equation. The most fundamental collision model in plasma physics is the Landau collision term \cite{Landau1936}, which can be cast into an equivalent Fokker--Planck (FP) form \cite{Balescu1997,Pert2021}:
\begin{equation} \label{eq:fokker-planck_term}
	C^{\mu \nu}[f^{\mu},f^{\nu}](\mathbf{x},\mathbf{v},t) = B^{\text{FP}}_{\mu \nu} \nabla_{\mathbf{v}} \cdot \left[\left(1 + \frac{m_{\mu}}{m_{\nu}}\right) f^{\mu}(\mathbf{x},\mathbf{v},t) \nabla_{\mathbf{v}} \varphi^{\nu}(\mathbf{x},\mathbf{v},t) - \nabla_{\mathbf{v}} \cdot \big(f^{\mu}(\mathbf{x},\mathbf{v},t) H_{\mathbf{v}}\psi^{\nu}(\mathbf{x},\mathbf{v},t)\big) \right],
\end{equation}
where $B^{\text{FP}}_{\mu \nu} = 4\pi \kappa_{\mu}^2\kappa_{\nu}^2 \ln \Lambda_{\mu \nu}/ m_{\mu}^2$ with $\ln \Lambda_{\mu \nu}$ denoting a cut-off parameter for grazing collisions, $\nabla_{\mathbf{v}}$ and $H_{\mathbf{v}}$ denote the gradient and Hessian with respect to $\mathbf{v}$, respectively.
Note that $\nabla_{\mathbf{v}} \varphi^{\nu}$ and $H_{\mathbf{v}} \psi^{\nu}$ describe a drift vector and a diffusion matrix, respectively.
The quantities $\varphi^{\nu}$ and $\psi^{\nu}$ are known as the Rosenbluth potentials and are defined as convolutions of $f^{\nu}$ on $\Omega_{\mathbf{v}}$ \cite{Rosenbluth1957}:
\begin{equation} \label{eq:rosenbluths_convols}
	\varphi^{\nu}(\mathbf{x},\mathbf{v},t) = - \int_{\Omega_{\mathbf{v}}} \frac{1}{|\mathbf{v}-\mathbf{v}'|}f^{\nu}(\mathbf{x},\mathbf{v}',t)d\mathbf{v}', \quad
	\psi^{\nu}(\mathbf{x},\mathbf{v},t) = - \frac{1}{2} \int_{\Omega_{\mathbf{v}}} |\mathbf{v}-\mathbf{v}'|f^{\nu}(\mathbf{x},\mathbf{v}',t)d\mathbf{v}'.
\end{equation}
Simpler, more tractable FP models for plasmas have been proposed, some of which were derived from \eqref{eq:fokker-planck_term}, such as \cite{hirschman1976,Francisquez2020,Ulbl2023}, while others are ad-hoc models defined by introduced parameters such as the collision frequency, see e.g: \cite{LenardBernstein1958,Dougherty1964}.
These models are valid only under additional assumptions which have not been made in the development of \eqref{eq:fokker-planck_term}.
For example, consider a single-species system with $n$ particles and reference scale $v_{r}$ in $\mathbf{v}$, for which the distribution function $f$ is of order $f_r := n/v_r^3$.
Dimensional analysis reveals that the FP collision term \eqref{eq:fokker-planck_term} is of order $f_r^2$, whereas those in \cite{LenardBernstein1958,Dougherty1964} are of order $f_r$, which is due to the assumption that the introduced parameter in those models (the collision frequency) is independent of $f$.

In this work, we consider systems that are three-dimensional (3D) in both $\mathbf{x}$ and $\mathbf{v}$, i.e: $d_{\mathbf{x}} = d_{\mathbf{v}} = 3$. 
Following from the definition of the Green's function of the Poisson equation in 3D, it can be immediately seen that $\varphi^{\nu}$ satisfies a Poisson equation in velocity space with a right-hand side dependent on $f^{\nu}$.
Furthermore, the identity $\Delta_{\mathbf{v}} |\mathbf{v}| = 2/|\mathbf{v}|$ implies that $\psi^{\nu}$ satisfies a Poisson equation with a right-hand side dependent on $\varphi^{\nu}$.
Thus, we have:
\begin{equation} \label{eq:rosenbluths}
 	\Delta_{\mathbf{v}} \varphi^{\nu}(\mathbf{x},\mathbf{v},t) = 4 \pi f^{\nu}(\mathbf{x},\mathbf{v},t), \quad \Delta_{\mathbf{v}} \psi^{\nu}(\mathbf{x},\mathbf{v},t) = \varphi^{\nu}(\mathbf{x},\mathbf{v},t),
\end{equation}
where $\Delta_{\mathbf{v}}$ denotes the Laplacian operator with respect to $\mathbf{v}$.
(Note that the left-hand sides in \eqref{eq:rosenbluths} have positive signs, whereas the left-hand side of the $\mathbf{x}$-space Poisson equation in \eqref{eq:2-particle_coulomb} has a negative sign.)
By utilizing the Poisson equation for $\psi$ in \eqref{eq:rosenbluths}, the highest derivative order in the term $\nabla_{\mathbf{v}} \cdot (f H_{\mathbf{v}} \psi)$ in \eqref{eq:fokker-planck_term} can be reduced by one.
Consequently, \eqref{eq:fokker-planck_term} can be rewritten as:
\begin{equation} \label{eq:fokker-planck_strong2}
	C^{\mu \nu}[f^{\mu},f^{\nu}](\mathbf{x},\mathbf{v},t) = B^{\text{FP}}_{\mu \nu} \nabla_{\mathbf{v}} \cdot \left[ \frac{m_{\mu}}{m_{\nu}} f^{\mu}(\mathbf{x},\mathbf{v},t) \nabla_{\mathbf{v}} \varphi^{\nu} (\mathbf{x},\mathbf{v},t) - H_{\mathbf{v}} \psi^{\nu}(\mathbf{x},\mathbf{v},t) \nabla_{\mathbf{v}} f^{\mu}(\mathbf{x},\mathbf{v},t) \right].
\end{equation}
Also, we remark that one can take the Laplacian of the left Poisson equation in \eqref{eq:rosenbluths} to derive a biharmonic equation for $\psi^{\nu}$ with a right-hand side dependent on $f^{\nu}$; we do not consider this approach here.

In three dimensions, it is known that the solution of a time-dependent space-independent system with a right-hand side given by the collision term $C$ converges towards an equilibrium state given by a Gaussian $\phi (\mathbf{v}) = (\frac{\gamma}{\pi})^{\frac{3}{2}} \exp{(-\gamma |\mathbf{v}|^2)}$ with real parameter $\gamma \in \mathR$, which satisfies $C^{\mu \mu}[\phi,\phi] = 0$.
For $f^{\mu} = \phi$, the corresponding Rosenbluth potentials are given by \cite{HIRVIJOKI2015}:
\begin{equation} \label{eq:rosbluth_equil}
\begin{split}
	\varphi(\mathbf{v}) &= -\frac{\sqrt{\gamma}}{4\pi} \Phi_0(\sqrt{\gamma}\mathbf{v}), \quad
	\psi(\mathbf{v}) = -\frac{1}{8\pi\sqrt{\gamma}} \Psi_0(\sqrt{\gamma}\mathbf{v}), \\
	\Phi_0(\mathbf{s}) &= \frac{\mathrm{erf}(|\mathbf{s}|)}{|\mathbf{s}|}, \quad \Psi_0(\mathbf{s}) = \left(|\mathbf{s}| + \frac{1}{2|\mathbf{s}|}\right)\mathrm{erf}(|\mathbf{s}|) + \frac{1}{\sqrt{\pi}}\exp(-|\mathbf{s}|^2),
\end{split}
\end{equation}
where $\mathbf{s} \in \mathR^{d}, \Phi_0(\mathbf{s}) \in \mathR, \Psi_0(\mathbf{s}) \in \mathR$ and $\mathrm{erf}(x) \in \mathR$ with $x \in \mathR$ denotes the error function.
Since the collision term drives the space-independent system to a Gaussian, the Rosenbluth potentials $\varphi$ and $\psi$ approach \eqref{eq:rosbluth_equil} as $f$ approaches $\phi$.
On the other hand, for a space-dependent system described by a given initial value $f_0(\mathbf{x},\mathbf{v})$, the corresponding equilibrium state $f_{\mathrm{eq}}(\mathbf{x},\mathbf{v})$ is given by:
\begin{equation} \label{eq:equilibrium_state}
\begin{split}
	& \hspace{3.5cm} f_{\mathrm{eq}}(\mathbf{x},\mathbf{v}) = \rho(\mathbf{x}) \left( \frac{m}{2\pi T(\mathbf{x})} \right)^{\frac{3}{2}} \exp{\left( - \frac{m|\mathbf{v} - \mathbf{u}(\mathbf{x})|^2}{2T(\mathbf{x})} \right)}, \\
	& \rho(\mathbf{x}) = \int_{\Omega_{\mathbf{v}}} f_0(\mathbf{x},\mathbf{v}) d\mathbf{v}, \quad \mathbf{u}(\mathbf{x}) = \frac{1}{\rho(\mathbf{x})} \int_{\Omega_{\mathbf{v}}} \mathbf{v} f_0(\mathbf{x},\mathbf{v}) d\mathbf{v}, \quad T(\mathbf{x}) = \frac{1}{3\rho(\mathbf{x})} \int_{\Omega_{\mathbf{v}}} |\mathbf{v}-\mathbf{u}(\mathbf{x})|^2 f_0(\mathbf{x},\mathbf{v}) d\mathbf{v},
\end{split}
\end{equation}
where $\rho (\mathbf{x}) \in \mathR$, $\mathbf{u} (\mathbf{x}) \in \mathR^3$, and $T(\mathbf{x}) \in \mathR$ denote the mass, mean velocity and mean temperature of the system, respectively, all of which are independent of $\mathbf{v}$: These quantities are also known as the zeroth, first, and second moments of the distribution function, respectively.
Note that \eqref{eq:equilibrium_state} takes on the form of a Gaussian $\phi (\mathbf{x},\mathbf{v}) \equiv \phi (\mathbf{x},\mathbf{v} - \mathbf{u}(\mathbf{x}))$, scaled by $\rho (\mathbf{x})$.
A simple change of variables in the integrals in \eqref{eq:fokker-planck_term} reveals that the equilibrium Rosenbluth potentials inherit analogous forms, which, together with \eqref{eq:equilibrium_state} for $\gamma \equiv \gamma(\mathbf{x}) = m/(2T(\mathbf{x}))$, confirms that $C^{\mu \mu}[f_{\mathrm{eq}},f_{\mathrm{eq}}] = 0$ holds for space-dependent systems as well.
Therefore, when developing numerical methods for models with the FP collision term \eqref{eq:fokker-planck_term}, one must ensure that the equilibrium Rosenbluth potentials \eqref{eq:rosbluth_equil} be correctly simulated.

In the rest of this work, we consider a full normalized Vlasov--Poisson--Fokker--Planck system for single-species collisions between particles of normalized charge $\kappa = -1$ and normalized mass $m = 1$ moving in a constant positively-charged background.
(Since we restrict ourselves to single-species collisions, we omit henceforth the particle superscripts in the rest of this work.)
For such a system, the VPFP equation takes the form:
\begin{equation}
    \begin{split} \label{eq:vlaspoisfokkplanck_normalized}
    \partial_t f(\mathbf{x},\mathbf{v},t) &+ \mathbf{v} \cdot \nabla_{\mathbf{x}} f(\mathbf{x},\mathbf{v},t) - \mathbf{E}(\mathbf{x},t) \cdot \nabla_{\mathbf{v}} f(\mathbf{x},\mathbf{v},t) = \frac{1}{\mathrm{Kn}} C[f,f](\mathbf{x},\mathbf{v},t), \\
    \mathbf{E}(\mathbf{x},t) &= -\nabla_{\mathbf{x}} u(\mathbf{x},t), \quad -\Delta_x u(\mathbf{x},t) = - \int_{\Omega_{\mathbf{v}}} f(\mathbf{x},\mathbf{v},t) d\mathbf{v} + 1, \\
    C[f,f](\mathbf{x},\mathbf{v},t) &= \nabla_{\mathbf{v}} \cdot \big[ f(\mathbf{x},\mathbf{v},t) \nabla_{\mathbf{v}} \varphi (\mathbf{x},\mathbf{v},t) - H_{\mathbf{v}} \psi (\mathbf{x},\mathbf{v},t) \nabla_{\mathbf{v}} f(\mathbf{x},\mathbf{v},t) \big], \\
	 \Delta_{\mathbf{v}} \varphi(\mathbf{x},\mathbf{v},t) &= 4 \pi f(\mathbf{x},\mathbf{v},t), \quad \Delta_{\mathbf{v}} \psi(\mathbf{x},\mathbf{v},t) = \varphi(\mathbf{x},\mathbf{v},t),
    \end{split}
\end{equation}
where $\mathrm{Kn}$ denotes the Knudsen number, which is normalized against the remaining terms of the equation.
We emphasise that, in the case of same-species collisions, the Rosenbluth potentials $\varphi$ and $\psi$ depend on the solution $f$.
Consequently, the corresponding collision term $C$ is non-linear and must be computed self-consistently, analogous to the average electric field $E$ in the Vlasov term.
When tackling the system \eqref{eq:vlaspoisfokkplanck_normalized}, one must take into account the relative magnitudes of the Vlasov and the Fokker--Planck terms.
For this purpose, the normalized Knudsen number $\mathrm{Kn}$ is used to determine the strength of the collision term in comparison to the Vlasov term.
We remark that the method proposed in this work extends itself straightforwardly to the multi-species system \eqref{eq:2-particle_coulomb}, whereby the collision terms $C^{\mu \nu}$ for $\nu \neq \mu$ would be linear and only $C^{\mu \mu}$ would be non-linear in the solution $f^{\mu}$.

The system \eqref{eq:vlaspoisfokkplanck_normalized} must be solved subject to prescribed boundary conditions (BCs).
We impose periodic BCs along each component of $\mathbf{x}$ on both the Vlasov and $\mathbf{x}$-space Poisson equations during the simulation time $t \in [0,t^{*}]$, where $t^{*}$ denotes the final time.
Concerning the $\mathbf{v}$-space BCs, we emphasise that the true $\mathbf{v}$-domain is $\Omega_{\mathbf{v}} = \mathR^{d_{\mathbf{v}}}$ and thus has no boundary.
However, for numerical simulations one must truncate the domain beyond a maximum cut-off parameter $v_{\mathrm{max}}$, which introduces an artificial boundary into the simulation.
In the rest of this work, we refer to this artificial boundary as the "boundary" in $\mathbf{v}$-space.
In $\mathbf{v}$-space, we follow \cite{HARDMAN2025} and impose for all $t \in [0,t^{*}]$ the natural BC on the Vlasov equation,
\begin{equation} \label{eq:fokker-planck_naturalbc}
	f(\mathbf{v},\cdot) \nabla_{\mathbf{v}} \varphi (\mathbf{v},\cdot) - H_{\mathbf{v}} \psi (\mathbf{v},\cdot) \nabla_{\mathbf{v}} f (\mathbf{v},\cdot) = 0, \quad \text{for all } \mathbf{v} \in\partial \Omega_{\mathbf{v}},
\end{equation}
which is justified by the vanishing property $f \xrightarrow{} 0$ as $|\mathbf{v}| \xrightarrow{} \infty$.
Alternatively, one may enforce the homogeneous Dirichlet boundary condition $f(\mathbf{v},\cdot) = 0$ on $\partial \Omega_{\mathbf{v}}$.
In either case, one must choose $v_{\mathrm{max}}$ large enough such that $f \approx 0$ on $\partial \Omega_{\mathbf{v}}$, otherwise the numerical scheme becomes unstable.
Regarding the BCs for the $\mathbf{v}$-space Poisson equations, we first consider the equilibrium Rosenbluth potentials in \eqref{eq:rosbluth_equil}, which suggests that $\varphi$ and $\psi$ at equilibrium asymptotically approach $-1/|\mathbf{v}|$ and $-|\mathbf{v}|/2$, respectively, as $|\mathbf{v}| \xrightarrow{} \infty$.
In particular, $\varphi$ does not decay to zero towards $\partial \Omega_{\mathbf{v}}$ as fast as $f$, whereas $\psi$ exhibits no decay to zero at all.
The non-vanishing behaviour of $\varphi$ and $\psi$ towards $\partial \Omega_{\mathbf{v}}$ at equilibrium suggests that their boundary values during the entire simulation are not known in advance, unlike $f$, and must be computed at each timestep.
Here we follow \cite{HARDMAN2025} and impose the following inhomogoneous Dirichlet BCs on the $\mathbf{v}$-space Poisson equations for all $t \in [0,t^{*}]$:
\begin{equation} \label{eq:poisson_inhombc}
\begin{split}
	\varphi(\mathbf{v},\cdot) &= -\int_{\Omega_{\mathbf{v}}} \frac{1}{|\mathbf{v}-\mathbf{v}'|} f(\mathbf{v}',\cdot)d\mathbf{v}' \quad \text{on } \partial \Omega_{\mathbf{v}}, \\
	\psi(\mathbf{v},\cdot) &= -\frac{1}{2} \int_{\Omega_{\mathbf{v}}} |\mathbf{v}-\mathbf{v}'| f(\mathbf{v}',\cdot)d\mathbf{v}' \quad \text{on } \partial \Omega_{\mathbf{v}},
\end{split}
\end{equation}
where we note that the boundary values are to be computed by carrying out convolutions of $f$ on $\partial \Omega_{\mathbf{v}}$.

Consider a discretisation with $N_x$ and $N_v$ degrees of freedom (DoFs) in each of the $d_{\mathbf{x}}$ and $d_{\mathbf{v}}$ dimensions of $\mathbf{x}$ and $\mathbf{v}$.
When simulating kinetic systems such as \eqref{eq:vlaspoisfokkplanck_normalized}, one has to deal with an exorbitant $\mathcal{O}(N_x^{d_{\mathbf{x}}}N_v^{d_{\mathbf{v}}})$ storage cost to store $f$, $\varphi$, and $\psi$: a phenomenon referred to as the curse of dimensionality.
To address this bottleneck for \eqref{eq:vlaspoisfokkplanck_normalized}, we apply the theory of dynamical low-rank approximation (DLRA).
Such a solution yields a low $\mathcal{O}(N_x^{d_{\mathbf{x}}}r + N_v^{d_{\mathbf{v}}}r^2)$ storage cost and in turn significantly reduces the computational cost of the simulation, provided that $r \ll N_x^{d_{\mathbf{x}}},N_v^{d_{\mathbf{v}}}$.
The first mathematical treatment of DLRA was published in \cite{Koch2007} and numerous DLRA integrators have also been developed: In this work we use the rank-adaptive Basis Update and Galerkin (BUG) integrator of \cite{CerutiLubich2022,Ceruti2022}.
Not only does this integrator demonstrate robustness in the presence of small singular values, which arise when the rank is overapproximated, it also allows the rank to evolve during the simulation using a prescribed tolerance, making it suitable for studying systems with complex dynamics such as \eqref{eq:vlaspoisfokkplanck_normalized}.

Related to this work are numerical methods for the Landau collision operator, which is an alternative, equivalent formulation of the Fokker--Planck collision operator without the Rosenbluth potentials.
These methods utilise fast Fourier spectral methods in $\mathbf{v}$-space to reduce the computational cost to $\mathcal{O}(N_v^{d_{\mathbf{v}}}\log N_v)$ operations \cite{pareschi2000,FILBET2002,Dimarco2015}.
A collocation method for the Fokker--Planck collision term using Gaussian basis functions was introduced in \cite{HIRVIJOKI2015}, which avoids numerical computations of the Rosenbluth potentials by expanding them using their equilibrium counterparts.
Additionally, a Galerkin finite element method for the non-linear FP collision term \eqref{eq:fokker-planck_term} was developed in \cite{HARDMAN2025}, on which we base our approach in this paper.
Also noteworthy are applications of DLRA to other hyperbolic systems, such as the Vlasov--Poisson \cite{Einkemmer2018,Uschmajew2024,Uschmajew2025}, the Boltzmann-BGK \cite{EINKEMMERHUYING2021}, radiation therapy \cite{KuschStammer2023}, and the non-linear Boltzmann \cite{HuWang2022,Einkemmer2025} equations.
For an exhaustive review over applications of DLRA to kinetic equations, the reader is referred to \cite{EINKEMMERKORMANN2025}.

As of writing this manuscript, no previous work concerning DLRA applied to the VPFP system with the FP collision term \eqref{eq:fokker-planck_term} has been published.
Instead, DLRA has been applied to simpler models that aim to approximate the Rosenbluth model.
In particular, the linearised FP collision term of \cite{LenardBernstein1958} term was employed in \cite{COUGHLIN2022,zhang2026}, where \cite{COUGHLIN2022} considers a Vlasov--Ampère instead of a Vlasov--Poisson system.
The authors in \cite{COUGHLIN2022,zhang2026} employed a fast Fourier spectral method with a dominant $\mathcal{O}(r N_v^{d_{\mathbf{v}}} \log N_v)$ computational cost and proposed asymptotic-preserving (AP) discretisation schemes for the linearised FP collision term together with implicit-explicit (IMEX) time integrators.
The AP property reproduces the fluid limit of the FP collision term as $\mathrm{Kn} \xrightarrow{} 0$, whereas IMEX integrators treat the increasing stiffness as $\mathrm{Kn} \xrightarrow{} 0$, which otherwise places a severe restriction on the size of the timesteps in simulations.
Furthermore, \cite{wang2026} applies DLRA with a tensor train ansatz to kinetic equations with the Dougherty collision term \cite{Dougherty1964}, in which the derivatives of the Rosenbluth potentials $\varphi$ and $\psi$ in \eqref{eq:fokker-planck_term} are replaced with quantities that depend on the first three moments of $f$, allowing it to qualitatively capture the non-linear features of \eqref{eq:fokker-planck_term}.
In \cite{wang2026}, the low-rank structure of the Dougherty collision term was exploited to realise an $\mathcal{O}(N_x N_v r^2)$ storage cost and an efficient implicit time integration scheme for stiff problems, enabling an overall computional cost of $\mathcal{O}(N_x N_v r^3)$.

The contribution of our work is as follows.
First of all, none of the previously cited works were carried out on systems that are 3D in both $\mathbf{x}$ and $\mathbf{v}$ ($d_{\mathbf{x}} = d_{\mathbf{v}} = 3$), whereas the numerical experiments for this manuscript were carried out using 3D3V code.
Secondly, we tackle the more general, Rosenbluth form of the FP collision term instead of simpler collision models, which are valid for a smaller range of physical systems.
Thirdly, our scheme is not restricted by uniformly-spaced DoFs and also utilises a local basis in $\mathbf{v}$, allowing an accurate simulation of discontinuities in the system.
In contrast, Fourier spectral methods (which have been employed in several related works) require uniformly-spaced DoFs and yield insofar accurate results as the systems permit smooth periodic extensions, whereas the periodic extensions of the Rosenbluth potentials possess discontinuous first derivatives at the (artificial) boundary due to their non-vanishing asymptotic behaviour.
Overall, our scheme requires $\mathcal{O}(N_v^{d_{\mathbf{v}}}(r^3 + k^{d_{\mathbf{v}}} r^2) + N_x^{d_{\mathbf{x}}} r^3)$ operations with $k,r \ll \min\{N_x^{d_{\mathbf{x}}},N_v^{d_{\mathbf{v}}}\}$, as will be shown in Section \ref{sec:L-equation_galerkin}.

This manuscript is structured as follows.
In Section \ref{sec:DLRA}, we introduce the idea behind dynamical low-rank approximation and apply it to the VPFP system.
Then, the discretisation in $\mathbf{x}$-space is briefly summarised in Section \ref{sec:discrete_x}, after which the main contribution of this work is presented in the $\mathbf{v}$-space discretisation in Section \ref{sec:discrete_v}, where high-performance considerations are emphasised.
We summarise the most significant computational costs in Section \ref{sec:costs_summary} before presenting the results of numerical experiments in Section \ref{sec:numerical_experiments}.
Finally, we conclude this manuscript in Section \ref{sec:conclusion}, wherein we also provide an outlook on possible extensions of this work.

\section{Dynamical low-rank approximation} \label{sec:DLRA}
In this section, we present the continuous formulation of DLRA as well as the low-rank ansatz for the distribution function $f$, whereupon we outline the steps of the DLRA integrator has been used in this work, known as the Basis Update and Galerkin integrator.
Before applying the integrator to the VPFP system, however, we take a brief look at evaluating the collision term $C[f,f]$ using a low-rank ansatz for $f$.

\subsection{Continuous DLRA and the low-rank ansatz} \label{sec:DLRA_continuous}
In this work, we consider a continuous formulation of DLRA, where the solution of the starting PDE is not discretised directly, in contrast to the original, discrete formulation in \cite{Koch2007}.
Consider a general PDE of the form:
\begin{equation} \label{eq:general_pde}
	\partial_t f(\mathbf{x},\mathbf{v},t) = F(f)(\mathbf{x},\mathbf{v},t),
\end{equation}
where $f$ is the solution and the right-hand side $F$ in general depends on $f$ in addition to $\mathbf{x}$,$\mathbf{v}$, and $t$.
We seek a solution $f : \Omega_{\mathbf{x}} \times \Omega_{\mathbf{v}} \times [0,t^{*}] \rightarrow{} \mathR$ that has the form similar to a Schmidt decomposition,
\begin{equation} \label{eq:f_lowrank}
f(\mathbf{x},\mathbf{v},t) = \sum_{i_1 = 1}^{r} \sum_{i_2 = 1}^{r} X_{i_1}(\mathbf{x},t) S_{i_1 i_2}(t) V_{i_2}(\mathbf{v},t),
\end{equation}
with the orthonomality conditions $\inprod{X_{i'}}{X_{i}}{\mathbf{x}} = \delta_{i' i}$ and $\inprod{V_{i'}}{V_{i}}{\mathbf{v}} = \delta_{i' i}$ for $X : \Omega_{\mathbf{x}} \times [0,t^{*}] \rightarrow{} \mathR^r$, $V : \Omega_{\mathbf{v}} \times [0,t^{*}] \rightarrow{} \mathR^r$, and $S: [0,t^{*}] \rightarrow{} \mathR^{r \times r}$.
Here we use the notation $\inprod{u}{w}{\mathbf{x}} = \int_{\Omega_{\mathbf{x}}} u(\mathbf{x}) w(\mathbf{x}) d\mathbf{x}$ and $\inprod{u}{w}{\mathbf{v}} = \int_{\Omega_{\mathbf{v}}} u(\mathbf{v}) w(\mathbf{v}) d\mathbf{v}$ for given functions $u$ and $w$.
Discretising each $X_{i_1}$ ($V_{i_2}$) in $\mathbf{x}$ ($\mathbf{v}$) using $N_x^{d_{\mathbf{x}}}$ ($N_v^{d_{\mathbf{v}}}$) degrees of freedom (DoFs) yields a matrix of size $N_x^{d_{\mathbf{x}}} \times r$ ($N_v^{d_{\mathbf{v}}} \times r$): The Schmidt-like decomposition \eqref{eq:f_lowrank} reduces then to an SVD-like decomposition.
Note that, in contrast to the true Schmidt decomposition and SVD, it is not required that $S$ be diagonal in DLRA.
We restrict ourselves to systems whose solutions can be well approximated by the ansatz \eqref{eq:f_lowrank} for $r \ll N_x^{d_{\mathbf{x}}},N_v^{d_{\mathbf{v}}}$.

In continuous DLRA, instead of \eqref{eq:general_pde}, one instead considers the following PDE:
\begin{equation} \label{eq:DLRA_projection}
\begin{split}
	\partial_t f(\mathbf{x},\mathbf{v},t) &= [P(f)F](\mathbf{x},\mathbf{v},t), \quad P(f)F = P_{\Bar{V}}F -  P_{\Bar{X}} P_{\Bar{V}}F + P_{\Bar{X}}F, \\
	[P_{\Bar{V}}F](\mathbf{x},\mathbf{v},t) &= \sum_{i = 1}^{r} \inprod{V_{i}}{F}{\mathbf{v}}V_{i}, \quad [P_{\Bar{X}}F](\mathbf{x},\mathbf{v},t) = \sum_{i=1}^{r} \inprod{X_{i}}{F}{\mathbf{x}} X_{i},
\end{split}
\end{equation}
where $P(f)$ is an orthogonal projector onto the tangent space of the low-rank manifold at $f$ and $P_{\Bar{V}} \equiv P_{\Bar{V}}(f)$ ($P_{\Bar{X}} \equiv P_{\Bar{X}}(f)$) is an orthogonal projector onto $\Bar{V} = \mathrm{span}\{V_i\}$ ($\Bar{X} = \mathrm{span}\{X_i\}$).
Note that the solution to \eqref{eq:DLRA_projection} is to be understood as a rank-$r$ approximation to the solution of \eqref{eq:general_pde}.
(We use the same symbol $f$ in both equations for the sake of brevity.)
We emphasise that $P_{\Bar{V}}$, $P_{\Bar{X}}$, and $P$ all depend on $f$ through its orthonormal factors $X_{i_1}$ and $V_{i_2}$ according to \eqref{eq:f_lowrank}; the projected PDE \eqref{eq:DLRA_projection} is necessarily non-linear, even when the starting PDE is not.

\subsection{The rank-adaptive BUG integrator} \label{sec:BUG_general}
From \eqref{eq:DLRA_projection}, along with imposing the gauge conditions $\inprod{X_{i'}}{\partial_t X_{i}}{\mathbf{x}} = 0$ and $\inprod{V_{i'}}{\partial_t V_{i}}{\mathbf{v}} = 0$ for all $t$, one can derive the rank-adaptive Basis Update and Galerkin (BUG) integrator from \cite{Ceruti2022}.
We outline the steps of rank-adaptive BUG applied to a general PDE of the form \eqref{eq:general_pde}.
Given the initial value $f(\mathbf{x},\mathbf{v},t_0)$ at timestep $t = t_0$, one seeks to compute $f(\mathbf{x},\mathbf{v},t_1)$ at $t = t_1$, where both solutions are expressed in terms of their respective low-rank factors $r_0$ and $r_1$:
\begin{linenomath}
\begin{equation*}
	f(\mathbf{x},\mathbf{v},t_0) = \sum_{i_1=1}^{r_0} \sum_{i_2=1}^{r_0} X_{i_1}^0(\mathbf{x}) S_{i_1 i_2}^0 V_{i_2}^0(\mathbf{v}), \quad f(\mathbf{x},\mathbf{v},t_1) = \sum_{i_1=1}^{r_1} \sum_{i_2=1}^{r_1} X_{i_1}^1(\mathbf{x}) S_{i_1 i_2}^1 V_{i_2}^1(\mathbf{v}).
\end{equation*}
\end{linenomath}
To this end, one first updates $X^0$ and $V^0$ by solving the following projected PDEs in $(\mathbf{x},t)$ and $(\mathbf{v},t)$ from time $t = t_0$ to $t = t_1$, respectively:
\begin{linenomath}
\begin{align}
	\partial_t K_{i'_2}(\mathbf{x},t) &= \inprod{V_{i'_2}^0}{F\left(\sum_{i_2} K_{i_2} V_{i_2}^0\right)}{\mathbf{v}}, \quad K_{i_2}(\mathbf{x},t) = \sum_{i_1} X_{i_1}(\mathbf{x},t) S_{i_1 i_2}(t), \label{eq:Kstep} \\
	\partial_t L_{i'_1}(\mathbf{v},t) &= \inprod{X_{i'_1}^0}{F\left(\sum_{i_1} X_{i_1}^0 L_{i_1} \right)}{\mathbf{x}}, \quad L_{i_1}(\mathbf{v},t) = \sum_{i_2} V_{i_1}(\mathbf{v},t) S_{i_1 i_2}(t), \label{eq:Lstep}
\end{align}
\end{linenomath}
where $i'_1,i'_2,i_1,i_2 = 1,\hdots,r_0$ and the respective initial values of \eqref{eq:Kstep} and \eqref{eq:Lstep} are given by $K_{i_2}(\mathbf{x},t_0) = \sum_{i_1} X_{i_1}^0(\mathbf{x}) S_{i_1 i_2}^0$, $L_{i_1}(\mathbf{v},t_0) = \sum_{i_2} S^0_{i_1 i_2} V_{i_2}^0(\mathbf{v})$.
The respective solutions of \eqref{eq:Kstep} and \eqref{eq:Lstep} at time $t = t_1$ are denoted as $K_{i_2}(\mathbf{x},t_1)$ and $L_{i_1}(\mathbf{v},t_1)$.
Then, one computes an orthonormal basis of each of the $2r_0$-dimensional subspaces that are spanned by these solutions and the respective old low-rank factors:
\begin{equation} \label{eq:thinQR}
\begin{split}
	\Hat{K}_{i'}(\mathbf{x}) &= \sum_{i=1}^{2r_0} \Hat{X}_{i}(\mathbf{x}) R_{i i'}, \quad \Hat{K}_{i'} =
	\begin{cases}
 		K_{i'}(\mathbf{x},t_1), & i'=1,\hdots,r_0, \\
 		X^0_{i'-r_0}(\mathbf{x}), & i'=r_0+1,\hdots,2r_0, 
 	\end{cases} \\
 	\Hat{L}_{i'}(\mathbf{v}) &= \sum_{i=1}^{2r_0} \Hat{V}_{i}(\mathbf{v}) R_{i i'}, \quad \Hat{L}_{i'} =
	\begin{cases}
 		L_{i'}(\mathbf{v},t_1), & i'=1,\hdots,r_0, \\
 		V^0_{i'-r_0}(\mathbf{v}), & i'=r_0+1,\hdots,2r_0, 
 	\end{cases}
\end{split}
\end{equation}
where $\Hat{X},\Hat{V} \in \mathR^{2r_0}$ are the updated counterparts to $X^0,V^0 \in \mathR^{r_0}$, respectively, and the square matrix $R \in \mathR^{2r_0 \times 2r_0}$ in both cases is discarded.
We emphasise that $\Hat{X}$ and $\Hat{V}$ are to be computed using thin QR decompositions, which admit an $\mathcal{O}(N_x^{d_{\mathbf{x}}} r_0^2)$ and $\mathcal{O}(N_v^{d_{\mathbf{v}}} r_0^2)$ computational cost, respectively.
Note also that the basis updates from $X^0$ and $V^0$ to $\Hat{X}$ and $\Hat{V}$ can be done in parallel.
With $\Hat{X}$ and $\Hat{V}$ at hand, one then updates $S^0$ by solving the following projected $2r_0 \times 2r_0$ matrix ODE:
\begin{equation}
	\partial_t S_{i'_1 i'_2}(t) = \inprod{\Hat{X}_{i'_1} \Hat{V}_{i'_2}}{F\left(\sum_{i_1,i_2} \Hat{X}_{i_1} S_{i_1 i_2} \Hat{V}_{i_2}\right)}{x,v}, \label{eq:Sstep}
\end{equation}
where $i'_1,i'_2,i_1,i_2 = 1,\hdots,2r_0$ and the initial value of \eqref{eq:Sstep} is given by $S_{i_1 i_2}(t_0) = \sum_{j_1,j_2} M_{i_1 j_1} S_{j_1 j_2}^0 N_{i_2 j_2}$ with $M_{i_1 j_1} = \big< \Hat{X}_{i_1}, X_{j_1}^0 \big>_{\mathbf{x}}$ and $N_{i_2 j_2} = \big< \Hat{V}_{i_2}, V_{j_2}^0 \big>_{\mathbf{v}}$ for $j_1,j_2 = 1,\hdots,r_0$.
The solution of \eqref{eq:Sstep} at time $t = t_1$ is denoted as $\Hat{S}_{i_1 i_2} \equiv S_{i_1 i_2}(t_1)$.
Note that the update of $S^0$ must come after the updates of $X^0$ and $V^0$, as both $\Hat{X}$ and $\Hat{V}$ are required in \eqref{eq:Sstep}.

The updated factors $\Hat{X}$, $\Hat{V}$, and $\Hat{S}$ correspond to a solution at $t = t_1$ that has twice the rank with $r = 2r_0$ as that of the initial value $f(\mathbf{x},\mathbf{v},t_0)$ with $r = r_0$.
In order to prevent unnecessary rank growth with increasing $t$, one truncates the rank from $2r_0$ down to $r_1$ up to a predefined tolerance $\mathrm{tol}_{\mathrm{rank}}$ as follows:
\begin{enumerate}
	\item Compute the SVD $\Hat{S} = P \Sigma Q^{\top}$ to obtain the matrices $P,\Sigma,Q \in \mathR^{2r_0 \times 2r_0}$, such that $P^{\top}P = Q^{\top}Q = I_{2r_0}$, where $I_{2r_0}$ is the $2r_0 \times 2r_0$ identity matrix, and $\Sigma = \mathrm{diag}\{\sigma_1,\hdots,\sigma_{2r_0}\}$ contains the singular values $\sigma_i$ with $\sigma_{1} \geq \hdots \geq \sigma_{2r_0} \geq 0$.
	Since $\Hat{S} \in \mathR^{r \times r}$ with $r = 2r_0$, the SVD requires $\mathcal{O}(r^3)$ operations only.
	\item Find the smallest rank $r^{*}$ such that
	\begin{linenomath}
	\begin{equation*}
		\sqrt{ \sum_{i = r^{*}+1}^{2r_0} \hspace{-0.2cm} \sigma_i^2 } < \mathrm{tol}_{\mathrm{rank}},
	\end{equation*}
	\end{linenomath}
	then set $r_1 = r^{*}$. Using linear search, this incurs an $\mathcal{O}(r^2)$ computational cost, where $r = 2r_0$.
	\item Acquire the matrices $\Hat{P},\Hat{Q} \in \mathR^{2r_0 \times r_1}$ and $\Hat{\Sigma} \in \mathR^{r_1 \times r_1}$ by extracting the first $r_1$ columns of $P$ and $Q$, as well as the first $r_1$ singular values of $\Sigma$.
	\item Compute $X^1(\mathbf{x}),V^1(\mathbf{v}) \in \mathR^{r_1}$ as
	\begin{linenomath}
	\begin{equation*}
		X_{i'}^1 (\mathbf{x}) = \sum_{i=1}^{2r_0} \Hat{X}_{i}(\mathbf{x}) \Hat{P}_{ii'}, \quad V_{i'}^1 (\mathbf{v}) = \sum_{i=1}^{2r_0} \Hat{V}_{i}(\mathbf{v}) \Hat{Q}_{ii'}, \quad i'=1,\hdots,r_1,
	\end{equation*}
	\end{linenomath}
	and set $S^1 = \Hat{\Sigma}$. As $r_1 \leq 2r_0$, this costs $\mathcal{O}(N_x^{d_{\mathbf{x}}}r^2)$ and $\mathcal{O}(N_v^{d_{\mathbf{v}}}r^2)$ operations, respectively, with $r = 2r_0$.
\end{enumerate}
Lastly, $X_{i_1}^1(\mathbf{x}),S_{i_1 i_2}^1,V_{i_2}^1(\mathbf{v})$ with $i_1,i_2 = 1,\hdots,r_1$ are the factors of the rank-$r_1$ solution $f(\mathbf{x},\mathbf{v},t_1)$.

\subsection{The Fokker--Planck collision term with a low-rank ansatz} \label{sec:FP_low-rank}
Before applying the rank-adaptive BUG integrator as outlined in Section \ref{sec:BUG_general}, we briefly turn our attention to the evaluation of the Fokker--Planck collision term $C$ with a low-rank ansatz.
Since the Rosenbluth potentials $\varphi$ and $\psi$ are defined as convolutions of the distribution function $f$ in $\mathbf{v}$-space, inserting the rank $r$ ansatz \eqref{eq:f_lowrank} into the integral definitions of the Rosenbluth potentials $\varphi$, $\psi$ in \eqref{eq:rosenbluths_convols} yields:
\begin{equation} \label{eq:Rosenbluth_lowrank}
\begin{split}
		\varphi(\mathbf{x},\mathbf{v},t) &= \sum_{i_1=1}^r \sum_{i_2=1}^r S_{i_1 i_2}(t) X_{i_1}(\mathbf{x},t) \varphi_{i_2}(\mathbf{v},t), \quad \varphi_{i_2}(\mathbf{v},t) := - \int_{\Omega_{\mathbf{v}}} \frac{1}{|\mathbf{v}-\mathbf{v}'|}V_{i_2}(\mathbf{v}',t)d\mathbf{v}',  \\
		\psi(\mathbf{x},\mathbf{v},t) &= \sum_{i_1=1}^r \sum_{i_2=1}^r S_{i_1 i_2}(t) X_{i_1}(\mathbf{x},t) \psi_{i_2}(\mathbf{v},t), \quad \psi_{i_2}(\mathbf{v},t) := -\frac{1}{2} \int_{\Omega_{\mathbf{v}}} |\mathbf{v}-\mathbf{v}'|V_{i_2}(\mathbf{v}',t)d\mathbf{v}'.
\end{split}
\end{equation}
That is, a Rosenbluth potential in $(\mathbf{x},\mathbf{v},t)$-space is expressed as a linear combination of $r$ Rosenbluth potentials in $(\mathbf{v},t)$-space, each of which a solution of analogous Poisson problems to the parent potential.
For the the Dirichlet BCs \eqref{eq:poisson_inhombc}, these Poisson problems take the following form:
\begin{equation} \label{eq:Rosenbluth_lowrank2}
\begin{split}
	\Delta \varphi_{i_2}(\mathbf{v},\cdot) &= 4\pi V_{i_2}(\mathbf{v},\cdot) \quad \text{in } \Omega_{\mathbf{v}} \subset \mathR^{3}, \\
	\varphi_{i_2}(\mathbf{v},\cdot) &= -\int_{\Omega_{\mathbf{v}}} \frac{1}{|\mathbf{v}-\mathbf{v}'|} V_{i_2}(\mathbf{v}',\cdot)d\mathbf{v}' \quad \text{on } \partial \Omega_{\mathbf{v}}, \\
	\Delta \psi_{i_2}(\mathbf{v},\cdot) &= \varphi_{i_2}(\mathbf{v},\cdot) \quad \text{in } \Omega_{\mathbf{v}} \subset \mathR^{3}, \\
	\psi_{i_2}(\mathbf{v},\cdot) &= -\frac{1}{2} \int_{\Omega_{\mathbf{v}}} |\mathbf{v}-\mathbf{v}'| V_{i_2}(\mathbf{v}',\cdot)d\mathbf{v}' \quad \text{on } \partial \Omega_{\mathbf{v}},
\end{split}
\end{equation}
where $i_2 = 1,\hdots,r$.
Then, $\varphi$ and $\psi$ are given as linear combinations of $\varphi_{i_2}$ and $\psi_{i_2}$, respectively, in accordance with \eqref{eq:Rosenbluth_lowrank}.
As a result, it follows that $C$ consists of operations in $\mathbf{v}$-space only; inserting \eqref{eq:f_lowrank} and \eqref{eq:Rosenbluth_lowrank} into the expression for $C$ in \eqref{eq:vlaspoisfokkplanck_normalized} gives:
\begin{equation} \label{eq:FP_lowrank}
\begin{split}
		C[f,f](\mathbf{x},\mathbf{v},t) &= \sum_{i_1=1}^r \sum_{i_2=1}^r \sum_{j_1=1}^r \sum_{j_2=1}^r S_{i_1 i_2}(t) S_{j_1 j_2}(t) X_{i_1}(\mathbf{x},t) X_{j_1}(\mathbf{x},t) C[V_{i_2},V_{j_2}](\mathbf{v},t), \\
		C[V_{i_2},V_{j_2}](\mathbf{v},t) &= \nabla_{\mathbf{v}} \cdot \big[ V_{i_2}(\mathbf{v},t) \nabla_{\mathbf{v}} \varphi_{j_2}(\mathbf{v},t) - H_{\mathbf{v}} \psi_{j_2}(\mathbf{v},t) \nabla_{\mathbf{v}} V_{i_2}(\mathbf{v},t) \big],
\end{split}
\end{equation}
where the low-rank Rosenbluth potentials $\varphi_{j_2}$ and $\psi_{j_2}$ are given as solutions to \eqref{eq:Rosenbluth_lowrank2}. 
We emphasise that \eqref{eq:FP_lowrank} implies that, at each timestep, one only need store $C[V_{i_2},V_{j_2}]$ at $N_v^{d_{\mathbf{v}}}$ points for $i_2,j_2 = 1,\hdots,r$, amounting to an $\mathcal{O}(N_x^{d_{\mathbf{x}}}r+N_v^{d_{\mathbf{v}}}r^2)$ storage, which is a substantial save in comparison to the $\mathcal{O}(N_x^{d_{\mathbf{v}}} N_v^{d_{\mathbf{v}}})$ storage cost for $C[f,f]$.

\subsection{Rank-adaptive BUG for the VPFP equation} \label{sec:BUG_VPFP}
For the VPFP system \eqref{eq:vlaspoisfokkplanck_normalized}, the right-hand side $F(f)$ in \eqref{eq:general_pde} takes the form:
\begin{equation} \label{eq:rhs_Vlasov-Poisson-Fokker-Planck}
\begin{split}
	F(f)(\mathbf{x},\mathbf{v},t) &= -\mathbf{v} \cdot \nabla_{\mathbf{x}} f(\mathbf{x},\mathbf{v},t) + \mathbf{E}(\mathbf{x},t) \cdot \nabla_{\mathbf{v}} f(\mathbf{x},\mathbf{v},t) + \frac{1}{\mathrm{Kn}} C[f,f](\mathbf{x},\mathbf{v},t), \\
	C[f,f](\mathbf{x},\mathbf{v},t) &= \nabla_{\mathbf{v}} \cdot \big[ f(\mathbf{x},\mathbf{v},t) \nabla_{\mathbf{v}} \varphi (\mathbf{x},\mathbf{v},t) - H_{\mathbf{v}} \psi (\mathbf{x},\mathbf{v},t) \nabla_{\mathbf{v}} f(\mathbf{x},\mathbf{v},t) \big].
\end{split}
\end{equation}
Inserting \eqref{eq:rhs_Vlasov-Poisson-Fokker-Planck} into \eqref{eq:Kstep}, followed by making use of the the low-rank expression for $C$ in \eqref{eq:FP_lowrank} along with the orthonormality condition $\inprod{V_{i'}}{V_{i}}{\mathbf{v}} = \delta_{i'i}$, gives the following form of the projected PDE in $(\mathbf{x},t)$-space for the VPFP system:
\begin{equation}
	\begin{split} \label{eq:K-equations}
	\partial_t K_{i'_2}(\mathbf{x},t) &= \sum_{i_2 = 1}^{r_0} \left( -\mathbf{e}^{1}_{i'_2 i_2} \cdot \nabla_{\mathbf{x}} K_{i_2}(\mathbf{x},t) + \mathbf{E}[K](\mathbf{x},t) \cdot \mathbf{e}^{2}_{i'_2 i_2} K_{i_2}(\mathbf{x},t) \right) + \frac{1}{\mathrm{Kn}} g^{1}_{i'_2}[K](\mathbf{x},t), \\
	&\hspace{0cm} \mathbf{e}^{1}_{i'_2 i_2} = \inprod{V_{i'_2}}{\mathbf{v} V_{i_2}}{\mathbf{v}}, \quad \mathbf{e}^{2}_{i'_2,i_2} = \inprod{V_{i'_2}}{\nabla_{\mathbf{v}}V_{i_2}}{\mathbf{v}}, \\
	&\hspace{0cm} g^{1}_{i'_2}[K](\mathbf{x},t) = \sum_{i_2 = 1}^{r_0} \sum_{j_2=1}^{r_0} K_{i_2}(\mathbf{x},t) K_{j_2}(\mathbf{x},t) \inprod{V_{i'_2}}{C[V_{i_2},V_{j_2}]}{\mathbf{v}},
	\end{split}
\end{equation}
where $i'_2 = 1,\hdots,r_0$, $\mathbf{e}^1_{i'_2 i_2},\mathbf{e}^2_{i'_2 i_2} \in \mathR^{d_{\mathbf{v}}}$, and $\inprod{V}{C[V,V]}{\mathbf{v}} \in \mathR^{r_0 \times r_0 \times r_0}$ with $V \equiv V^0(\mathbf{v}) \in \mathR^{r_0}$.
Analogously, \eqref{eq:Lstep} takes the form of the following projected PDE in $(\mathbf{v},t)$-space for the VPFP system:
\begin{equation}
	\begin{split} \label{eq:L-equations}
		\partial_t L_{i'_1}(\mathbf{v},t) &= \sum_{i_1=1}^{r_0} \left( -\mathbf{e}^{3}_{i'_1 i_1} \cdot \mathbf{v} L_{i_1}(\mathbf{v},t) + \mathbf{e}^{4}_{i'_1 i_1}[L] \cdot \nabla_{\mathbf{v}} L_{i_1} (\mathbf{v},t) \right) + \frac{1}{\mathrm{Kn}} g^{2}_{i'_1}[L](\mathbf{v},t), \\
		&\hspace{0cm} \mathbf{e}^{3}_{i'_1 i_1} = \inprod{X_{i'_1}}{\nabla_{\mathbf{x}} X_{i_1}}{\mathbf{x}}, \quad \mathbf{e}^{4}_{i'_1,i_1} = \inprod{X_{i'_1}}{\mathbf{E}[L] X_{i_1}}{\mathbf{x}}, \\
		&\hspace{0cm} g^{2}_{i'_1}[L](\mathbf{v},t) = \sum_{i_1 = 1}^{r_0} \sum_{j_1=1}^{r_0} \inprod{X_{i'_1}}{X_{i_1} X_{j_1}}{\mathbf{x}} C[L_{i_1},L_{j_1}](\mathbf{v},t),
	\end{split}
\end{equation}
where $i'_1 = 1,\hdots,r_0$, $\mathbf{e}^3_{i'_1 i_1},\mathbf{e}^4_{i'_1 i_2} \in \mathR^{d_{\mathbf{x}}}$, and $\inprod{X}{XX}{\mathbf{x}} \in \mathR^{r_0 \times r_0 \times r_0}$ with $X \equiv X^0(\mathbf{x}) \in \mathR^{r_0}$.
Lastly, for \eqref{eq:Sstep} one has the projected $2r_0 \times 2r_0$ matrix ODE for the VPFP system:
\begin{equation}
	\begin{split} \label{eq:S-equations}
		\frac{d}{dt} S_{i'_1 i'_2}(t) &= \sum_{i_1=1}^{2r_0} \sum_{i_2=1}^{2r_0} \left( -\mathbf{e}^{3}_{i'_1 i_1} \cdot \mathbf{e}^{1}_{i'_2 i_2} S_{i_1 i_2}(t) + \mathbf{e}^{4}_{i'_1 i_1}[S] \cdot \mathbf{e}^{2}_{i'_2 i_2} S_{i_1 i_2}(t) \right) + \frac{1}{\mathrm{Kn}} g^{3}_{i'_1 i'_2}[S](t), \\
		&\hspace{0cm} g^{3}_{i'_1 i'_2}[S](t) = \sum_{i_1 = 1}^{2r_0} \sum_{i_2=1}^{2r_0} \sum_{j_1=1}^{2r_0} \sum_{j_2=1}^{2r_0} S(t)_{i_1 i_2} S_{j_1 j_2}(t) \inprod{X_{i'_1}}{X_{i_1} X_{j_1}}{\mathbf{x}} \inprod{V_{i'_2}}{C[V_{i_2},V_{j_2}]}{\mathbf{v}},
	\end{split}
\end{equation}
where $i'_1,i'_2 = 1,\hdots,2r_0$; $\mathbf{e}^1_{i'_2 i_2}$, $\mathbf{e}^2_{i'_2 i_2}$, and $\inprod{V}{C[V,V]}{\mathbf{v}}$ are computed analogously as in \eqref{eq:K-equations} with $V \equiv \Hat{V}(\mathbf{v}) \in \mathR^{2r_0}$; and $\mathbf{e}^3_{i'_1 i_1}$, $\mathbf{e}^4_{i'_1 i_1}$, and $\inprod{X}{XX}{\mathbf{x}}$ are computed analogously as in \eqref{eq:L-equations} with $X \equiv \Hat{X}(\mathbf{x}) \in \mathR^{2r_0}$.

In the differential equations \eqref{eq:K-equations}-\eqref{eq:S-equations}, one must compute integrals that arise from the respective projections in the DLRA steps \eqref{eq:Kstep}-\eqref{eq:Sstep} in order to set up the corresponding right-hand sides.
Afterwards, one solves these equations with the initial values outlined in Section \ref{sec:BUG_general}.
Note, however, that \eqref{eq:K-equations} and \eqref{eq:L-equations} are PDEs with right-hand sides that inherit properties of \eqref{eq:rhs_Vlasov-Poisson-Fokker-Planck}, including the boundary conditions.

\section{Discretisation in $\mathbf{x}$-space} \label{sec:discrete_x}
In this section, we briefly sketch the discretisation in $\mathbf{x}$-space and relevant numerical aspects.
For $d_{\mathbf{x}}$ dimensions in $\mathbf{x}$-space, the domain is given as a Cartesian product of $d_{\mathbf{x}}$ 1D unit cells, i.e: $\Omega_{\mathbf{x}} = [0,L]^{d_{\mathbf{x}}}  \subset \mathR^{d_{\mathbf{x}}}$ with $L \in \mathR$ denoting the cell size in 1D.
As we consider periodic boundary conditions along each component of $\mathbf{x} \in\Omega_{\mathbf{x}}$, we discretise each component using $N_x + 1$ equidistant points.
This yields $N_x$ degrees of freedom (DoF) along each 1D domain and $N_x^{d_{\mathbf{x}}}$ DoF in total.
In the context of DLRA, we expand the orthonormal factors $X_{i_1}$ for each of the functions $f$, $\varphi$, and $\psi$ in a $d_{\mathbf{x}}$-dimensional Fourier basis, which is expressed as a tensor product of $d_{\mathbf{x}}$ 1D bases.

We solve the equation \eqref{eq:K-equations} for $K_{i'_2}(\mathbf{x},t)$ using the Fourier collocation spectral method, where we carry out the simulation in real space and store values of $X_{i_1}$ in memory.
Solving the Poisson equation and computing derivatives in real space correspond to carrying out elementwise operations in Fourier space.
Hence, to compute $\mathbf{E}$ and $\nabla_{\mathbf{x}} K_{i_2}$, we carry out a transformation into Fourier space using the fast Fourier transform (FFT), perform elementwise operations, and then transform back to real space using the inverse fast Fourier transform (IFFT): The computational costs are $\mathcal{O}(N_x^{d_{\mathbf{x}}}r)$ for the elementwise operations and $\mathcal{O}(r N_x^{d_{\mathbf{x}}} \log N_x)$ for the transformations using FFT/IFFT.
Afterwards, we compute the product $\mathbf{E}(\mathbf{x}) K_{i_2}(\mathbf{x})$ by carrying out elementwise multiplications along $\mathbf{x}$.
Due to the cheap cost of FFT and IFFT, the computations related to $\mathbf{x}$ are not the computational bottleneck in our numerical scheme.
We also remark that, when solving the $\mathbf{x}$-space Poisson equation, one first computes the right-hand side $\rho = -\int f d\mathbf{v} + 1$ by integrating $f$ over $\mathbf{v}$.
This integral can be efficiently computed using the low-rank ansatz \eqref{eq:f_lowrank} for $f$ as $\int f d\mathbf{v} = \sum_{i_1 i_2} X_{i_1} S_{i_1 i_2} \int V_{i_2} d\mathbf{v}$; we address how to evaluate $\int V_{i_2} d\mathbf{v}$ in Section \ref{sec:discrete_v_bsplines}.

In the DLRA scheme, inner products over $\mathbf{x}$ of the general form $\inprod{u}{w}{\mathbf{x}} = \int u(\mathbf{x}) w(\mathbf{x}) d\mathbf{x}$, where $u$ and $w$ are $L$-periodic functions on $\Omega_{\mathbf{x}}$, are to be computed: Such is the case when carrying out a QR decomposition after each $K$-step \eqref{eq:Kstep} and when computing the coefficients in the $L$- and $S$-equations \eqref{eq:L-equations} and \eqref{eq:S-equations}, respectively.
We compute inner products over $\mathbf{x}$ using the trapezoidal rule along each component of $\mathbf{x}$.

\section{Discretisation in $\mathbf{v}$-space} \label{sec:discrete_v}
In this section, we present the discretisation in $\mathbf{v}$-space, where we discuss computing the Fokker--Planck collision term $C$ in detail.
To begin with, we introduce the chosen basis, after which we present solving the $\mathbf{v}$-space Poisson equations for the Rosenbluth potentials.
Then, aspects relevant to the DLRA integrator are addressed, including the computational bottleneck of our presented scheme.
All the while, we highlight how one can exploit the tensor structure of our basis to improve the performance of our method.

\subsection{B-spline basis in $\mathbf{v}$-space} \label{sec:discrete_v_bsplines}
We consider a $d_{\mathbf{v}}$-dimensional symmetric Cartesian domain $\Omega_{\mathbf{v}} = [-v_{\text{max}},v_{\text{max}}]^{d_{\mathbf{v}}}$ with $v_{\text{max}} \in \mathR$.
As a basis on $\Omega_{\mathbf{v}}$, we require the tensor product of $d_{\mathbf{v}}$ 1D B-splines of order $k$.
A 1D B-spline of order $k$ is a piecewise polynomial of degree $k-1$, and a B-spline basis on $[-v_{\text{max}},v_{\text{max}}]$ of size $N_v$ is defined using a non-decreasing sequence of $N_{v}+k$ real numbers called knots.
With $N_v$ B-splines along each of the $d_{\mathbf{v}}$ dimensions, we have a total of $N_v^{d_{\mathbf{v}}}$ B-splines.
As we consider 3D systems, we have $d_{\mathbf{v}} = 3$, and so write $\mathbf{v} \in\Omega_{\mathbf{v}}$ as $\mathbf{v} \equiv (v_x,v_y,v_z)$ with $v_x,v_y,v_z \in [-v_{\text{max}},v_{\text{max}}]$.
In particular, we have along the $v_x$-direction the $N_v + k$ knots
\begin{equation} \label{eq:knots}
	-v_{\mathrm{max}} = a_{1} = \hdots = a_{k} < a_{k+1} < \hdots < a_{N_{\mathbf{v}}} < a_{N_v+1}= \hdots = a_{N_v+k} = v_{\mathrm{max}},
\end{equation}
where the inner $N_{v}-k+2$ knots $a_{k} < \hdots < a_{N_{\mathbf{v}}+1}$ are uniformly-spaced with spacing $\Delta v = \frac{2v_{\mathrm{max}}}{N_v-k+1}$; the vector of such knots is called an open uniform knot vector.
In the rest of this work, we write $B_{\ell} \equiv B_{\ell,k}$ to refer to the $\ell$-th B-spline of order $k$ on $[-v_{\mathrm{max}},v_{\mathrm{max}}]$.
The support of $B_{\ell}$ lies in the interval $[a_\ell,a_{\ell+k})$, so that $B_\ell (v_x) = 0$ for $v_x \not\in [a_\ell,a_{\ell+k})$; the $N_v$ B-splines are defined according to the first $N_v$ knots in \eqref{eq:knots}, which determine where the corresponding supports begin.
In particular, the boundary of $[-v_{\mathrm{max}},v_{\mathrm{max}}]$ consists of the knots $a_1 = -v_{\mathrm{max}}$ and $a_{N+1} = v_{\mathrm{max}}$, at which only $B_1$ and $B_{N_v}$ admit a non-zero value, respectively; we have $B_1 (a_1) = B_N (a_{N+1}) = 1$.
The B-splines along $v_y$ and $v_z$ are defined analogously.
We remark that other knot distributions may be used instead, provided that no knot is repeated more than $k$ times, which would give rise to degenerate B-splines and hence singular systems.
For more details on B-splines, we refer the reader to \cite{deboor,Farin2002,Polanco2021}.

We expand the $\mathbf{v}$-dependent factors $V_{i_2}$, $\varphi_{i_2}$, and $\psi_{i_2}$ of $f$, $\varphi$, and $\psi$ in the introduced B-spline basis.
For example, for $V_{i_2}(\mathbf{v}) \equiv V_{i_2}(v_x,v_y,v_z)$ we have the basis expansion,
\begin{equation} \label{eq:bsplinesbasis3D}
	V_{i_2}(\mathbf{v},t) = \sum_{\ell_1=1}^{N_v} \sum_{\ell_2=1}^{N_v} \sum_{\ell_3=1}^{N_v} V_{\ell_1 \ell_2 \ell_3 i_2}(t) B_{\ell_1}(v_x) B_{\ell_2}(v_y) B_{\ell_3}(v_z).
\end{equation}
We adopt analogous expansions for $\varphi_{i_2}$ and $\psi_{i_2}$, with respective coefficients $\varphi_{\ell_1 \ell_2 \ell_3 i_2}$ and $\psi_{\ell_1 \ell_2 \ell_3 i_2}$.
With the basis representation \eqref{eq:bsplinesbasis3D}, one can compute the 3D integral $\int_{\Omega_{\mathbf{v}}} V_{i_2} d\mathbf{v}$, e.g: to acquire the right-hand side of the $\mathbf{x}$-space Poisson equation in \eqref{eq:vlaspoisfokkplanck_normalized}, as follows:
\begin{equation} \label{eq:rho_vintegral}
	\int_{\Omega_{\mathbf{v}}} V_{i_2} (\mathbf{v},t) d\mathbf{v} = \sum_{\ell_1=1}^{N_v} \sum_{\ell_2=1}^{N_v} \sum_{\ell_3=1}^{N_v} V_{\ell_1 \ell_2 \ell_3 i_2}(t) \int B_{\ell_1}(v_x) dv_x \int B_{\ell_2}(v_y) dv_y \int B_{\ell_3}(v_z) dv_z,
\end{equation}
where each of the three 1D integrals is over $[-v_{\mathrm{max}},v_{\mathrm{max}}]$.
Integrals of B-splines can be computed exactly by using a Gauss-Legendre quadrature rule with $s$ points and weights, such that the quadrature integrates polynomials of up to degree $p$ exactly, which is gauranteed when $p = 2s-1$.

We highlight that the local support of B-splines yields sparse systems upon discretisation of PDEs, which not only significantly reduces storage costs, but there also exist highly-efficient algorithms for solving sparse systems,
which incur computational costs that can theoretically linearly scale with the degrees of freedom.
We exploit this sparsity property of B-splines when solving the $\mathbf{v}$-space Poisson equations for the Rosenbluth potentials, as well as solving the $L$-equation and computing the inner products over $\mathbf{v}$ in the context of DLRA.
Note that other local bases may be employed instead of B-splines in our numerical scheme.

\subsection{Solving the $\mathbf{v}$-space Poisson equations} \label{sec:velocity_poisson}
This section is dedicated to computing the Rosenbluth potentials $\varphi_{i_2}$ and $\psi_{i_2}$ with $i_2 = 1,\hdots,r$ as solutions to the $\mathbf{v}$-space Poisson problems \eqref{eq:Rosenbluth_lowrank2}.
To this end, we consider the following general Dirichlet boundary value problem (BVP):
\begin{equation} \label{eq:poisson_vspace}
\begin{split}
	\Delta u(\mathbf{v}) &= f(\mathbf{v}) \quad \text{in } \Omega_{\mathbf{v}} \subset \mathR^{3}, \\
	u(\mathbf{v}) &= c \int_{\Omega_{\mathbf{v}}} A(|\mathbf{v}-\mathbf{v}'|) f(\mathbf{v}')d\mathbf{v}' \quad \text{on } \partial \Omega_{\mathbf{v}}.
\end{split}
\end{equation}
In the case $u = \varphi_{i_2}$, $f = 4\pi V_{i_2}$, $c=-1$, and $A(|\mathbf{v}|) = |\mathbf{v}|^{-1}$, \eqref{eq:poisson_vspace} becomes the first Poisson problem in \eqref{eq:Rosenbluth_lowrank2}, while the case $u = \psi_{i_2}$, $f = \varphi_{i_2}$, $c=-1/2$, and $A(|\mathbf{v}|) = |\mathbf{v}|$ gives the second Poisson problem.
We solve \eqref{eq:poisson_vspace} using the Galerkin finite element method (FEM).
The weak form of \eqref{eq:poisson_vspace} reads:
\begin{equation} \label{eq:poisson_weak}
	\int_{\Omega_{\mathbf{v}}} \nabla_{\mathbf{v}} \phi(\mathbf{v}) \cdot \nabla_{\mathbf{v}} u (\mathbf{v}) d\mathbf{v} = - \int_{\Omega_{\mathbf{v}}} \phi (\mathbf{v}) f(\mathbf{v}) d\mathbf{v},
\end{equation}
for an arbitrary test function $\phi$ such that $\phi$ and its weak first derivative are square-integrable functions on $\Omega_{\mathbf{v}}$ and $\phi$ satisfies $\phi (\mathbf{v}) = 0$ for all $\mathbf{v} \in\partial \Omega_{\mathbf{v}}$.
Thus, we seek a square-integrable $u$ that has a square-integrable weak first derivative and satisfies \eqref{eq:poisson_weak}.
Moreover, we seek a finite-dimensional approximation $u_h$ to $u$ in a given basis expansion: For the sake of brevity, we drop the subscript $h$ from $u_h$ henceforth.
In particular, we expand both $f \equiv f(v_x,v_y,v_z)$ and $u \equiv u (v_x,v_y,v_z)$ in \eqref{eq:poisson_weak} in the introduced B-spline basis and denote their respective coefficients as $f_{\ell_1 \ell_2 \ell_3}$ and $u_{\ell_1 \ell_2 \ell_3}$.

\subsubsection{Computing the boundary coefficients} \label{sec:boundarycoefs}
Since we are considering a Dirichlet BVP and given the local support of B-splines, we split up the sums appearing in the B-spline expansion of $u$ into sums over the inner and the boundary B-splines:
\begin{equation} \label{eq:bsplines_inner-boundaries}
\begin{split}
	u(\mathbf{v},t) = &\sum_{\ell \in \mathcal{I}_{\Omega_{\mathbf{v}}}} u_{\ell_1 \ell_2 \ell_3}(t) B_{\ell_1}(v_x) B_{\ell_2}(v_y) B_{\ell_3}(v_z) + \sum_{\ell \in \mathcal{I}_{\partial \Omega_{\mathbf{v}}}} u_{\ell_1 \ell_2 \ell_3}(t) B_{\ell_1}(v_x) B_{\ell_2}(v_y) B_{\ell_3}(v_z),
\end{split}
\end{equation}
where the first sum is over the inner and the second over the boundary B-splines.
The coefficients of the boundary B-splines are determined by the Dirichlet BC in \eqref{eq:poisson_vspace}, whereas those of the inner B-splines constitute the DoFs of the Poisson problem.
As we will see in Section \ref{sec:solve_vpoisson}, these boundary coefficients determine the inner coefficients.
Hence, one must first compute the boundary coefficients in order to solve Dirichlet BVPs such as \eqref{eq:poisson_vspace}.

We compute the boundary coefficients by carrying out Galerkin projections onto the span of the respective boundary B-splines.
For example, consider the boundary $v_x = -v_{\mathrm{max}}$.
At this boundary, out of all the terms in \eqref{eq:bsplines_inner-boundaries}, only the terms with $B_{1}(v_x)B_{\ell_2}(v_y)B_{\ell_3}(v_z)$ for $\ell_2,\ell_3 = 1,\hdots,N_v$ admit non-zero values.
Therefore, one solves the following linear system for the surface coefficients $u_{1 \ell_2 \ell_3}$:
\begin{equation} \label{eq:mass_surface}
\begin{split}
	& \sum_{\ell_2 = 1}^{N_v} \sum_{\ell_3 = 1}^{N_v} \mathsf{M}_{\ell'_2 \ell_2} \mathsf{M}_{\ell'_3 \ell_3} u_{1 \ell_2 \ell_3} = u^{\mathrm{proj}}_{\ell'_2 \ell'_3}, \quad \mathsf{M}_{\ell' \ell} := \int B_{\ell'}(v) B_{\ell}(v) dv, \\
	&u^{\mathrm{proj}}_{\ell'_2 \ell'_3} := \int u(-v_{\mathrm{max}},v_y,v_z) B_{\ell'_2}(v_y) B_{\ell'_3}(v_z) dv_y dv_z,
\end{split}
\end{equation}
where $\mathsf{M} \in \mathR^{N_v \times N_v}$ is the 1D mass matrix and symmetric positive definite, and $u^{\mathrm{proj}} \in \mathR^{N_v \times N_v}$ is the projection of $u$ at the boundary $v_x = -v_{\mathrm{max}}$ onto the span of the corresponding boundary B-splines.
Note that the integrals in $\mathsf{M}_{\ell' \ell}$ and $u^{\mathrm{proj}}_{\ell'_2 \ell'_3}$ are over $[-v_{\mathrm{max}},v_{\mathrm{max}}]$ and $[-v_{\mathrm{max}},v_{\mathrm{max}}]^2$, respectively.
The local support of B-splines yields matrices $\mathsf{M}$ that are banded with bandwidth $2k-1$, i.e: $\mathsf{M}_{\ell' \ell} = 0$ when $|\ell' - \ell| > k-1$.
Thus, storing the 1D mass matrices requires $\mathcal{O}(N_v k)$ storage for a B-spline basis of order $k$, where $k \ll N_v$ in practice.
In contrast, a Galerkin method with a general basis yields dense $\mathsf{M}$ in general, which incur an $\mathcal{O}(N_v^2)$ storage cost.

We now discuss solving the linear system \eqref{eq:mass_surface}.
Note that \eqref{eq:mass_surface} can be written as the matrix-vector equation $(\mathsf{M} \otimes \mathsf{M}) \mathrm{vec}(u^{[1,:,:]}) = \mathrm{vec}(u^{\mathrm{proj}})$, where $\otimes$ denotes the Kronecker product, $\mathrm{vec}$ the vectorisation operator, and $u^{[1,:,:]}_{\ell_2 \ell_3} := u_{1 \ell_2 \ell_3}$.
However, the Kronecker product $\mathsf{M} \otimes \mathsf{M} \in \mathR^{N_v^2 \times N_v^2}$ is prohibitively large and thus incurs significant storage and computational costs.
In fact, such a situation arises repeatedly in this work, particularly as a consequence of our chosen basis in $\mathbf{v}$ being a tensor product of non-orthonormal basis functions on $[-v_{\mathrm{max}},v_{\mathrm{max}}]$.
Therefore, it is desirable to circumvent constructing Kronecker products wherever possible, which can be done by rewriting these as tensor $m$-mode products, see \cite{KoldaBader2009} for more details on the $m$-mode product between a tensor and a matrix.
In this work, we solve linear systems such as \eqref{eq:mass_surface} using Algorithm \ref{alg:multilinear_system} in Appendix~\ref{appendix:tensor_system1}.
In the case of solving \eqref{eq:mass_surface} for the boundary coefficients, we have $\mathcal{O}(N^2 k^2)$ storage and computational costs for the Kronecker system, while the storage and computational costs for the tensor system using Algorithm \ref{alg:multilinear_system} are $\mathcal{O}(Nk)$ and $\mathcal{O}(N^2 k)$, respectively.

\subsubsection{From the weak form to solving a linear system of equations} \label{sec:solve_vpoisson}
After computing the six surface coefficients as outlined in Section \ref{sec:boundarycoefs}, one then inserts the B-spline expansion of $u$ into the weak form \eqref{eq:poisson_weak}.
Since in this case the boundary coefficients of $u$ are determined from a Dirichlet BC (see Section \ref{sec:boundarycoefs}), we have $(N_v-2)^{d_{\mathbf{v}}}$ degrees of freedom corresponding to the inner B-splines on $\Omega_{\mathbf{v}}$.
Any contributions to the left-hand side of the weak form by the boundary B-splines are substracted from both sides.
Furthermore, since $f$ in the integral $\int \phi f d\mathbf{v}$ on the right-hand side of the weak form is expanded in a B-spline basis, multiplying and integrating with B-splines yields mass matrices not only on the left-hand side, but also on the right-hand side of the weak form.
Hence, upon inserting $\phi \equiv \phi (\mathbf{v}) = B_{\ell'_1}(v_x) B_{\ell'_2}(v_y) B_{\ell'_3}(v_z)$ into \eqref{eq:poisson_weak}, one arrives at the following tensor linear system:
\begin{equation} \label{eq:inhomopoisson_tensorsys}
\begin{split}
	&\sum_{\ell_1=2}^{N_v-1} \sum_{\ell_2=2}^{N_v-1} \sum_{\ell_3=2}^{N_v-1} (\mathsf{S}_{\ell'_1 \ell_1} \mathsf{M}_{\ell'_2 \ell_2} \mathsf{M}_{\ell'_3 \ell_3} + \mathsf{M}_{\ell'_1 \ell_1} \mathsf{S}_{\ell'_2 \ell_2} \mathsf{M}_{\ell'_3 \ell_3} + \mathsf{M}_{\ell'_1 \ell_1} \mathsf{M}_{\ell'_2 \ell_2} \mathsf{S}_{\ell'_3 \ell_3}) u_{\ell_1 \ell_2 \ell_3} \\
	&\hspace{0.5cm} = - \sum_{\ell_1=1}^{N_v} \sum_{\ell_2=1}^{N_v} \sum_{\ell_3=1}^{N_v} \mathsf{M}_{\ell'_1 \ell_1} \mathsf{M}_{\ell'_2 \ell_2} \mathsf{M}_{\ell'_3 \ell_3} f_{\ell_1 \ell_2 \ell_3} - b_{\ell'_1 \ell'_2 \ell'_3}, \quad \mathsf{S}_{\ell' \ell} := \int \frac{dB_{\ell'}}{dv} \frac{dB_{\ell}}{dv} dv,
\end{split}
\end{equation}
where $\ell'_1,\ell'_2,\ell'_3 = 2,\hdots,N_v-1$, $\mathsf{S} \in \mathR^{(N_v-2) \times (N_v-2)}$ is the 1D stiffness matrix and symmetric positive definite, and $b \in \mathR^{(N_v-2) \times (N_v-2) \times (N_v-2)}$ consists of the contributions of the boundary B-splines.
Note that the integral in $\mathsf{S}_{\ell' \ell}$ is over $[-v_{\mathrm{max}},v_{\mathrm{max}}]$, and that the sums on the left- and right-hand sides of \eqref{eq:inhomopoisson_tensorsys} run over different ranges.
In any case, the costs for computing the right-hand side are dominated by the triple sum, since the boundary term $b$ consists of double sums at most.
The triple sum on the right-hand side of \eqref{eq:inhomopoisson_tensorsys} can be efficiently computed by carrying out sequences of $m$-mode products between $\mathsf{M}$ and the coefficient tensor $f$.
Doing so for B-splines of order $k$ yields an $\mathcal{O}(N_v^3 k)$ computational cost, as opposed to the $\mathcal{O}(N_v^3 k^3)$ cost for the (equivalent) large matrix-vector product $(\mathsf{M} \otimes \mathsf{M} \otimes \mathsf{M})\mathrm{vec}(f)$, where $\mathrm{vec}$ denotes the vectorisation operator.

After having set up \eqref{eq:inhomopoisson_tensorsys}, the next step is to solve the tensor linear system.
We note that \eqref{eq:inhomopoisson_tensorsys} is equivalent to a matrix linear system with a symmetric positive-definite matrix that is expressed as a sum of Kronecker products of $\mathsf{M}$ and $\mathsf{S}$.
Therefore, \eqref{eq:inhomopoisson_tensorsys} lends itself quite well to the conjugate gradient (CG) method, which we adopt in this work.
Additionally, one can adapt the CG method to carry out $m$-mode products between the matrices $\mathsf{M},\mathsf{S}$ and the coefficient tensor $u$ instead of computing large matrix-vector products for the equivalent Kronecker system.
The tensor CG algorithm is outlined in Algorithm \ref{alg:conjgrad_tensorsys} in Appendix~\ref{appendix:tensor_system2}.
Using Algorithm \ref{alg:conjgrad_tensorsys}, the computational costs for solving \eqref{eq:inhomopoisson_tensorsys} are $\mathcal{O}(N^3 k n)$ and $\mathcal{O}(N^3 k^3 n)$ for the tensor and Kronecker systems, respectively, with $n$ being the number of CG iterations.

\subsubsection{Boundary coefficients for the Rosenbluth potentials}
In Section \ref{sec:boundarycoefs} we illustrated how one can compute the boundary coefficients using Algorithm \ref{alg:multilinear_system}, and in Section \ref{sec:solve_vpoisson} we presented Algorithm \ref{alg:conjgrad_tensorsys} for solving the tensor linear system corresponding to the weak form of Poisson problems with Dirichlet BCs.
In the case of Poisson problems of the form \eqref{eq:poisson_vspace}, such as those for the Rosenbluth potentials $\varphi_{i_2}$ and $\psi_{i_2}$, the boundary values are not prescribed directly, but rather are computed from the $\mathbf{v}$-dependent factor $V_{i_2}$ of the distribution function, see \eqref{eq:Rosenbluth_lowrank2}.
Taking the boundary $v_x = -v_{\mathrm{max}}$ as an example, expanding $u$ in a B-spline basis leads to the following form for the right-hand side $d_{\ell' \ell}$ in \eqref{eq:mass_surface}:
\begin{equation} \label{eq:mass_surface2}
\begin{split}
	d_{\ell' \ell}(t) &= \sum_{k_1=1}^{N_v} \sum_{k_2=1}^{N_v} \sum_{k_3=1}^{N_v} f_{k_1 k_2 k_3}(t) T_{\ell' \ell k_1 k_2 k_3}, \\
	T_{\ell' \ell k_1 k_2 k_3} &= c \int A(|\mathbf{v}-\mathbf{v}'|) B_{\ell'}(v_y) B_{\ell}(v_z) B_{k_1}(v'_x) B_{k_2}(v'_y) B_{k_3}(v'_z) dv_y dv_z dv'_x dv'_y dv'_z,
\end{split}
\end{equation}
where $\ell',\ell = 1,\hdots,N_v$, $\mathbf{v} \equiv (-v_{\mathrm{max}},v_y,v_z)$, $\mathbf{v}' \equiv (v'_x,v'_y,v'_z)$, and the integral in the 5D boundary tensor $T \in \mathR^{N_v \times N_v \times N_v \times N_v \times N_v}$ is over $[-v_{\mathrm{max}},v_{\mathrm{max}}]^5$.
Note that $T$ can be computed once and reused throughout the simulation, since the $t$-dependence is contained in the coefficients only.
Since there are six boundaries in a 3D Cartesian grid, one would need to store six such tensors.
However, note that the kernel $A(|\mathbf{v}-\mathbf{v}'|)$ is symmetric under swapping the variable pairs $(v_x,v'_x) \leftrightarrow{} (v_y,v'_y)$, similarly for the pairs $(v_x,v'_x) \leftrightarrow{} (v_z,v'_z)$ and $(v_y,v'_y) \leftrightarrow{} (v_z,v'_z)$.
Consequently, for a domain with identical discretisation parameters in all dimensions, one need only store two boundary tensors along one dimension, i.e: one at $v_x = -v_{\mathrm{max}}$ and the other at $v_x = v_{\mathrm{max}}$, and use them to compute the boundary coefficients at $v_y,v_z = -v_{\mathrm{max}}$ and $v_y,v_z = v_{\mathrm{max}}$.

Storing the boundary tensors and using them to compute $d_{\ell' \ell}$ incurs a substantial $\mathcal{O}(N_v^5)$ storage and computational costs.
However, one could reduce these costs remarkably by making use of the following quadrature-based tensor representation of the Coulomb potential $|\mathbf{v}|^{-1}$ from \cite{BERTOGLIO2012,losilla2012} (where it is referred to as the Newton potential):
\begin{equation} \label{eq:coulomb_tensorprod}
	\frac{1}{|\mathbf{v}|} = \frac{2}{\sqrt{\pi}} \int_{0}^{\infty} e^{-s^2|\mathbf{v}|^2} ds
	= \frac{2}{\sqrt{\pi}} \int_{0}^{\infty} e^{-s^2 v_x^2} e^{-s^2 v_y^2} e^{-s^2 v_z^2} ds,
\end{equation}
where $s \in \mathR$ is a dummy variable to be integrated over.
For the Rosenbluth potential $\varphi$, one can insert \eqref{eq:coulomb_tensorprod} into \eqref{eq:mass_surface2} with $c=-1$ and $A(|\mathbf{v}|) = |\mathbf{v}|^{-1}$ to compute $d_{\ell' \ell}$.
Although the integral definition of the other Rosenbluth potential $\psi$ has $A(|\mathbf{v}|) = |\mathbf{v}|$ when expressed in terms of the distribution function, one can instead use the following alternative definition in terms of $\varphi$,
\begin{equation} \label{eq:psi_convol2}
	\Delta_{\mathbf{v}} \psi(\mathbf{v},\cdot) = \varphi (\mathbf{v},\cdot) \quad \Leftrightarrow \quad \psi (\mathbf{v},\cdot) = -\frac{1}{4\pi} \int_{\Omega_{\mathbf{v}}} \frac{1}{|\mathbf{v}-\mathbf{v}'|} \varphi (\mathbf{v}',\cdot) d\mathbf{v}',
\end{equation}
which follows from the definition of the Green's function of the Poisson equation and admits the same kernel as for $\varphi$ (up to the scaling factor $1/4\pi$).
Therefore, one could use \eqref{eq:coulomb_tensorprod} to reduce the $\mathcal{O}(N_v^5)$ storage and computational costs that are attributed to the 5D tensor $T$.
For example, following \cite{losilla2012} results in a $\mathcal{O}(N_v^2 N_s)$ storage and $\mathcal{O}(N_v^3 N_s)$ operations, where $N_s$ denotes the number of quadrature points to evalute the integral over $s$.
Note that the aforementioned costs hold when the sums arising from inserting \eqref{eq:coulomb_tensorprod} and the basis expansions into the convolutions are computed in an efficient order: This is made possible by the fact that we consider convolutions that are carried out with $\mathbf{v} \in \partial \Omega_{\mathbf{v}}$ and $\mathbf{v}' \in \Omega_v$.
In contrast, \cite{losilla2012} considers convolutions with both $\mathbf{v},\mathbf{v}' \in \Omega_{\mathbf{v}}$, for which one would have a storage cost of $\mathcal{O}(N_v^3 N_s)$ and a computational cost of $\mathcal{O}(N_v^4 N_s)$, which is comparable to the most intensive computational cost of our scheme, see Sections \ref{sec:L-equation_galerkin} and \ref{sec:costs_summary}.

\subsubsection{Alternative ways to compute the Rosenbluth potentials}
Before proceeding further, we mention here other alternatives to compute the Rosenbluth potentials.
For example, one may solve the linear system \eqref{eq:inhomopoisson_tensorsys} by using a suitable preconditioner when the system becomes ill-conditioned, as would be the case when using B-splines of higher orders.
With certain preconditioners, one can convert the tensor linear system \eqref{eq:inhomopoisson_tensorsys} to a tensor Sylvester equation, which in turn can be solved via the tensor CG method outlined in Algorithm \ref{alg:conjgrad_tensorsys} in Appendix~\ref{appendix:tensor_system2} (the operator $\mathcal{A}$ is to be modified accordingly) or other suitable Sylvester solvers \cite{Zhang2021}.
An example of such a preconditioner is the Cholesky factor of the mass matrix.
The Cholesky factor of a symmetric positive definite, sparse banded matrix (such as the mass matrix) is sparse and banded with identical bandwidth, such that using a Cholesky preconditioner in this case ultimately effects a similar $\mathcal{O}(N_v^{d_{\mathbf{v}}}kn)$ computational cost as in the absence of a preconditioner.
Alternatively, one could avoid solving the Poisson problem altogether and instead compute the Rosenbluth potentials by computing the convolutions using fast multipole methods (FMM) for the Coulomb kernel $|\mathbf{v}|^{-1}$, whereby the second Rosenbluth potential $\psi$ is to be computed as the convolution in \eqref{eq:psi_convol2} using the Coulomb kernel instead of the convolution in \eqref{eq:rosenbluths_convols} using the kernel $|\mathbf{v}|$.
In contrast to the $\mathcal{O}(N_v^{2d_{\mathbf{v}}})$ computational cost for a naive computation of the convolution, FMM can be done in $\mathcal{O}(N_v^{d_{\mathbf{v}}} \log N_v)$ operations, and there also exist efficient $\mathcal{O}(N_v^{d_{\mathbf{v}}})$ schemes \cite{Shanker2007}.
Regardless, we highlight that computing the Rosenbluth potentials does not make up the most computationally intensive part of our scheme, see Sections \ref{sec:L-equation_galerkin} and \ref{sec:costs_summary}.

\subsection{Solving the $L$-equation} \label{sec:L-equation_galerkin}
Writing out the full PDE \eqref{eq:L-equations} in the $L$-step of the BUG integrator, we have
\begin{equation} \label{eq:L-equations_full}
\begin{split}
	\partial_t L_{i'_1} &= \sum_{i_1=1}^{r_0} \left( -\mathbf{e}^{3}_{i'_1 i_1} \cdot \mathbf{v} L_{i_1} + \mathbf{e}^{4}_{i'_1 i_1}[L] \cdot \nabla_{\mathbf{v}} L_{i_1} \right) \\
	&\hspace{0.4cm} + \frac{1}{\mathrm{Kn}} \sum_{i_1=1}^{r_0} \sum_{j_1=1}^{r_0} \bigg( \inprod{X^{0}_{i'_1}}{X^{0}_{i_1} X^{0}_{j_1}}{\mathbf{x}} \nabla_{\mathbf{v}} \cdot \big[ L_{i_1} \nabla_{\mathbf{v}} \varphi_{j_1} - H_{\mathbf{v}} \psi_{j_1} \nabla_{\mathbf{v}} L_{i_1} \big] \bigg),
\end{split}
\end{equation}
where the coefficients $\mathbf{e}^{3}_{i'_1 i_1}$ and $\mathbf{e}^{4}_{i'_1 i_1}$ are defined as in \eqref{eq:L-equations}.
As with the $\mathbf{v}$-space Poisson equations, we also solve \eqref{eq:L-equations_full} using the Galerkin finite element method (FEM).
The boundary conditions on $L_{i'_1}$ are inherited from those on $f$, see \eqref{eq:fokker-planck_naturalbc}:
\begin{equation} \label{eq:fokker-planck_naturalbc_Lstep}
	L_{i_1}(\mathbf{v},t) \nabla_{\mathbf{v}} \varphi_{j_1}(\mathbf{v},t) - H_{\mathbf{v}} \psi_{j_1}(\mathbf{v},t) \nabla_{\mathbf{v}} L_{i_1}(\mathbf{v},t) = 0, \quad \text{for all } \mathbf{v} \in\partial \Omega_{\mathbf{v}} \text{ and } t \in [0,t^*].
\end{equation}
The weak form of \eqref{eq:L-equations_full} reads:
\begin{equation} \label{eq:fokker-planck_weak}
\begin{split}
	\int_{\Omega_{\mathbf{v}}} \phi \partial_t L_{i'_1} d\mathbf{v} &= \sum_{i_1 = 1}^{r_0}\left( -\mathbf{e}^{3}_{i'_1 i_1} \cdot \int_{\Omega_{\mathbf{v}}} \phi \mathbf{v} L_{i_1} \, d\mathbf{v} + \mathbf{e}^{4}_{i'_1 i_1}[L] \cdot \int_{\Omega_{\mathbf{v}}} \phi \nabla_{\mathbf{v}} L_{i_1} \, d\mathbf{v} \right) \\
	&\hspace{0.4cm}- \frac{1}{\mathrm{Kn}} \sum_{i_1 = 1}^{r_0} \sum_{j_1 = 1}^{r_0} \inprod{X^{0}_{i'_1}}{X^{0}_{i_1} X^{0}_{j_1}}{\mathbf{x}} \int_{\Omega_{\mathbf{v}}} \nabla_{\mathbf{v}} \phi \cdot \big[ L_{i_1} \nabla_{\mathbf{v}} \varphi_{j_1} - H_{\mathbf{v}} \psi_{j_1} \nabla_{\mathbf{v}} L_{i_1} \big] \, d\mathbf{v},
\end{split}
\end{equation}
where $i'_1 = 1,\hdots,r$.
We seek for each $i'_1$ the solution $L_{i'_1}$ that satisfies \eqref{eq:fokker-planck_weak} for all $\phi$, where both $L_{i'_1}(\mathbf{v},\cdot)$ and $\phi(\mathbf{v})$ along with their weak first derivatives are square-integrable functions on $\Omega_{\mathbf{v}}$.
Expanding $L_{i'_1}(\mathbf{v},\cdot)$ in a B-spline basis in $\mathbf{v}$ and inserting $\phi (\mathbf{v}) = B_{\ell'_1}(v_x) B_{\ell'_2}(v_y) B_{\ell'_3}(v_z)$ into \eqref{eq:fokker-planck_weak} results in the following linear system of equations for the B-spline coefficients:
\begin{equation} \label{eq:L-equations2}
\begin{split}
	\sum_{\ell_1,\ell_2,\ell_3} & \mathsf{M}_{\ell'_1 \ell_1} \mathsf{M}_{\ell'_2 \ell_2} \mathsf{M}_{\ell'_3 \ell_3} \frac{d}{dt} L_{\ell_1 \ell_2 \ell_3 i'_1} \\
	& = \sum_{i_1} \sum_{\ell_1 \ell_2 \ell_3} L_{\ell_1 \ell_2 \ell_3 i_1}  \Bigg[ - \mathbf{e}^{3}_{i'_1 i_1} \cdot
\begin{pmatrix}
	\Bar{\mathsf{M}}_{\ell'_1 \ell_1} \mathsf{M}_{\ell'_2 \ell_2} \mathsf{M}_{\ell'_3 \ell_3} \\
	\mathsf{M}_{\ell'_2 \ell_2} \Bar{\mathsf{M}}_{\ell'_2 \ell_2} \mathsf{M}_{\ell'_3 \ell_3} \\
	\mathsf{M}_{\ell'_1 \ell_1} \mathsf{M}_{\ell'_2 \ell_2} \Bar{\mathsf{M}}_{\ell'_3 \ell_3}
\end{pmatrix}
	+ \mathbf{e}^{4}_{i'_1 i_1}[L] \cdot
\begin{pmatrix}
	\Tilde{\mathsf{M}}_{\ell'_1 \ell_1} \mathsf{M}_{\ell'_2 \ell_2} \mathsf{M}_{\ell'_3 \ell_3} \\
	\mathsf{M}_{\ell'_2 \ell_2} \Tilde{\mathsf{M}}_{\ell'_2 \ell_2} \mathsf{M}_{\ell'_3 \ell_3} \\
	\mathsf{M}_{\ell'_1 \ell_1} \mathsf{M}_{\ell'_2 \ell_2} \Tilde{\mathsf{M}}_{\ell'_3 \ell_3}
\end{pmatrix}
	\Bigg] \\
	& \hspace{0.5cm} - \frac{1}{\mathrm{Kn}} \sum_{i_1 j_1} \left< X^0_{i'_1}, X^0_{i_1} X^0_{j_1} \right>_x \left(C[L, L]\right)_{\ell'_1 \ell'_2 \ell'_3 i_1 j_1},
\end{split}
\end{equation}
where $i_1,j_1 = 1,\hdots r_0$; $\ell'_p,\ell_p = 1,\hdots,N_v$ for $p = 1,2,3$ on both sides of the equation (in contrast to \eqref{eq:inhomopoisson_tensorsys}) and $C[L,L]$ represents the collision term projected onto the space of B-splines of order $k$.
The matrices $\mathsf{M}$, $\Bar{\mathsf{M}}$, and $\Tilde{\mathsf{M}}$ are defined as:
\begin{equation} \label{eq:galerkinmatrices}
	\mathsf{M}_{\ell' \ell} := \int B_{\ell'}(v) B_{\ell}(v) \, dv, \quad \Bar{\mathsf{M}}_{\ell' \ell} := \int B_{\ell'}(v) v B_{\ell}(v) \, dv, \quad \Tilde{\mathsf{M}}_{\ell' \ell} := \int B_{\ell'}(v) \frac{d B_{\ell}}{dv}(v) \, dv,
\end{equation}
where each of the integrals is over $[-v_{\mathrm{max}},v_{\mathrm{max}}]$.
Throughout the simulation, we store the B-spline coefficients instead of the function values in memory, and solve \eqref{eq:L-equations2} at each timestep.

We first address the computational costs of solving \eqref{eq:L-equations2} without $C[L,L]$.
The sequences of matrices are to be applied on the coefficient tensor $L$ as $m$-mode products, which incurs a computational cost of $\mathcal{O}(N_v^3 kr)$ for B-splines of order $k$.
Furthermore, applying $\mathbf{e}^{3}$ and $\mathbf{e}^{4}$ on $L$ requires $\mathcal{O}(N_v^3 r^2)$ operations, as they arise from integrating over $\mathbf{x}$ in the DLRA scheme.
In a similar vein, the tensor contraction between $\inprod{X^0}{X^0 X^0}{\mathbf{x}}$ and $C[L,L]$ costs $\mathcal{O}(N_v^3 r^3)$ operations.
Solving \eqref{eq:L-equations2} can be done using Algorithm \ref{alg:multilinear_system} (with $d = 3$) in $\mathcal{O}(N_v^3 kr)$ operations using a sparse iterative solver; note that this computational cost increases proportionally with the rank $r$, since $i'_1 = 1,\hdots,r$.
Moving on to the projected collision term $C[L,L]$, the elements of $C[L,L]$ are given by,
\begin{equation} \label{eq:colltermL}
\begin{split}
	& \hspace{-0.8cm} \left(C[L,L]\right)_{\ell'_1 \ell'_2 \ell'_3 i_1 j_1} = \sum_{\ell_1 \ell_2 \ell_3} L_{\ell_1 \ell_2 \ell_3 i_1}  \sum_{k_1 k_2 k_3} \Bigg[ \varphi_{k_1 k_2 k_3 j_1} \left( \mathsf{T}^{101}_{\ell'_1 \ell_1 k_1} \mathsf{T}^{000}_{\ell'_2 \ell_2 k_2} \mathsf{T}^{000}_{\ell'_3 \ell_3 k_3} + \{2,1,3\} + \{3,2,1\} \right) \\
	&\hspace{1.0cm} - \psi_{k_1 k_2 k_3 j_1} \bigg( \left( \mathsf{T}^{112}_{\ell'_1 \ell_1 k_1} \mathsf{T}^{000}_{\ell'_2 \ell_2 k_2} \mathsf{T}^{000}_{\ell'_3 \ell_3 k_3} + \{2,1,3\} + \{3,2,1\} \right) + \Big(\mathsf{T}^{101}_{\ell'_1 \ell_1 k_1} \mathsf{T}^{011}_{\ell'_2 \ell_2 k_2} \mathsf{T}^{000}_{\ell'_3 \ell_3 k_3} \\
	&\hspace{3.5cm} + \{1,3,2\} + \{2,1,3\} + \{3,1,2\} + \{2,3,1\} + \{3,2,1\} \Big) \bigg) \Bigg],
\end{split}
\end{equation}
where $\varphi_{k_1 k_2 k_3 j_1}$ and $\psi_{k_1 k_2 k_3 j_1}$ are the B-spline coefficients of the Rosenbluth potentials of $L_{j_1}(\mathbf{v},\cdot)$, the 3D tensors $\mathsf{T}^{s_1 s_2 s_3}$ with $s_1,s_2,s_3 = 0,1,2$ are defined as
\begin{linenomath}
\begin{equation*}
	\mathsf{T}^{s_1 s_2 s_3}_{\ell' \ell k} := \int \frac{d^{(s_1)}B_{\ell'}}{dv^{(s_1)}} \, \frac{d^{(s_2)}B_{\ell}}{dv^{(s_2)}} \, \frac{d^{(s_3)} B_{k}}{dv^{(s_3)}} dv,
\end{equation*}
\end{linenomath}
and the triplet $\{\sigma_1,\sigma_2,\sigma_3\}$ for $\sigma_1,\sigma_2,\sigma_3 = 1,2,3$ within each pair of parentheses denotes swapping the indices of the explicitly written term as follows:
\begin{linenomath}
\begin{equation*}
	(\ell'_1,\ell_1,k_1) \leftrightarrow (\ell'_{\sigma_1}, \ell_{\sigma_1}, k_{\sigma_1}), \quad
	(\ell'_2,\ell_2,k_2) \leftrightarrow (\ell'_{\sigma_2}, \ell_{\sigma_2}, k_{\sigma_2}), \quad
	(\ell'_3,\ell_3,k_3) \leftrightarrow (\ell'_{\sigma_3}, \ell_{\sigma_3}, k_{\sigma_3}).
\end{equation*}
\end{linenomath}
As a consequence of the non-linearity of the FP collision term, one must deal with 3D tensors of the form $\mathsf{T} \in \mathR^{N_v \times N_v \times N_v}$ along each dimension.
These tensors are to be applied on products of $L$ and $\varphi$ or $L$ and $\psi$ using sequences of $m$-mode products, forming high-dimensional intermediate tensors, which should then be contracted.

The order of performing the $m$-mode products and tensor contraction dominates the computational and storage costs for solving \eqref{eq:L-equations2}.
In particular, two different orders are possible:
\begin{linenomath}
\begin{align}
	& d_{\ell'_1 \ell'_2 \ell'_3 i_1 j_1} = \sum_{\ell_1 k_1} \mathsf{T}_{\ell'_1 \ell_1 k_1} \sum_{k_2 \ell_3} \left[ \sum_{\ell_2} \left( \Tilde{d}_{\ell_1 \ell_2 \ell_3 i_1} \mathsf{T}_{\ell'_2 \ell_2 k_2} \right) \sum_{k_3} \left( \Bar{d}_{k_1 k_2 k_3 j_1} \mathsf{T}_{\ell'_3 \ell_3 k_3} \right) \right], \label{eq:colltermLstep1} \\
	& d_{\ell'_1 \ell'_2 \ell'_3 i_1 j_1} = \sum_{\ell_2 \ell_3 k_1} \left[ \sum_{\ell_1} \left( \Tilde{d}_{\ell_1 \ell_2 \ell_3 i_1} \mathsf{T}_{\ell'_1 \ell_1 k_1} \right) \right] \left[ \sum_{k_2} \mathsf{T}_{\ell'_2 \ell_2 k_2} \sum_{k_3} \left( \Bar{d}_{k_1 k_2 k_3 j_1} \mathsf{T}_{\ell'_3 \ell_3 k_3} \right) \right], \label{eq:colltermLstep2}
\end{align}
\end{linenomath}
for general tensors $d$, $\Tilde{d}$, and $\Bar{d}$ of appropriate dimensions.
With B-splines of order $k$, the tensors $\mathsf{T}$ are banded such that $\mathsf{T}_{\ell' \ell m} = 0$ when $|\ell' - \ell| > k-1$ or $|\ell ' - m| > k-1$ holds, and thus take up $\mathcal{O}(N_v k^2)$ storage.
It is simple to show that the procedure \eqref{eq:colltermLstep1} is dominated by $\mathcal{O}(N_v^4 k^2 r^2)$ operations and an $\mathcal{O}(N_v^4 r^2)$ storage, in contrast to the $\mathcal{O}(N_v^3 k^3 r^2)$ operations and $\mathcal{O}(N_v^3 (r^2 + k^2 r))$ storage that are incurred for \eqref{eq:colltermLstep2}.
The disadvantage of procedure \eqref{eq:colltermLstep1} for a local basis such as B-splines is that the sparsity due to the indices $\ell_3$ and $k_2$ ---which arise from the banded tensors $\mathsf{T}$--- is prematurely lost when summing over them during the intermediate calculations, whereas in \eqref{eq:colltermLstep2} the sparsity is preserved and fully exploited throughout the intermediate calculations to lower computational as well as storage costs until the triple contraction in the final step.
We remark however that, for Galerkin methods with general bases, the procedure \eqref{eq:colltermLstep1} is in fact preferable over \eqref{eq:colltermLstep2}, as the former requires $\mathcal{O}(N_v^6 r^2)$ operations along with an $\mathcal{O}(N_v^4 r^2)$ storage, whereas the latter incurs $\mathcal{O}(N_v^6 (r^2+r))$ operations and an $\mathcal{O}(N_v^5 r)$ storage.

\subsection{Evaluating inner products over $\mathbf{v}$} \label{sec:discrete_v_dlra_innerprods}
In the DLRA scheme, one must compute inner products in $\mathbf{v}$-space in order to acquire coefficients for the $K$- and $S$-equations, but also to compute the updated low-rank factor via the QR-decomposition following the $L$-step.
Expanding $V_{i'_2}$ in a B-spline basis yields:
\begin{equation}
\begin{split} \label{eq:integral_vfuncs1}
	\inprod{V_{i'_2}}{\mathbf{v}V_{i_2}}{\mathbf{v}} &= \sum_{\ell'_1 \ell'_2 \ell'_3} V_{\ell'_1 \ell'_2 \ell'_3 i'_2} \sum_{\ell_1 \ell_2 \ell_3} V_{\ell_1 \ell_2 \ell_3 i_2}
	\begin{pmatrix}
		\Bar{\mathsf{M}}_{\ell'_1 \ell_1} \mathsf{M}_{\ell'_2 \ell_2} \mathsf{M}_{\ell'_3 \ell_3} \\
		\mathsf{M}_{\ell'_1 \ell_1} \Bar{\mathsf{M}}_{\ell'_2 \ell_2} \mathsf{M}_{\ell'_3 \ell_3} \\
		\mathsf{M}_{\ell'_1 \ell_1} \mathsf{M}_{\ell'_2 \ell_2} \Bar{\mathsf{M}}_{\ell'_3 \ell_3}
	\end{pmatrix}, \\
	\inprod{V_{i'_2}}{\nabla_{\mathbf{v}} V_{i_2}}{\mathbf{v}} &= \sum_{\ell'_1 \ell'_2 \ell'_3} V_{\ell'_1 \ell'_2 \ell'_3 i'_2} \sum_{\ell_1 \ell_2 \ell_3} V_{\ell_1 \ell_2 \ell_3 i_2}
	\begin{pmatrix}
		\Tilde{\mathsf{M}}_{\ell'_1 \ell_1} \mathsf{M}_{\ell'_2 \ell_2} \mathsf{M}_{\ell'_3 \ell_3} \\
		\mathsf{M}_{\ell'_1 \ell_1} \Tilde{\mathsf{M}}_{\ell'_2 \ell_2} \mathsf{M}_{\ell'_3 \ell_3} \\
		\mathsf{M}_{\ell'_1 \ell_1} \mathsf{M}_{\ell'_2 \ell_2} \Tilde{\mathsf{M}}_{\ell'_3 \ell_3}
	\end{pmatrix}, \\
	\inprod{V_{i'_2}}{C[V_{i_2},V_{j_2}]}{\mathbf{v}} &= \sum_{\ell'_1 \ell'_2 \ell'_3} V_{\ell'_1 \ell'_2 \ell'_3 i'_2} (C[V,V])_{\ell'_1 \ell'_2 \ell'_3 i_2 j_2},
\end{split}
\end{equation}
where the matrices $\mathsf{M}$, $\Bar{\textsf{M}}$, and $\Tilde{\mathsf{M}}$ are defined as in \eqref{eq:galerkinmatrices}, and $C[V,V] \in \mathR^{N_v \times N_v \times N_v \times r \times r}$ is defined analogously to $C[L,L]$ from \eqref{eq:colltermL}.
Each of the inner products over $\mathbf{v}$ in the $K$- and $S$-equations \eqref{eq:K-equations} and \eqref{eq:S-equations} are to be evaluated using \eqref{eq:integral_vfuncs1}, where the matrices are to applied on one of the coefficient tensors in sequences of $m$-mode products.
For order-$k$ B-splines, this corresponds to a computational cost of $\mathcal{O}(N_v^3 (r^2 + k r))$ for $\inprod{V}{\mathbf{v} V}{\mathbf{v}}$ and $\inprod{V}{\nabla_{\mathbf{v}} V}{\mathbf{v}}$, as the matrices can be precomputed once and reused throughout the simulation.
On the other hand, one must first compute $C[V,V]$ at each timestep before computing $\inprod{V}{C[V,V]}{\mathbf{v}}$ using \eqref{eq:integral_vfuncs1}.
Computing $C[V,V]$ costs $\mathcal{O}(N_v^3 k^3 r^2)$ operations and consumes $\mathcal{O}(N_v^3 (r^2 + k^2 r))$ storage
(see \eqref{eq:colltermLstep2} and related discussion).
For $r < k^3$, the computational cost of computing $C[V,V]$ outweighs the $\mathcal{O}(N_v^3 r^3)$ cost of the tensor contraction in the last line of \eqref{eq:integral_vfuncs1}; for $r \sim k^3$ the two costs are comparable, while the tensor contraction dominates when $r > k^3$. 
With regards to the storage, the storage cost for $C[V,V]$ overweighs the $\mathcal{O}(r^3)$ cost for $\inprod{V}{C[V,V]}{\mathbf{v}}$. 

In addition to the three inner products in \eqref{eq:integral_vfuncs1}, one must also evaluate inner products of the general form $\inprod{u_{i'}}{u_{i}}{\mathbf{v}}$ (such as during the QR-decomposition following the $L$-step \eqref{eq:Lstep}), where $u_{i} \equiv u_i(\mathbf{v})$ and $i',i = 1,\hdots,r$.
Expanding $u_{i'}$ and $u_{i}$ in a basis, one has:
\begin{equation} \label{eq:integral_vfuncs2}
\begin{split}
	& \inprod{u_{i'}}{u_{i}}{\mathbf{v}} = \sum_{\ell'_1 \ell'_2 \ell'_3} u_{\ell'_1 \ell'_2 \ell'_3 i'} \sum_{\ell_1 \ell_2 \ell_3} u_{\ell_1 \ell_2 \ell_3 i} \mathsf{M}_{\ell'_1 \ell_1} \mathsf{M}_{\ell'_2 \ell_2} \mathsf{M}_{\ell'_3 \ell_3} = \inprod{\mathrm{vec}\big(u^{[:,i']}\big)}{\mathrm{vec}\big(u^{[:,i]}\big)}{\mathsf{M}}, \\
	& \inprod{\mathrm{vec}\big(u^{[:,i']}\big)}{\mathrm{vec}\big(u^{[:,i]}\big)}{\mathsf{M}} := \left[ \mathrm{Mat}_{4}(u) \big(\mathsf{M} \otimes \mathsf{M} \otimes \mathsf{M} \big) \mathrm{Mat}_{4}(u)^{\top} \right]_{i' i},
\end{split}
\end{equation}
where $u^{[:,i']} \in \mathR^{N_v \times N_v \times N_v}$ with $u^{[:,i']}_{\ell'_1 \ell'_2 \ell'_3} := u_{\ell'_1 \ell'_2 \ell'_3 i'}$ (similarly for $u^{[:,i]}$), and $\mathrm{Mat}_{4}(u) \in \mathR^{r \times N_v^3}$ matricises the coefficient tensor $u \in \mathR^{N_v \times N_v \times N_v \times r}$ along the 4th mode (which is of size $r$), see \cite{KoldaBader2009} for more details on the matricisation operator.
From \eqref{eq:integral_vfuncs2}, it follows that the orthonormality condition $\inprod{V_{i'}}{V_{i}}{\mathbf{v}} = \delta_{i' i}$ on the $\mathbf{v}$-dependent low-rank factors $V_{i'} \equiv V_{i'}(\mathbf{v}) = V_{i'}(v_x,v_y,v_z)$ is equivalent to the orthonormality condition $\big<\mathrm{vec}(V^{[:,i']}),\mathrm{vec}(V^{[:,i]})\big>_{\mathsf{M}} = \delta_{i' i}$ on the respective B-spline coefficients.
When storing the coefficients instead of the function values in memory, one must therefore use the inner product $\inprod{\cdot}{\cdot}{\mathsf{M}}$, which is induced by the mass matrix $\mathsf{M} \otimes \mathsf{M} \otimes \mathsf{M}$, instead of $\inprod{\cdot}{\cdot}{\mathbf{v}}$.
However, QR implementations in standard libraries are designed for the standard inner product of two vectors, which is induced by the identity matrix.
Therefore, one would generally need to implement a custom QR implementation with respect to $\inprod{\cdot}{\cdot}{\mathsf{M}}$.
Alternatively, one can make use of the Cholesky factor of the mass matrices, which we adopt in this work: The procedure is given in Appendix~\ref{appendix:U-orthonormal_basis} and Algorithm \ref{alg:U-orthonormal_basis}.
As with $\mathsf{M}$, its Cholesky factor $\mathsf{L}$, which satisfies $\mathsf{M} = \mathsf{L} \mathsf{L}^{\top}$, can be computed once beforehand and reused throughout the simulation.
The computational cost for computing an orthonormal basis with respect to $\inprod{\cdot}{\cdot}{\mathsf{M}}$ as described in Algorithm \ref{alg:U-orthonormal_basis} is $\mathcal{O}(N_v^3 (r^2 + k r))$.

\section{Summary of the main steps and computational costs} \label{sec:costs_summary}
Before proceeding further to the numerical experiments, we first recap here the main steps of the rank-adaptive BUG integrator applied to the VPFP system, together with the most dominant computational costs.
To this end, we stress that the projections that have been used to derive the $K$-, $L$-, and $S$-steps in the DLRA scheme do not remove the dependence of these steps on the variables that have been projected away.
In particular, in the $K$-step \eqref{eq:K-equations}, not only does one compute $\nabla_{\mathbf{x}} K$ and $\mathbf{E}[K]$, but one must still compute $\nabla_{\mathbf{v}} V$ and the projected collision term $C[V,V]$, since these appear in \eqref{eq:K-equations} through the coefficients.
Likewise, in the $L$-step, one need still compute $\nabla_{\mathbf{x}} X$ and $\mathbf{E}[X]$ in addition to $\nabla_{\mathbf{v}} L$ and $C[L,L]$, as these appear in the coefficients in \eqref{eq:L-equations}.
Analogously, in the $S$-step, one must compute $\nabla_{\mathbf{x}} X$, $\mathbf{E}[X]$, $\nabla_{\mathbf{v}} V$, and $C[V,V]$ after having updated $X$ and $V$ following the $K$- and $L$-steps, see Section \ref{sec:BUG_general}. 
With the aforementioned in mind, the main steps in the application of DLRA to the VPFP system are summarised as follows, where we recall that $k \ll N_v$ and $r \ll N_x^3,N_v^3$:
\begin{enumerate}
	\item Compute $\mathbf{E}$ and $\nabla_{\mathbf{x}} K$ or $\nabla_{\mathbf{x}} X$ using FFT. Cost: $\mathcal{O}(r N_x^3 \log N_x)$ operations.
	\item Compute $\varphi$ and $\psi$:
	\begin{enumerate}
		\item Compute boundary coefficients using tensor decomposition \eqref{eq:coulomb_tensorprod} of the Coulomb potential. Cost: $\mathcal{O}(N_v^3 N_s r)$ operations for an $N_s$-point quadrature.
		\item Solve the linear system \eqref{eq:inhomopoisson_tensorsys} using Algorithm \ref{alg:conjgrad_tensorsys}. Cost: $\mathcal{O}(N_v^3 k n r)$ operations for $n$ CG iterations.
	\end{enumerate}
	Overall cost: $\mathcal{O}(N_v^3 (knr + N_s r))$ operations.
	\item Compute $C[L,L]$ or $C[V,V]$ using \eqref{eq:colltermL} and procedure \eqref{eq:colltermLstep2}. Cost: $\mathcal{O}(N_v^3 k^3 r^2)$ operations.
	\item In \eqref{eq:K-equations} and \eqref{eq:S-equations}, compute $\inprod{V}{\mathbf{v}V}{\mathbf{v}}$, $\inprod{V}{\nabla_{\mathbf{v}}V}{\mathbf{v}}$, and $\inprod{V}{C[V,V]}{\mathbf{v}}$. Cost: $\mathcal{O}(N_v^3 (r^3 + r^2 + kr))$ operations.
	\item In \eqref{eq:L-equations} and \eqref{eq:S-equations}, compute $\inprod{X}{\nabla_{\mathbf{x}}X}{\mathbf{x}}$, $\inprod{X}{\mathbf{E}X}{\mathbf{x}}$, and $\inprod{X}{X,X}{\mathbf{x}}$. Cost: $\mathcal{O}(N_x^3 (r^3 + r^2))$ operations.
	\item In \eqref{eq:K-equations}, \eqref{eq:L-equations2}, and \eqref{eq:S-equations}, form the respective right-hand sides by carrying out all the sums. Costs: $\mathcal{O}(N_x^3(r^3 + r^2))$, $\mathcal{O}(N_v^3(r^3 + r^2 + kr))$, and $\mathcal{O}(r^6 + r^4)$, respectively.
	\item Solve \eqref{eq:L-equations2} for $\frac{d}{dt}L$ using Algorithm \ref{alg:multilinear_system} and a sparse iterative solver. Cost: $\mathcal{O}(N_v^3 k r)$ operations.
	\item Upon integrating the $K$-step \eqref{eq:K-equations} and the the $L$-step \eqref{eq:L-equations2} in $t$, compute the respective thin QR decompositions \eqref{eq:thinQR}, where, after the $L$-step, Algorithm \ref{alg:U-orthonormal_basis} is to be used with the B-spline coefficients. Cost: $\mathcal{O}(N_x^3 r^2)$ and $\mathcal{O}(N_v^3 (r^2 + kr))$ operations, respectively.
	\item Upon integrating the $S$-step \eqref{eq:S-equations}, truncate the rank and form the updated low-rank factors as described in Section \ref{sec:BUG_general}. Cost: $\mathcal{O}((N_{x}^{3} + N_{v}^{3})r^2)$ operations.
\end{enumerate}
Altogether, the computational cost of our scheme scales as $\mathcal{O}(N_v^3(r^3 + k^3 r^2) + N_x^3 r^3)$, which is attributed to computing $\inprod{X}{XX}{\mathbf{x}}$, $\inprod{V}{C[V,V]}{\mathbf{v}}$, and $C[V,V]$ (or $C[L,L]$), all of which arise from the collision term.

\section{Numerical experiments} \label{sec:numerical_experiments}
In this section, we present the results of numerical experiments of dynamical low-rank approximation (DLRA) applied to the non-linear Vlasov--Poisson--Fokker--Planck system (VPFP) in \eqref{eq:vlaspoisfokkplanck_normalized}.
The code was written in the Julia programming language using the libraries FFTW \cite{FFTW05}, BSplineKit \cite{Polanco2021}, CHOLMOD \cite{ChenEtAl2008}, and TensorOperations \cite{TensorOperations}.
We restrict ourselves to a proof of concept of the presented method.
Firstly, we use the full representation of the kernels $A(|\mathbf{v}|) = |\mathbf{v}|^{-1}$ and $A(|\mathbf{v}|) = |\mathbf{v}|$ in \eqref{eq:mass_surface2} to compute the boundary values for $\mathbf{v}$-space Poisson problems of the form \eqref{eq:poisson_vspace}, as opposed to the quadrature-based tensorial approximations in \cite{BERTOGLIO2012,losilla2012}.
Since the B-spline functionalities in \cite{Polanco2021} include sparse data structures for matrices and 3D tensors only, we restrict ourselves to dense data structures to store the intermediate results when computing the projected collision term $C[V,V]$ or $C[L,L]$: Accordingly, we use here the procedure \eqref{eq:colltermLstep1} instead of \eqref{eq:colltermLstep2}.

Kronecker product systems of the form \eqref{eq:large_matrix_system} are solved by using Algorithm \ref{alg:multilinear_system} on the equivalent tensor linear system \eqref{eq:tensor_system}: This is done when inverting mass matrices to compute the boundary coefficients of the Rosenbluth potentials and to evolve the coefficients during the $L$-step in time.
The domain in position space is set to $\Omega_{\mathbf{x}} = \big[0,L\big]^3$ for $L = 2\pi/a$, where the periodicity factor $a$ is specified in each experiment.
The velocity domain in all experiments is set to $\Omega_{\mathbf{v}} = \big[-v_{\mathrm{max}},v_{\mathrm{max}}\big]^3$ with $v_{\mathrm{max}} = 8$.
For time integration, we adopt the four-stage stability-preserving Runge--Kutta method and run the simulations with timestep size $\Delta t = \frac{t_{N_t}-t_0}{N_t}$ for initial time $t = t_0$ until a final time $t = t_{N_t}$, where $N_t+1$ is the total number of timesteps to be taken.
To solve the Poisson equations in $\mathbf{v}$-space, we use the tensor conjugate gradient (CG) method outlined in Algorithm \ref{alg:conjgrad_tensorsys} with a tolerance $\mathrm{tol}_{\mathrm{CG}}$.
For the rank-adaptive BUG integrator, we employ the rank truncation tolerance $\mathrm{tol_{\mathrm{rank}}}$.
Both $\mathrm{tol}_{\mathrm{CG}}$ and $\mathrm{tol}_{\mathrm{rank}}$ are specified in each experiment.

\subsection{Convergence to equilibrium}
The first test for our proposed numerical method is to make sure that the numerical solution to the VPFP system, in the absence of the transport terms, indeed approaches the equilibrium state \eqref{eq:equilibrium_state} for an initial value $f(\mathbf{x},\mathbf{v},0) = f_0(\mathbf{x},\mathbf{v})$ far away from equilibrium.
Thus, we solve here the pure Fokker--Planck (FP) equation for same-species collisions:
\begin{equation} \label{eq:system_equilibrium}
    \partial_t f(\mathbf{x},\mathbf{v},t) = \nabla_{\mathbf{v}} \cdot \big[ f(\mathbf{x},\mathbf{v},t) \nabla_{\mathbf{v}} \varphi (\mathbf{x},\mathbf{v},t) - H_{\mathbf{v}} \psi (\mathbf{x},\mathbf{v},t) \nabla_{\mathbf{v}} f(\mathbf{x},\mathbf{v},t) \big],
\end{equation}
where we have normalized the simulation time $t$ with respect to the Knudsen number.
For the convergence test to equilibrium, we solve \eqref{eq:system_equilibrium} with the following initial value,
\begin{equation} \label{eq:initialvalue_experiment1}
	f_0(\mathbf{x},\mathbf{v}) = \frac{1}{2} \left( \frac{1}{\pi} \right)^{\frac{3}{2}} \Big( e^{- |\mathbf{v}-\mathbf{v}_0|^2} + e^{-|\mathbf{v}+\mathbf{v}_0|^2} \Big),
\end{equation}
where $\mathbf{v}_0 = (1.25,1.25,1.25)$.
That is, the initial value is a normalized sum of two Gaussians that are displaced in all three position directions.
The corresponding equilibrium state is given by \eqref{eq:equilibrium_state} with $\rho(\mathbf{x}) = 1$, $u(\mathbf{x}) = (0,0,0)$, and $T(\mathbf{x}) = \frac{33}{16}$:
\begin{equation} \label{eq:equilibrium_experiment1}
	f_{\mathrm{eq}}(\mathbf{x},\mathbf{v}) \equiv f_{\mathrm{eq}}(\mathbf{v}) = \left( \frac{8}{33\pi} \right)^{\frac{3}{2}} \exp{\left( - \frac{8|\mathbf{v}|^2}{33} \right)}.
\end{equation}
Similar tests have been carried out for numerical methods for the Landau \cite{FILBET2002,Dimarco2015} or Fokker--Planck collision operators \cite{HIRVIJOKI2015,HARDMAN2025}.
In $\mathbf{x}$-space, the periodicity factor is set to $a = 0.5$.
The simulation was run with timestep size $\Delta t = 0.02$ from the initial time $t_0 = 0$ up to the final time $t_{N_t} = 250$.
The degrees of freedom in each component of $\mathbf{x}$ were set to $N_x = 32$.
In one test, the B-spline order was held fixed at $k = 3$, whereby the number of B-splines along each component of $\mathbf{v}$ were set to the values $N_v = 20,30,60$.
In another test, the number of B-splines were set to $N_v = 30$, while the B-spline order was assigned the values $k = 3,4,5,6$.
The simulations were carried out using the tolerances $\mathrm{tol}_{\mathrm{CG}} = 10^{-5}$ and $\mathrm{tol}_{\mathrm{rank}} = 10^{-6}$ for the CG algorithm and rank truncation, respectively.

\begin{figure}[h]
	\centering
	\hspace{-1.1cm}
	\begin{subfigure}{0.40\textwidth}
		\includegraphics[width=\textwidth]{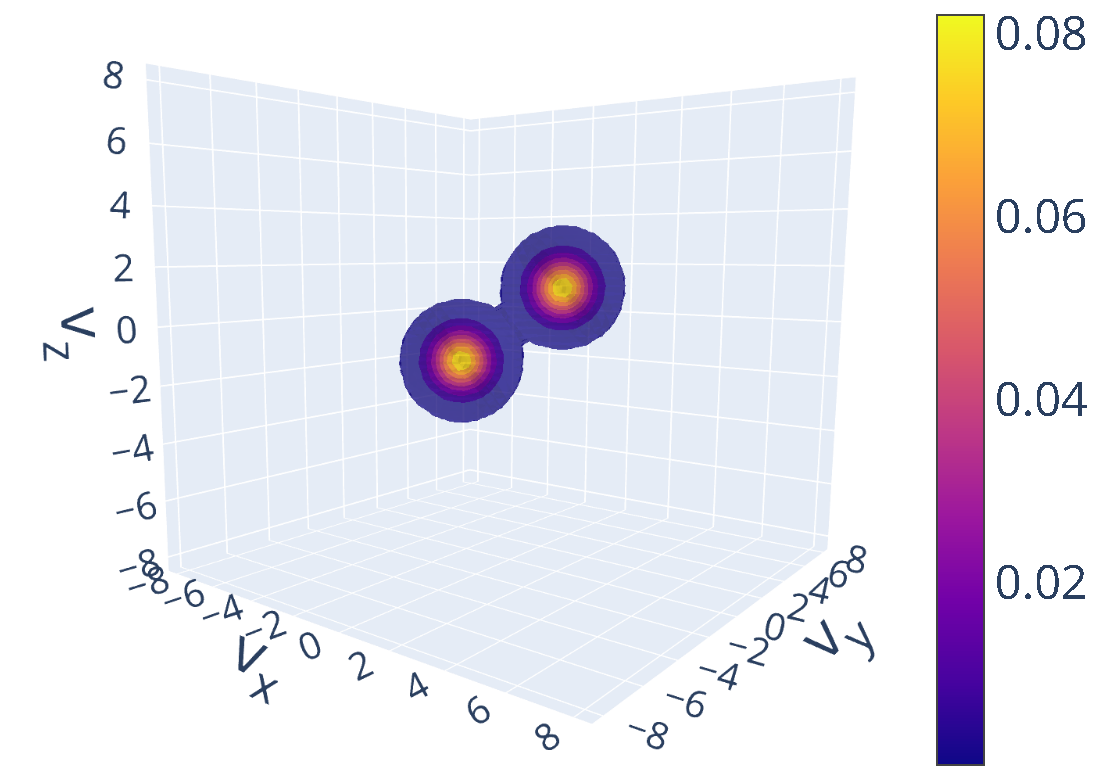}
		\vspace{-5.5cm}
		\caption*{\small $t = 0.02$}
	\end{subfigure}
	\hspace{1.1cm}
	\vspace{5cm}
	\begin{subfigure}{0.40\textwidth}
		\includegraphics[width=\textwidth]{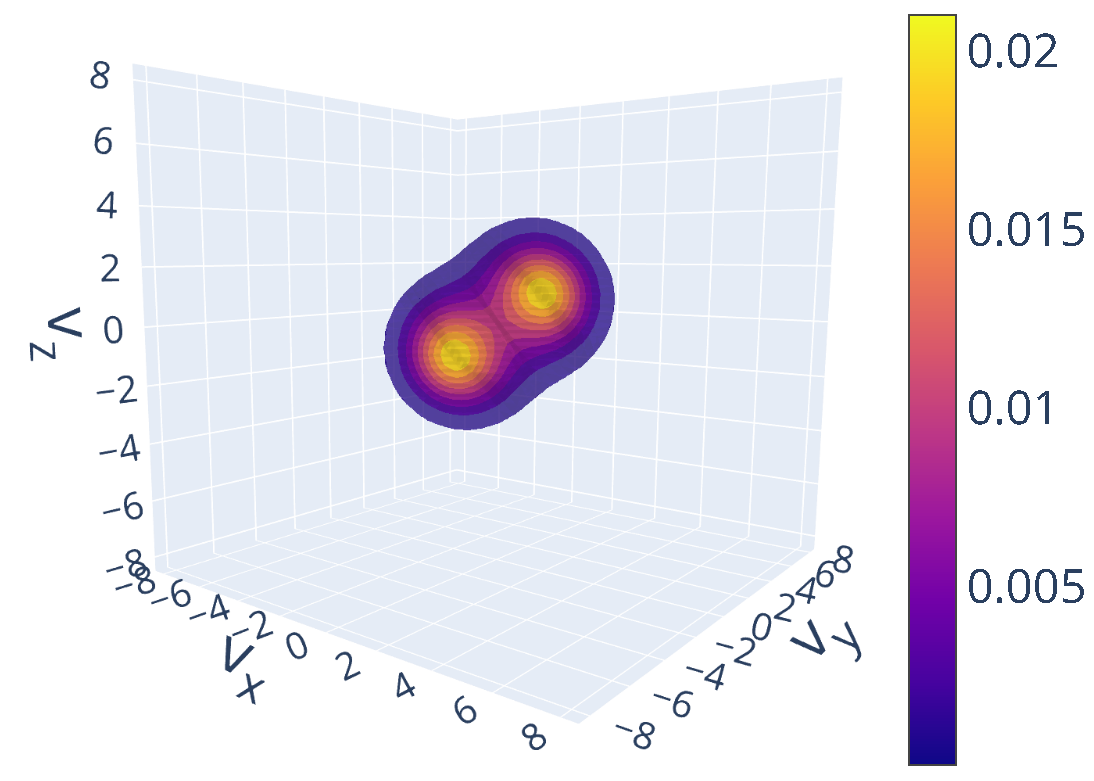}
		\vspace{-5.5cm}
		\caption*{\small $t = 20.0$}
	\end{subfigure} \\
	\hspace{-0.9cm}
	\begin{subfigure}{0.40\textwidth}
		\includegraphics[width=\textwidth]{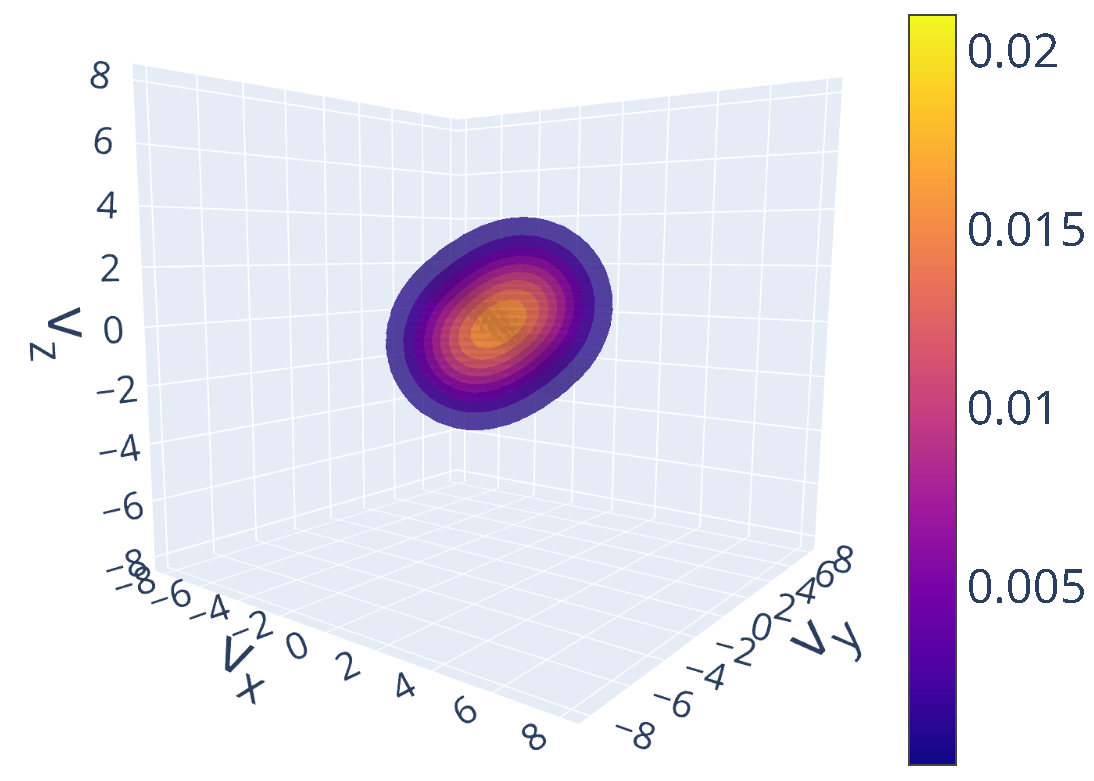}
		\vspace{-5.5cm}		
		\caption*{\small $t = 40.0$}
	\end{subfigure}
	\hspace{0.9cm}
	\begin{subfigure}{0.40\textwidth}
		\includegraphics[width=\textwidth]{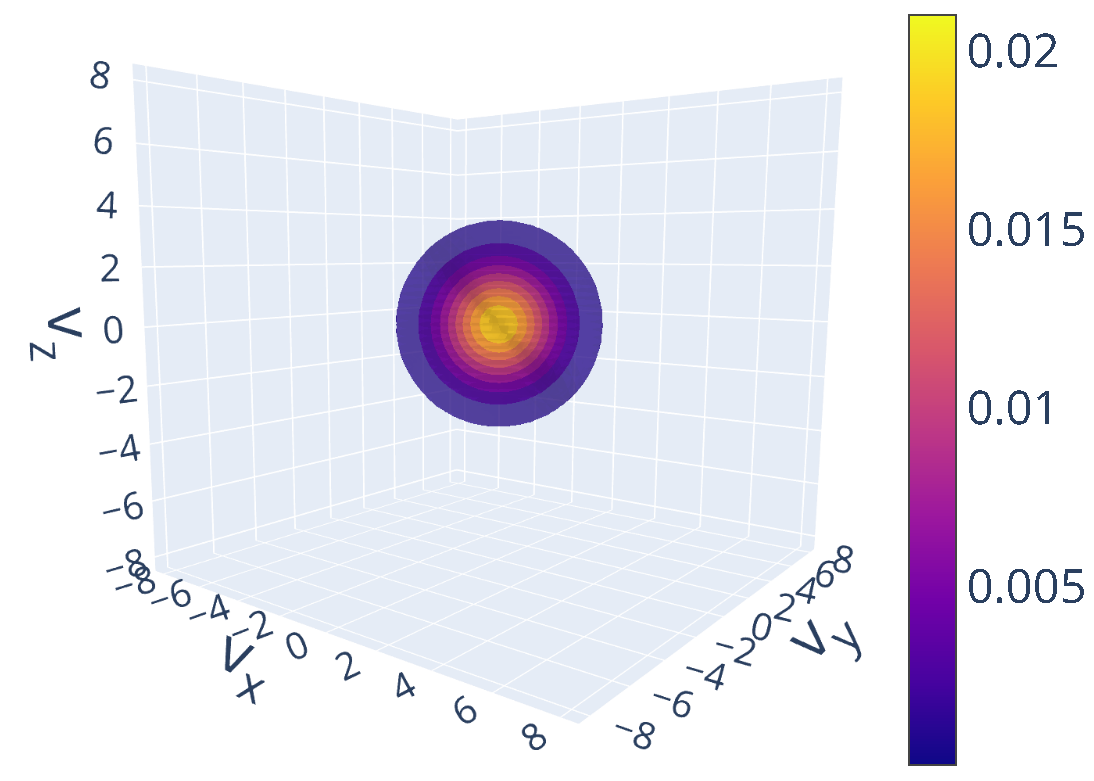}
		\vspace{-5.5cm}
		\caption*{\small $t = 250.0$}
	\end{subfigure}
	\vspace{4.5cm}
	\caption{Plots for Experiment 1: Three-dimensional isosurface plot of the projection of the numerical solution $\int f(\mathbf{x},\mathbf{v},t) \, d\mathbf{x}$ onto $\mathbf{v}$-phase space. The color mapping corresponds to the value of the projected solution.}
	\label{fig:equilibrium_3Dplots}
\end{figure}

\begin{figure}[h]
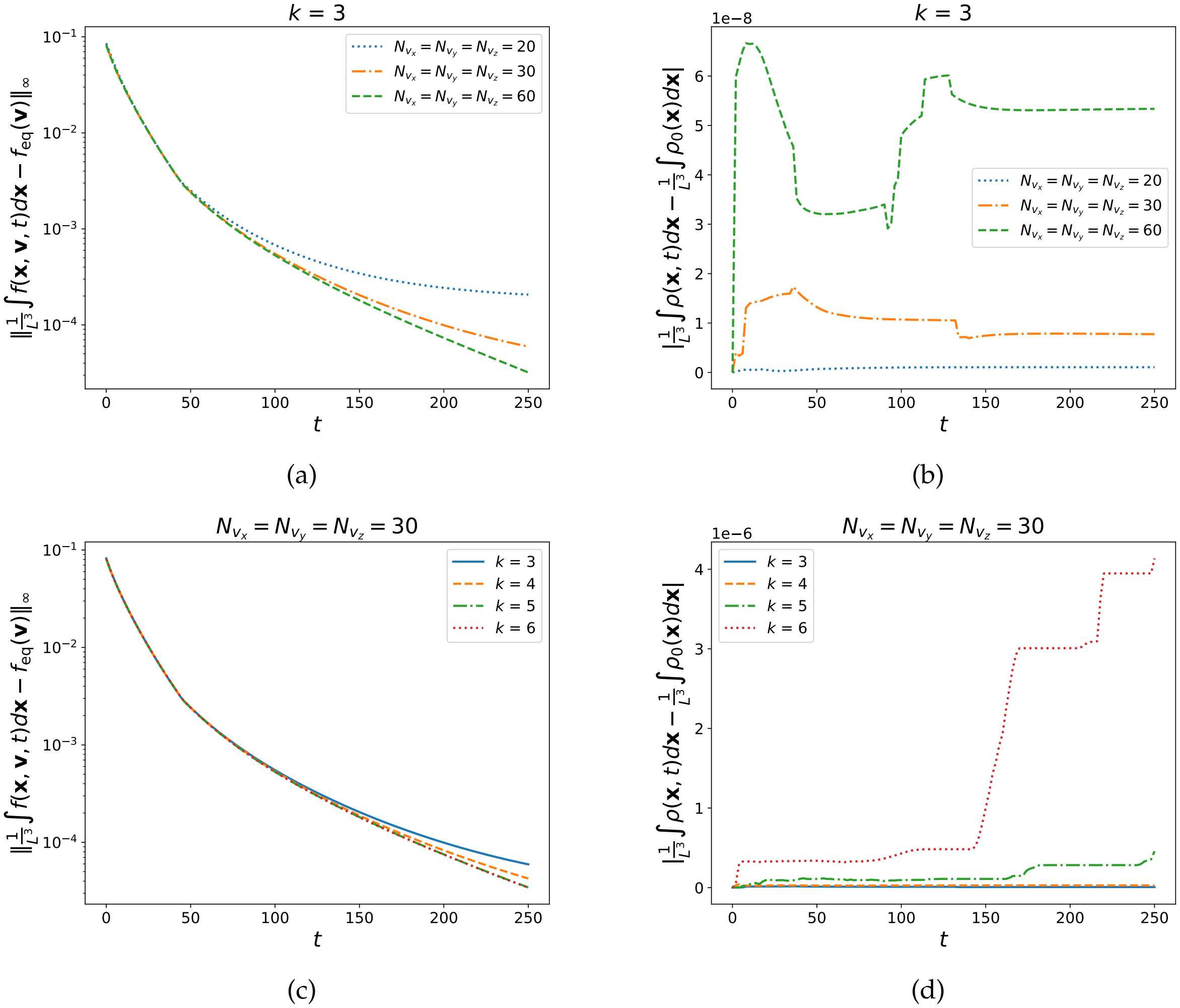

	\centering
	\begin{subfigure}{0.49\textwidth}
		\includesvg[width=\textwidth]{numerical_experiments/equilibrium_rosbluth_order3_Nx32Nv20-60_equilerror}
		\caption{}
		\label{fig:equilibrium_Nvs_equilerror}
	\end{subfigure}
	\begin{subfigure}{0.49\textwidth}
		\includesvg[width=\textwidth]{numerical_experiments/equilibrium_rosbluth_order3_Nx32Nv20-60_masses}
		\caption{}
		\label{fig:equilibrium_Nvs_masses}
	\end{subfigure} \\
	\begin{subfigure}{0.49\textwidth}
		\includesvg[width=\textwidth]{numerical_experiments/equilibrium_rosbluth_order3-6_Nx32Nv30_equilerror}
		\caption{}
		\label{fig:equilibrium_orders_equilerror}
	\end{subfigure}
	\begin{subfigure}{0.49\textwidth}
		\includesvg[width=\textwidth]{numerical_experiments/equilibrium_rosbluth_order3-6_Nx32Nv30_masses}
		\caption{}
		\label{fig:equilibrium_orders_masses}
	\end{subfigure}
	\caption{Plots for Experiment 1. (a) and (b): Distance between the numerical solution $f(\mathbf{x},\mathbf{v},t)$ and the corresponding equilibrium state $f_{\mathrm{eq}}(\mathbf{v})$, and deviation of the normalised mass of the solution from the initial mass for various number of B-splines $N_v$. (c) and (d): Analogous plots for various B-spline orders $k$.}
	\label{fig:equilibrium}
\end{figure}

Since the Fokker--Planck collision operator only acts along the velocity and not the position directions, and $f_0$ as given by \eqref{eq:initialvalue_experiment1} is independent of $\mathbf{x}$, the solution to \eqref{eq:system_equilibrium} inherits the $\mathbf{x}$-independence of the initial value and is consequently of rank one during the entire simulation.
In agreement with this observation, the adaptive BUG integrator maintained the rank at $r = 1$ throughout the simulation.
Figure \ref{fig:equilibrium_3Dplots} shows a 3D isosurface plot, where the color intensity denotes the value of the projection $\int f(\mathbf{x},\mathbf{v},t) d\mathbf{x}$ onto $\mathbf{v}$-space at different simulation times $t$.
It is seen that the two Gaussians approach one another with increasing $t$ and merge, forming a single Gaussian in the center.
More insight into the convergence is provided by Figures \ref{fig:equilibrium_Nvs_equilerror} and \ref{fig:equilibrium_orders_equilerror}, which demonstrate that the $L_{\infty}$-norm of the difference between the normalized projection $L^{-3} \int f(\mathbf{x},\mathbf{v},t) d\mathbf{x}$ and the equilibrium state $f_{\mathrm{eq}}(\mathbf{v})$ decreases with increasing $t$.
Here, the $L_{\infty}$-norm for a function $u : \Omega_{\mathbf{v}} \xrightarrow{} \mathR$ is defined as $\| u \|_{\infty} = \mathrm{max}_{\mathbf{v} \in \Omega_{\mathbf{v}}} u(\mathbf{v})$.
In particular, the effect of the B-spline order $k$ on the numerical solution is marginal compared to that of increasing the resolution $N_v$ in $\mathbf{v}$-space.
Additionally, Figures \ref{fig:equilibrium_Nvs_masses} and \ref{fig:equilibrium_orders_masses} show the evolution of the difference in the (normalised) mass $L^{-3} \int \rho(\mathbf{x},t) d\mathbf{x} - L^{-3} \int \rho_0(\mathbf{x}) d\mathbf{x}$, where $\rho (\mathbf{x},t) = \int f(\mathbf{x},\mathbf{v},t) d\mathbf{v}$ and $\rho_0 (\mathbf{x}) = \int f_0(\mathbf{x},\mathbf{v}) d\mathbf{v}$.
One observes that increasing $k$ worsens the conservation of mass, which also manifests itself in the (at best) marginal improvement in convergence to the equilibrium state:
This is attributed to the appearance of stronger oscillations associated with interpolations using higher-order polynomials, which destroy the positivity of $f$.

\subsection{Linear Landau damping}
For the next numerical experiment, we turn to the known linear Landau damping system consisting of electrons in a constant ion background.
We tackle the VPFP system \eqref{eq:vlaspoisfokkplanck_normalized} with the initial value $f_0$, which is defined as:
\begin{equation} \label{eq:initialvalue_linearlandau}
	f_0(\mathbf{x},\mathbf{v}) = \frac{1}{\left(2\pi\right)^{\frac{3}{2}}} e^{-\left(v_x^2+v_y^2+v_z^2\right)/2} \Big(1 + \alpha \cos(a x) + \alpha \cos(a y) + \alpha \cos(a z)\Big),
\end{equation}
where $\alpha = 0.01$ controls the magnitude of perturbation around the Gaussian equilibrium state and $a = 1$ is the periodicity factor in $\mathbf{x}$-space.
This setup is the 3D variant of the corresponding experiment in \cite{Dimarco2015}.
We run the simulations using timestep size $\Delta t = 5\times 10^{-3}$ from initial time $t_0 = 0$ up to the final time $t_{N_t} = 10$.
We include here the results for the cases $\mathrm{Kn}^{-1} = 0,1,2$, where $\mathrm{Kn}^{-1} = 0$ corresponds to the Vlasov--Poisson (VP) system, which is collisionless, whereas higher values of $\mathrm{Kn}^{-1}$ introduce stronger collisions.
The degrees of freedom in each component of $\mathbf{x}$ were set to $N_x = 32$, whereas those in each component of $\mathbf{v}$ were set to $N_v = 60$ for the collisionless case $\mathrm{Kn}^{-1} = 0$ and $N_v = 30$ for the cases $\mathrm{Kn}^{-1} = 1,2$.
In $\mathbf{v}$-space, we employed B-splines of order $k = 3$.
The simulations were carried out using $\mathrm{tol}_{\mathrm{CG}} = 10^{-5}$ and $\mathrm{tol}_{\mathrm{rank}} = 10^{-5}$.

It is known in the plasma physics community that such a configuration results in an energy transfer from the electric field to the particles, resulting in an exponential decay in the electric energy of the system.
The electric energy decays with time $t$ as $e^{\gamma t}$, where the decay rate $\gamma$ depends on the initial value of the system along with the type of collisions present.
For the initial value given by \eqref{eq:initialvalue_linearlandau}, the decay rate in the absence of collisions ($\mathrm{Kn}^{-1} = 0$) is given by $\gamma \approx -0.85$ \cite{Belaouar2009,Dimarco2015}.
Furthermore, for such an initial value without collisions, the coupling of position and velocity in the transport and Vlasov terms leads to the formation of higher-mode oscillations in the distribution function along $\mathbf{v}$ as $t$ increases.
These oscillations are referred to as filamentations and introduce a higher-rank structure to the distribution function.
The influence of the collision term manifests itself two-fold.
Firstly, collisions result in a slower decay rate in the electric energy; smaller values of $\mathrm{Kn}$ (i.e: stronger collisions) effect $\gamma$ with smaller magnitudes, as observed in \cite{Dimarco2015} for the Landau and \cite{wang2026} for the Dougherty collision terms.
Secondly, collisions prevent the electrons from rapidly changing their velocities and hence repress the oscillations in velocity space, effectively smoothing out the distribution function and reducing the rank thereof.

\begin{figure}[h]
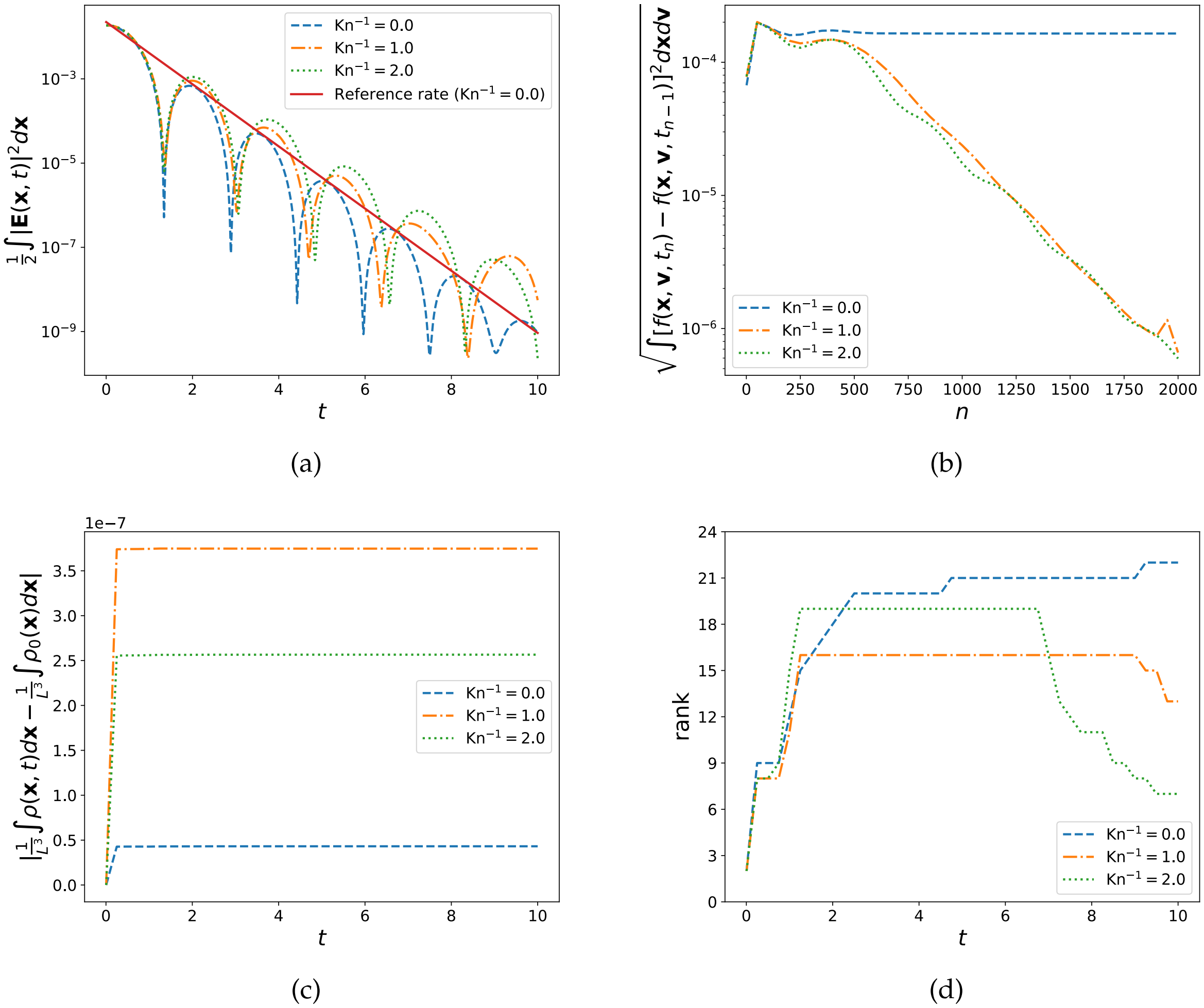

	\begin{subfigure}{0.49\textwidth}
		\includesvg[width=\textwidth]{numerical_experiments/linlan3D_rosbluth_order3_Nx32Nv30_knudsInvs0.0pi-8.0pi_energy}
		\caption{}
		\label{fig:linear-landau-damping_energy}
	\end{subfigure}
	\begin{subfigure}{0.49\textwidth}
		\includesvg[width=\textwidth]{numerical_experiments/linlan3D_rosbluth_order3_Nx32Nv30_knudsInvs0.0pi-8.0pi_L2errors}
		\caption{}
		\label{fig:linear-landau-damping_L2error}
	\end{subfigure} \\
	\begin{subfigure}{0.49\textwidth}
		\includesvg[width=\textwidth]{numerical_experiments/linlan3D_rosbluth_order3_Nx32Nv30_knudsInvs0.0pi-8.0pi_masses}
		\caption{}
		\label{fig:linear-landau-damping_masses}
	\end{subfigure}
	\begin{subfigure}{0.49\textwidth}
		\includesvg[width=\textwidth]{numerical_experiments/linlan3D_rosbluth_order3_Nx32Nv30_knudsInvs0.0pi-8.0pi_ranks}
		\caption{}
		\label{fig:linear-landau-damping_rank}
	\end{subfigure} \\
	\caption{Plots for Experiment 2. (a) Electric energy $\frac{1}{2} \int |\mathbf{E}|^2 d\mathbf{x}$. (b) Distance between solution values $f(\mathbf{x},\mathbf{v},t_n)$ and $f(\mathbf{x},\mathbf{v},t_{n-1})$ at every 100th timestep. (c) Deviation of the normalised mass of the solution from the initial mass. (d) Rank of $f(\mathbf{x},\mathbf{v},t)$.}
	\label{fig:linear-landau-damping}
\end{figure}

Figure \ref{fig:linear-landau-damping_energy} shows the electric energy of the system, defined as the quantity $\frac{1}{2} \int |\mathbf{E}(\mathbf{x},t)|^2 d\mathbf{x}$.
In the Vlasov case $\mathrm{Kn}^{-1} = 0$, the electric energy follows the reference decay rate $\gamma \approx -0.85$, whereas for the Fokker--Planck systems with $\mathrm{Kn}^{-1} = 1,2$, the decay rate decreases with decreasing $\mathrm{Kn}$ (i.e: stronger collisions), as expected.
Also, we plot in Figure \ref{fig:linear-landau-damping_L2error} the $L_2$-norm over $\mathbf{x}$ and $\mathbf{v}$ of the difference between the numerical solution $f(\mathbf{x},\mathbf{v},t_n)$ and $f(\mathbf{x},\mathbf{v},t_{n-1})$ at timesteps $t_n$ and $t_{n-1}$ for the same values of $\mathrm{Kn}$.
The square of this quantity can be computed efficiently by making use of the low-rank decomposition of $f(\mathbf{x},\mathbf{v},t_{n})$ and $f(\mathbf{x},\mathbf{v},t_{n-1})$ with respective ranks $r_{n}$ and $r_{n-1}$, in addition to the orthonormality conditions $\big< X^{n}_{i'_1}, X^{n}_{i_1} \big>_{\mathbf{x}} = \delta_{i'_1 i_1}$ and $\big< V^{n}_{i'_2},V^{n}_{i_2} \big>_{\mathbf{v}} = \delta_{i'_2 i_2}$, as follows:
\begin{linenomath}
\begin{equation*} 
	\int \big(f(t_n) - f(t_{n-1})\big)^2 d\mathbf{x} d\mathbf{v} = \sum_{i'_2 i_1} |S^{n}_{i_1 i'_2}|^2 + \sum_{j'_2 j_1} |S^{n-1}_{j_1 j'_2}|^2 - 2 \sum_{i_2 j_1} \Big( \sum_{i_1} S^{n}_{i_1 i_2} M_{i_1 j_1} \Big) \Big( \sum_{j_2} S^{n-1}_{j_1 j_2} N_{i_2 j_2} \Big),
\end{equation*}
\end{linenomath}
where $M_{i_1 j_1} = \big< X^{n}_{i_1}, X^{n-1}_{j_1} \big>_{\mathbf{x}}$, $N_{i_2 j_2} = \big< V^{n}_{i_2}, V^{n-1}_{j_2} \big>_{\mathbf{v}}$,
and one integrates over $\mathbf{x}$ using the trapezoidal rule and over $\mathbf{v}$ using \eqref{eq:integral_vfuncs2} first to compute $M$ and $N$ before computing their products with $S^{n}$ and $S^{n-1}$.
We note here that the distance between $f(\mathbf{x},\mathbf{v},t_{n})$ and $f(\mathbf{x},\mathbf{v},t_{n-1})$ does not approach zero for the Vlasov system $\mathrm{Kn}^{-1} = 0$.
In contrast to the Vlasov system, the systems $\mathrm{Kn}^{-1} = 1,2$ do display a fall-off towards zero, once again hinting at convergence of $f$ to an equilibrium state in the presence of collisions.
Figure \ref{fig:linear-landau-damping_masses} shows that the normalised mass is conserved throughout the simulation for all $\mathrm{Kn}$ values.
Furthermore, plotted in Figure \ref{fig:linear-landau-damping_rank} is the evolution of the ranks of the solution for $\mathrm{Kn}^{-1} = 0,1,2$.
Initially, all three systems exhibit similar rank growth from the starting rank $r = 2$ to $r = 9$, but deviate from one another starting from $t = 1$.
In particular, the rank for $\mathrm{Kn}^{-1} = 0$ increases gradually, whereas that for $\mathrm{Kn}^{-1} = 1,2$ decreases towards the end of the simulation.
By the end of the simulation, the systems under the influence of stronger collisions (i.e: $\mathrm{Kn}^{-1} = 1,2$) exhibit lower ranks.
Furthermore, a closer look at the electric energy for $\mathrm{Kn}^{-1} = 1$ in Figure \ref{fig:linear-landau-damping_energy} reveals that the energy from $t = 8$ onward in fact deviates from the corresponding decay rate, which is correlated with the high rank in Figure \ref{fig:linear-landau-damping_rank}.
In comparison, the electric energy for $\mathrm{Kn}^{-1} = 2$ maintains the corresponding decay rate throughout the simulation, which is correlated with the low rank at the end.
This discrepancy owes itself to the discretisation in $\mathbf{v}$-space ($N_v = 30$) used for $\mathrm{Kn}^{-1} = 1,2$.
In the case $\mathrm{Kn}^{-1} = 1$, the oscillations due to the Vlasov term are smeared out to a lesser extent by the weaker collisions, such that a higher resolution in $\mathbf{v}$-space is still required to correctly model the evolution of $f$.
In contrast, $f$ in the case $\mathrm{Kn}^{-1} = 2$ is sufficiently smoothened out by the collisions, such that a lower resolution than that in the collisionless case $\mathrm{Kn}^{-1} = 0$ ($N_v = 60$) is enough to maintain the decay rate.
%

\subsection{Two-stream instability}
As the final numerical experiment, we consider the two-stream instability problem from \cite{Einkemmer2018}.
We solve the full VPFP equation \eqref{eq:vlaspoisfokkplanck_normalized} with the initial configuration $f_0$ given by,
\begin{equation} \label{eq:initialvalue_two-stream}
\begin{split}
	f_0(\mathbf{x},\mathbf{v}) &= \frac{1}{4(2\pi)^{\frac{3}{2}}} \left( e^{-(v_x-v_0)^2/2} + e^{-(v_x+v_0)^2/2} \right) \left( e^{-(v_y-v_0)^2/2} + e^{-(v_y+v_0)^2/2} \right) e^{-v_z^2/2} \\
	&\hspace{1.5cm} \times \Big(1 + \alpha \cos(ax) + \alpha \cos(ay)\Big),
\end{split}
\end{equation}
where $v_0 = 2.4$, $\alpha = 10^{-3}$, and $a = 0.2$.
We ran the simulations using timestep size $\Delta t = 0.01$ from the initial time $t_0 = 0$ up to the final time $t_{N_t} = 35$.
The B-spline order in $\mathbf{v}$-space was set to $k = 3$.
The degrees of freedom along each component in $\mathbf{x}$ and $\mathbf{v}$ were $N_x = 32$ and $N_v = 30$, respectively.
The simulations were carried out with CG and rank tolerances $\mathrm{tol}_{\mathrm{CG}} = 10^{-5}$ and $\mathrm{tol}_{\mathrm{rank}} = 10^{-5}$, respectively.
We include here the results for $\mathrm{Kn}^{-1} = 0, \frac{1}{4}, \frac{1}{2}, 1$.

The configuration \eqref{eq:initialvalue_two-stream} describes an unstable equilibrium consisting of two groups of electrons moving with opposite velocities along each of the $v_x$ and $v_y$ directions.
A projection of this initial state onto $(x,v_x)$-space shows two streams centered at $v_x = \pm v_0$ and running along $x$; similarly for a projection onto $(y,v_y)$-space.
Furthermore, a small perturbation is introduced along the $x$- and $y$-directions, which drives the system away from equilibrium over time.
The instability appears in $(x, v_x)$- and $(y, v_y)$-space in the form of a distortion between the two streams, leading to the formation of a vortex in the middle.
Initially, the energy of the system remains roughly constant, whereupon the distortion effects an exponential growth in the energy, which then plateaus once the vortex manifests.
Adding collisions to this system yields a similar outcome as in the previous numerical experiments.
Namely, the collisions drive the system towards the stable equilibrium state \eqref{eq:equilibrium_state}, of which the $(x,v_x)$-projection is a single stream along $x$ that is centered at $v_x = 0$; likewise for the $(y,v_y)$-projection.
Therefore, the simulation incorporating collisions should show the suppression of both the distortion as well as the vortex formation between the two streams, which instead move towards one another and fuse in the middle, forming a single stream.

\begin{figure}[p]
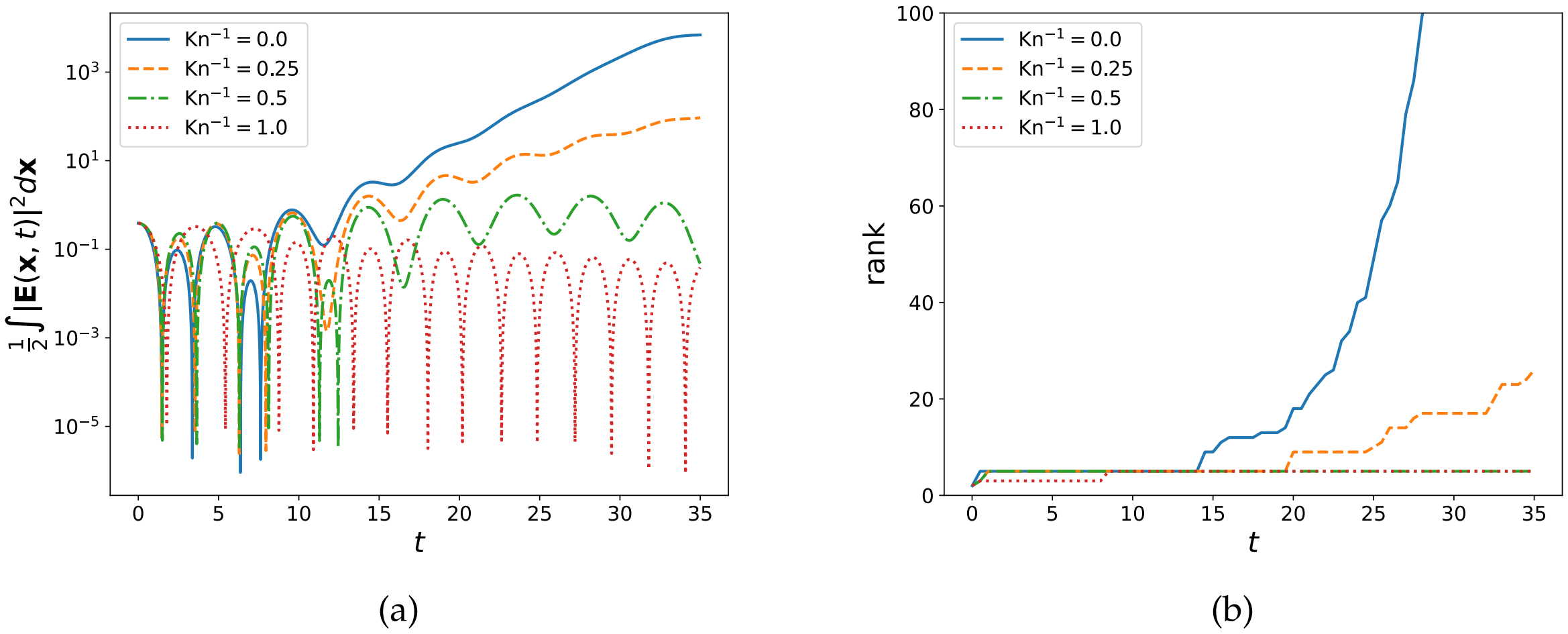

	\begin{subfigure}{0.49\textwidth}
		\includesvg[width=\textwidth]{numerical_experiments/twostream2D_rosbluth_order3_Nx32Nv30_knudsInvs0.0pi-4.0pi_energy}
		\caption{}
		\label{fig:two-stream_energy}
	\end{subfigure}
	\begin{subfigure}{0.49\textwidth}
		\includesvg[width=\textwidth]{numerical_experiments/twostream2D_rosbluth_order3_Nx32Nv30_knudsInvs0.0pi-4.0pi_ranks}
		\caption{}
		\label{fig:two-stream_ranks}
	\end{subfigure}
	\caption{Plots for Experiment 3. (a) Electric energy $\frac{1}{2} \int |\mathbf{E}|^2 \, d\mathbf{x}$ and (b) rank of $f(\mathbf{x},\mathbf{v},t)$ at every 100th timestep for the inverse Knudsen numbers $\mathrm{Kn}^{-1} = 0,\frac{1}{4},\frac{1}{2},1$.}
	\label{fig:two-stream}
\end{figure}

\begin{figure}[p]
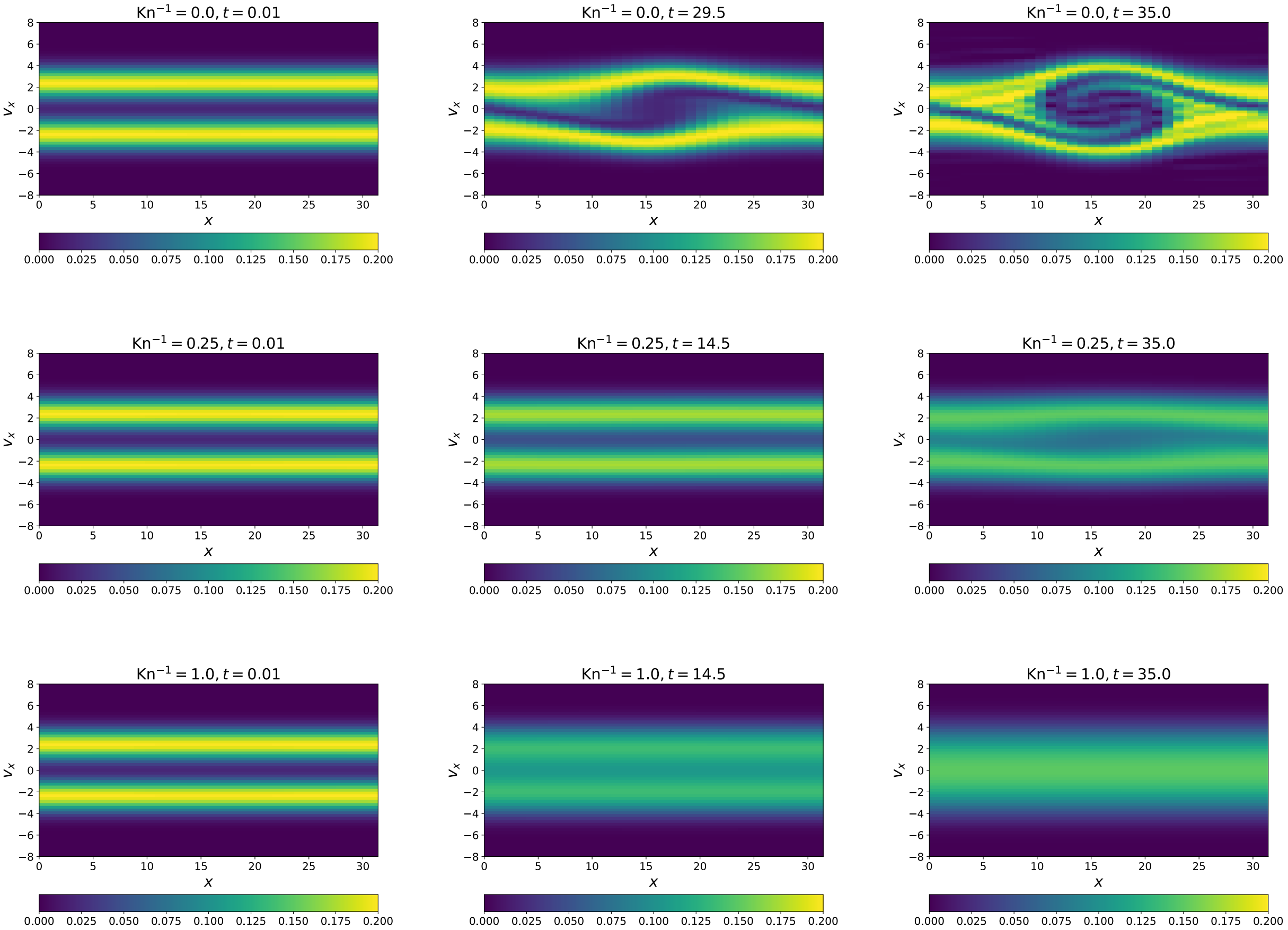

	\centering
	\begin{subfigure}{0.329\textwidth}
		\includesvg[width=\textwidth]{numerical_experiments/twostream2D_rosbluth_order3_Nx32Nv30_knudsInvs0.0pi_t0.01}
	\end{subfigure}
	\begin{subfigure}{0.329\textwidth}
		\includesvg[width=\textwidth]{numerical_experiments/twostream2D_rosbluth_order3_Nx32Nv30_knudsInvs0.0pi_t29.5}
	\end{subfigure}
	\begin{subfigure}{0.329\textwidth}
		\includesvg[width=\textwidth]{numerical_experiments/twostream2D_rosbluth_order3_Nx32Nv30_knudsInvs0.0pi_t35.0}
	\end{subfigure}
	\begin{subfigure}{0.329\textwidth}
		\includesvg[width=\textwidth]{numerical_experiments/twostream2D_rosbluth_order3_Nx32Nv30_knudsInvs1.0pi_t0.01}
	\end{subfigure}
	\begin{subfigure}{0.329\textwidth}
		\includesvg[width=\textwidth]{numerical_experiments/twostream2D_rosbluth_order3_Nx32Nv30_knudsInvs1.0pi_t14.5}
	\end{subfigure}
	\begin{subfigure}{0.329\textwidth}
		\includesvg[width=\textwidth]{numerical_experiments/twostream2D_rosbluth_order3_Nx32Nv30_knudsInvs1.0pi_t35.0}
	\end{subfigure}
	\begin{subfigure}{0.329\textwidth}
		\includesvg[width=\textwidth]{numerical_experiments/twostream2D_rosbluth_order3_Nx32Nv30_knudsInvs4.0pi_t0.01}
	\end{subfigure}
	\begin{subfigure}{0.329\textwidth}
		\includesvg[width=\textwidth]{numerical_experiments/twostream2D_rosbluth_order3_Nx32Nv30_knudsInvs4.0pi_t14.5}
	\end{subfigure}
	\begin{subfigure}{0.329\textwidth}
		\includesvg[width=\textwidth]{numerical_experiments/twostream2D_rosbluth_order3_Nx32Nv30_knudsInvs4.0pi_t35.0}
	\end{subfigure}
	\caption{Plots for Experiment 3. Two-dimensional density plot of the projection of $f(\mathbf{x},\mathbf{v},t)$ onto the $(x,v_x)$-phase space. The instability of this system is illustrated by the formation of a vortex in the center of the phase space. Stronger collisions (higher $\mathrm{Kn}^{-1}$) smoothen out the vortex and drive the system to a stable equilibrium.}
	\label{fig:two-stream-instability}
\end{figure}

Figure \ref{fig:two-stream_energy} shows the evolution of the electric energy $\frac{1}{2} \int |\mathbf{E}(\mathbf{x},t)|^2 \, d\mathbf{x}$ over $t$ for the chosen $\mathrm{Kn}^{-1}$ values.
As $\mathrm{Kn}$ decreases, its inverse increases, which corresponds to an increasing magnitude of the collision term $C$ relative to the transport term driven by the electric field $\mathbf{E}$.
The collisions dampen the exponential increase of the electric energy caused by the perturbation ($\mathrm{Kn}^{-1} = \frac{1}{4}, \frac{1}{2}$), and when they are sufficiently strong ($\mathrm{Kn}^{-1} = 1$), the exponential increase is entirely suppressed and the energy oscillates around a constant value.
These trends are mirrored in the respective solution ranks shown in Figure \ref{fig:two-stream_ranks}: the stronger the effects of collisions, the smoother the distribution function $f$ becomes and hence the lower the rank needed to resolve $f$ up to the chosen tolerance.
Moreover, Figure \ref{fig:two-stream-instability} displays the projection of $f$ onto the $(x,v_x)$-space for the inverse Knudsen numbers $\mathrm{Kn}^{-1} = 0,\frac{1}{4},1$.
In accordance with Figure \ref{fig:two-stream}, the formation of the vortex structure, which is associated with the exponential increase in the electric energy, does not lend itself to a low-rank approximation ($\mathrm{Kn}^{-1} = 0$).
On the other hand, collisions ($\mathrm{Kn}^{-1} = \frac{1}{4},\frac{1}{2},1$) smear out the vortex to a greater extent, which is correlated with a decrease in both the rank of $f$ as well as the rate of change of the electric energy.

\section{Conclusion and outlook} \label{sec:conclusion}
In summary, we have proposed a dynamical low-rank approximation method for the non-linear Vlasov--Poisson--Fokker--Planck equation, where the collision term is expressed in terms of the Rosenbluth potentials of the probability distribution function $f$.
Defined as convolutions of $f$, the Rosenbluth potentials can alternatively be computed by solving auxilary Poisson equations with inhomogeneous Dirichlet boundary conditions (BCs). The presented scheme uses the Galerkin finite element method in $\mathbf{v}$-space, which better lends itself to physical systems that exhibit less regularity, for which fast spectral methods fall short. 
With our method, one can exploit the exclusive $\mathbf{v}$-dependence of the Fokker--Planck collision operator, the low-rank ansatz of $f$, as well as the sparsity arising from an expansion in a B-spline basis of order $k$ to reduce the dominant computational cost from $\mathcal{O}(N_x^{d_{\mathbf{x}}}N_v^{2d_{\mathbf{v}}})$ to $\mathcal{O}(N_v^{d_{\mathbf{v}}}(r^3 + k^{d_{\mathbf{v}}} r^2) + N_x^{d_{\mathbf{x}}} r^3)$ and the dominant storage cost from $\mathcal{O}(N_x^{d_{\mathbf{x}}}N_v^{d_{\mathbf{v}}})$ to $\mathcal{O}(N_v^{d_{\mathbf{v}}}(r^2 + k^{d_{\mathbf{v}}-1}r))$, where $k,r \ll \min\{N_x^{d_{\mathbf{x}}},N_v^{d_{\mathbf{v}}}\}$.
As a proof of concept, we carried out numerical experiments, the results of which justified the validity of our method.

Possible extensions of this work include the following.
Firstly, in order to take full advantage of sparsity, higher-dimensional sparse data structures should be developed that efficiently store and carry out contractions with the higher-dimensional tensors that arise when computing the projected collision term in Section \ref{sec:L-equation_galerkin}.
Secondly, the stiffness of the FP collision operator places a severe CFL restriction on the timestep $\Delta t$, which is to satisfy $\Delta t \sim \mathrm{Kn}(\Delta v)^2$ for explicit methods.
Correspondingly, developing an implicit-explicit (IMEX) time integration scheme for the VPFP system marks another avenue to explore, so that simulations in strong-collision regimes be made feasible.
Thirdly, the BUG integrator (which was considered in this work) does not preserve higher-order moments in general.
Hence, moment-preserving extensions of our method can also be of interest, possibly by adapting the methods introduced in \cite{EINKEMMER2021,EINKEMMER2023}.
Fourthly, the distribution function is a strictly positive function, a property that is in general not satisfied by the corresponding B-spline interpolant.
Therefore, yet another possible extension of our work lies in deriving positivity-preserving schemes, such as those considered in \cite{wen2026}.

\bigskip

\noindent\textbf{Data availability}

The Julia implementation of our algorithm is available under the following link: \\
\url{https://github.com/omarmalik710/dynlowrank\_nonlin-vlas-pois-fokk-planck}

\bigskip
\noindent\textbf{Acknowledgements}

The project received funding from the German Research Foundation (DFG) through project 530709913. 
The numerical experiments were performed on the HPC cluster Elysium of the Ruhr University Bochum, subsidised by the DFG (INST 213/1055-1).

\appendix
\section{Solving tensor linear systems consisting of a single tensor} \label{appendix:tensor_system1}
Let a prohibitively large matrix linear system be given by:
\begin{equation} \label{eq:large_matrix_system}
	\left( U_d \otimes \hdots \otimes U_1 \right) \mathrm{vec}(\mathcal{X}) = \mathrm{vec}(\mathcal{Y}),
\end{equation}
where $\mathcal{X}, \mathcal{Y} \in \mathR^{N_1 \times \hdots \times N_d}$ are $d$-dimensional tensors and $U_m \in \mathR^{N_m \times N_m}$ is an invertible matrix for $m = 1,\hdots,d$.
In the case $N_m = N$ for all $m$, solving \eqref{eq:large_matrix_system} requires a storage cost of $\mathcal{O}(N^{2d})$ for storing the Kronecker product and a computational cost of $\mathcal{O}(N^{3d})$ for solving the matrix system using a direct solver.
An alternative, however, is to rewrite \eqref{eq:large_matrix_system} as a tensor linear system:
\begin{equation} \label{eq:tensor_system}
	\sum_{\ell_1 = 1}^{N_1} \hdots \sum_{\ell_d = 1}^{N_d} (U_1)_{\ell'_1 \ell_1} \hdots (U_d)_{\ell'_d \ell_d} \mathcal{X}_{\ell_1 \hdots \ell_d} = \mathcal{Y}_{\ell'_1 \hdots \ell'_d} \quad \Leftrightarrow{} \quad \mathcal{X} \times_1 U_1 \times_2 \hdots \times_d U_d = \mathcal{Y}
\end{equation}
where $\times_m$ denotes the $m$-mode tensor-matrix product, see \cite{KoldaBader2009} for more details.
Solving the tensor linear system \eqref{eq:tensor_system} can be done by utilizing the properties,
\begin{linenomath}
\begin{align*}
	& \mathcal{X} \times_{m} U = \mathrm{Ten}_m \left( U \mathrm{Mat}_{m}(\mathcal{X}) \right), \\
	& \mathcal{X} \times_{m} U \times_{m} P = \mathcal{X} \times_{m} (P U), \\
	& \mathcal{X} \times_{m} U \times_{n} P = \mathcal{X} \times_{n} P \times_{m} U, \quad m \neq n, \\
	\mathcal{X} \times_{1} U_1 \times_{2} \hdots \times_{d} U_d = \mathrm{Ten}_{m} & \left( U_m \mathrm{Mat}_{m}(\mathcal{X}) \left(U_d \otimes \hdots \otimes U_{m+1} \otimes U_{m-1} \otimes \hdots \otimes U_{1} \right)^{\top} \right), \quad m = 1,\hdots,d,	
\end{align*}
\end{linenomath}
where $U, P \in \mathR^{N_m \times N_m}$ are invertible matrices; $\mathrm{Mat}_m$ denotes the (bijective) $m$-mode matricisation of a tensor; and $\mathrm{Ten}_m$ denotes the $m$-mode tensorisation, defined as the inverse of $\mathrm{Mat}_m$, see \cite{KoldaBader2009} for more details.
More specifically, one can solve \eqref{eq:tensor_system} by successively solving matricised linear systems along each of the $d$ modes and tensorising the intermediate results as described in Algorithm \ref{alg:multilinear_system}.
Morever, let each of the $U_m$ be sparse, such that $U_m$ has $\mathcal{O}(N_m k_m)$ non-zero elements where $k_m \ll N_m$.
Then, in the case $N_m = N$ and $k_m = k$ for all $m$, the storage cost for solving the tensor linear system \eqref{eq:tensor_system} via Algorithm \ref{alg:multilinear_system} is $\mathcal{O}(Nk)$ for storing the 1D matrices, a significant reduction compared to the $\mathcal{O}(N^d k^d)$ storage of the full Kronecker product in \eqref{eq:large_matrix_system}.
With respect to the computational cost, $\mathcal{O}(N^d k)$ operations are required for solving the tensor system via Algorithm \ref{alg:multilinear_system} and $\mathcal{O}(N^d k^d)$ for the prohibitively large Kronecker system, assuming a sparse iterative solver in both cases.

\section{Solving tensor linear systems consisting of a sum of tensors} \label{appendix:tensor_system2}
Instead of \eqref{eq:large_matrix_system}, consider the following large matrix linear system:
\begin{equation} \label{eq:large_matrix_system2}
	\sum_{m=1}^{d} \left( U_d \otimes \hdots \otimes P_m \otimes \hdots \otimes U_1 \right) \mathrm{vec}(\mathcal{X}) = \mathrm{vec}(\mathcal{Y}),
\end{equation}
where $\mathcal{X},\mathcal{Y} \in \mathR^{N_1 \times \hdots \times N_d}$ and $U_m,P_m \in \mathR^{N_m \times N_m}$ are symmetric positive definite matrices for $m = 1,\hdots,d$.
The tensor linear system corresponding to \eqref{eq:large_matrix_system2} reads:
\begin{equation} \label{eq:tensorsystem_symmposdef}
\begin{split}
 	& \sum_{m=1}^{d} \sum_{\ell_1=1}^{N_1} \hdots \sum_{\ell_m=1}^{N_m} \hdots \sum_{\ell_d=1}^{N_d} \mathcal{X}_{\ell_1 \hdots \ell_m \hdots \ell_d} (U_1)_{\ell'_1 \ell_1} \hdots (P_m)_{\ell'_m \ell_m} \hdots (U_d)_{\ell'_d \ell_d} = \mathcal{Y}_{\ell'_1 \hdots \ell'_m \hdots \ell'_d} \\
 	& \hspace{2cm} \Leftrightarrow{} \sum_{m=1}^{d} \mathcal{X} \times_{m} P_m \bigtimes_{n \neq m}^{d} U_n = \mathcal{Y}.
\end{split}
\end{equation}
Then, one can use the CG variant outlined in Algorithm \ref{alg:conjgrad_tensorsys} to solve \eqref{eq:tensorsystem_symmposdef} for $\mathcal{X}$.
Furthermore, let each of the $U_m$ and $P_m$ be sparse, such that $U_m$ and $P_m$ have $\mathcal{O}(N_m k_m)$ non-zero elements, where $k_m \ll N_m$.
In the case $N_m = N$ and $k_m = m$ for all $m$, using Algorithm \ref{alg:conjgrad_tensorsys} and computing sequences of $m$-mode products with sparse $U_m, P_m$ incurs $\mathcal{O}(N^d k n)$ operations, where $n$ denotes the number of CG iterations.
On the other hand, for the matrix CG algorithm applied on the corresponding Kronecker system, one has a computational cost of $\mathcal{O}(N^d k^d n)$.

\section{Computing an $U$-orthonormal basis using the Cholesky factor of $U := U_d \otimes \hdots \otimes U_1$} \label{appendix:U-orthonormal_basis}
Given the $(d+1)$-dimensional tensor $\mathcal{V} \in \mathR^{N_1 \times \hdots \times N_d \times r}$ and symmetric positive definite matrices $U_{m} \in \mathR^{N_m \times N_m}$ for $m = 1,\hdots,d$, one seeks to compute $\Tilde{\mathcal{V}} \in \mathR^{N_1 \times \hdots \times N_d \times r}$ such that,
\begin{equation}
	\mathrm{Mat}_{d+1}(\Tilde{\mathcal{V}}) (U_d \otimes \hdots \otimes U_1) \mathrm{Mat}_{d+1}(\Tilde{\mathcal{V}})^{\top} = I_r,
\end{equation}
where $I_r$ is the identity matrix of size $r$.
Since the matrices $U_m \in \mathR^{N_m \times N_m}$ is symmetric positive definite, their Cholesky decompositions $U_m = \mathsf{L}_m \mathsf{L}_m^{\top}$ with $\mathsf{L}_m \in \mathR^{N_m \times N_m}$ exist.
It follows that the Cholesky factor of the Kronecker product $U_d \otimes \hdots \otimes U_1 \in \mathR^{N^{*} \times N^{*}}$, where $N^{*} := \prod_{m=1}^d N_m$, also exists, and is equal to $\mathsf{L}_d \otimes \hdots \otimes \mathsf{L}_1$.
Hence, it can be shown that such a $\Tilde{\mathcal{V}}$ can be computed from $\mathcal{V}$ by using the $\mathsf{L}_m$ according to Algorithm \ref{alg:U-orthonormal_basis}.
Furthermore, let each of the $U_m$ be sparse and banded with bandwith $k_m$, such that each $U_m$ has $\mathcal{O}(N_m k_m)$ non-zero elements, where $k_m \ll N_m$.
Then, it can be shown that the Cholesky factor $\mathsf{L}_m$ of $U_m$ is sparse and banded with bandwidth $k_m$.
In the case $N_m = N$ and $k_m = k$ for all $m$, the computational costs for computing $\Tilde{\mathcal{V}}$ according to Algorithm \ref{alg:U-orthonormal_basis} ---using $m$-mode products, a thin QR decomposition, and a sparse iterative solver--- are $\mathcal{O}(N^d (r^2 + k r))$.

\begin{algorithm}[p]
\KwData{$d$-dimensional tensor $\mathcal{Y} \in \mathR^{N_1 \times \hdots \times N_d}$, invertible matrices $U_m \in \mathR^{N_m \times N_m}$ for $m = 1,\hdots,d$}
\KwResult{$d$-dimensional tensor $\mathcal{X} \in \mathR^{N_1 \times \hdots \times N_d}$ such that $\mathcal{X} \bigtimes_{m=1}^d U_m = \mathcal{Y}$}

Set $\mathcal{X}_0 = \mathcal{Y}$ \\
\For{$m = 1,\hdots, d$}{
	Compute the $m$-mode matricisation $Y_m = \mathrm{Mat}_m(\mathcal{X}_{m-1})$ \\
	Solve the matrix linear system $U_m X_m = Y_m$ for $X_m$ using a suitable solver \\
	Set $\mathcal{X}_m = \mathrm{Ten}_m(X_m)$
}
Set $\mathcal{X} = \mathcal{X}_d$ \\
Return $\mathcal{X}$
\caption{Solving a tensor linear system of equations.}
\label{alg:multilinear_system}
\end{algorithm}
\begin{algorithm}
\KwData{$d$-dimensional tensors $\mathcal{X}, \mathcal{Y} \in \mathR^{N_1 \times \hdots \times N_d}$; symmetric positive definite matrices $U_m, P_m \in \mathR^{N_m \times N_m}$ for $m = 1,\hdots,d$; max number of iterations $\mathrm{maxiters}$; tolerance value $\mathrm{tol}$}
\KwResult{$d$-dimensional tensor $\mathcal{X}_k \in \mathR^{N_1 \times \hdots \times N_d}$ after $k$ iterations such that $\sum_{m=1}^{d} \mathcal{X} \times_{m} P \bigtimes_{n \neq m}^{d} U \approx \mathcal{Y}$}

Define the operator $\mathcal{A}(\mathcal{Z}) = \sum_{m=1}^{d} \mathcal{Z} \times_{m} P \bigtimes_{n \neq m}^{d} U$ for $\mathcal{Z} \in \mathR^{N_1 \times \hdots \times N_d}$ \\
Set $\mathcal{X}_0 = \mathcal{X}$, $\mathcal{P}_0 = 0 \in \mathR^{N_1 \times \hdots \times N_d}$, $\beta_0 = 0 \in \mathR$ \\
Compute $\mathcal{R}_0 = \mathcal{Y} - \mathcal{A}(\mathcal{X}_0)$ \\
\For{$k = 1,\hdots,\mathrm{maxiters}$}{
	Compute $\mathcal{P}_k = \mathcal{R}_{k-1} + \beta_{k-1} \mathcal{P}_{k-1}$ \\
	Compute $\alpha_k = \frac{\left< \mathcal{R}_{k-1}, \mathcal{R}_{k-1} \right>}{\left< \mathcal{P}_k,\mathcal{A} (\mathcal{P}_k) \right>}$ \\
	Compute $\mathcal{X}_{k} = \mathcal{X}_{k-1} + \alpha_k \mathcal{P}_k$ \\
	Compute $\mathcal{R}_k = \mathcal{R}_{k-1} - \alpha_{k} \mathcal{A}(\mathcal{P}_{k})$ \\
	\If{$\sqrt{\left< \mathcal{R}_k, \mathcal{A}(\mathcal{R}_k) \right>} < \mathrm{tol}$}{
		break
	}
	Compute $\beta_k = \frac{\left< \mathcal{R}_k, \mathcal{R}_k \right>}{\left< \mathcal{R}_{k-1}, \mathcal{R}_{k-1} \right>}$
}
Return $\mathcal{X}_k$
\caption{Conjugate gradient method for tensor linear systems.}
\label{alg:conjgrad_tensorsys}
\end{algorithm}
\begin{algorithm}
\KwData{$(d+1)$-dimensional tensor $\mathcal{V} \in \mathR^{N_1 \times \hdots \times N_d \times r}$, symmetric positive definite $U_m \in \mathR^{N_m \times N_m}$, and the Cholesky factors $\mathsf{L}_m \in \mathR^{N_m \times N_m}$ such that $U_m = \mathsf{L}_m \mathsf{L}_m^{\top}$ for $m = 1,\hdots,d$}
\KwResult{$(d+1)$-dimensional tensor $\Tilde{\mathcal{V}} \in \mathR^{N_1 \times \hdots \times N_d \times r}$ such that $\mathrm{Mat}_{d+1}(\Tilde{\mathcal{V}}) (U_d \otimes \hdots \otimes U_1) \mathrm{Mat}_{d+1}(\Tilde{\mathcal{V}})^{\top} = I_r \in \mathR^{r \times r}$}

Compute $\mathcal{W} := \mathcal{V} \times_1 \mathsf{L}_1^{\top} \times_2 \hdots \times_d \mathsf{L}_d^{\top} \in \mathR^{N_1 \times \hdots \times N_d \times r}$ as a sequence of $m$-mode products \\
Set $\mathsf{W} := \mathrm{Mat}_{d+1}(\mathcal{W})^{\top} \in \mathR^{N^{*} \times r}$, where $N^{*} := \prod_{m=1}^{d} N_m$ \\
Compute $\mathsf{Q} \in \mathR^{N^{*} \times r}$ as the orthonormal part of the QR decomposition $\mathsf{W} = \mathsf{Q} \mathsf{R}$ \\
Compute $\Tilde{\mathcal{V}} \in \mathR^{N_1 \times \hdots N_d \times r}$ by solving the tensor linear system $\Tilde{\mathcal{V}} \times_1 \mathsf{L}_1^{\top} \times_2 \hdots \times_d \mathsf{L}_d^{\top} = \mathrm{Ten}_{d+1}(\mathsf{Q}^{\top})$ using Algorithm \ref{alg:multilinear_system} \\
Return $\Tilde{\mathcal{V}}$
\caption{Computing an $U$-orthonormal basis using the Cholesky factor of $U := U_d \otimes \hdots \otimes U_1$.}
\label{alg:U-orthonormal_basis}
\end{algorithm}

\printbibliography

@Article{CerutiLubich2022,
	author={Ceruti, Gianluca
		and Lubich, Christian},
	title={{An Unconventional Robust Integrator for Dynamical Low-Rank Approximation}},
	journal={BIT Numerical Mathematics},
	year={2022},
	month={Mar},
	day={01},
	volume={62},
	number={1},
	pages={23-44},
	issn={1572-9125},
	doi={10.1007/s10543-021-00873-0},
}

@Article{Ceruti2022,
	author={Ceruti, Gianluca
		and Kusch, Jonas
			and Lubich, Christian},
	title={{A Rank-Adaptive Robust Integrator for Dynamical Low-Rank Approximation}},
	journal={BIT Numerical Mathematics},
	year={2022},
	month={Dec},
	day={01},
	volume={62},
	number={4},
	pages={1149-1174},
	issn={1572-9125},
	doi={10.1007/s10543-021-00907-7},
}

@article{Einkemmer2018,
	author = {Einkemmer, Lukas and Lubich, Christian},
	title = {{A Low-Rank Projector-Splitting Integrator for the Vlasov--Poisson Equation}},
	journal = {SIAM Journal on Scientific Computing},
	volume = {40},
	number = {5},
	pages = {B1330-B1360},
	year = {2018},
	doi = {10.1137/18M116383X}
}

@article{Koch2007,
	author = { Koch, Othmar and  Lubich, Christian},
	title = {{Dynamical Low‐Rank Approximation}},
	journal = {SIAM Journal on Matrix Analysis and Applications},
	volume = {29},
	number = {2},
	pages = {434-454},
	year = {2007},
	doi = {10.1137/050639703}
}

@book{Balescu1997,
title = {{Statistical Dynamics: Matter Out of Equilibrium}},
year = {1997},
publisher = {Imperial College Press},
author = {Radu Balescu},
location = {London},
pages = {50},
}

@article{KoldaBader2009,
author = {Kolda, Tamara G. and Bader, Brett W.},
title = {{Tensor Decompositions and Applications}},
journal = {SIAM Review},
volume = {51},
number = {3},
pages = {455-500},
year = {2009},
doi = {10.1137/07070111X}
}

@book{deboor,
  address = {New York},
  author = {d. Boor, Carl},
  publisher = {Springer Verlag},
  title = {{A Practical Guide to Splines}},
  year = 1978
}

@article{pareschi2000,
title = {{Fast Spectral Methods for the Fokker--Planck--Landau Collision Operator}},
journal = {Journal of Computational Physics},
volume = {165},
number = {1},
pages = {216-236},
year = {2000},
issn = {0021-9991},
doi = {https://doi.org/10.1006/jcph.2000.6612},
author = {L. Pareschi and G. Russo and G. Toscani}
}

@article{HARDMAN2025,
title = {{A Higher-Order Finite-Element Implementation of the Nonlinear Fokker--Planck Collision Operator for Charged Particle Collisions in a Low Density Plasma}},
journal = {Computer Physics Communications},
volume = {314},
pages = {109675},
year = {2025},
issn = {0010-4655},
doi = {https://doi.org/10.1016/j.cpc.2025.109675},
author = {M.R. Hardman and M. Abazorius and J. Omotani and M. Barnes and S.L. Newton and J.W.S. Cook and P.E. Farrell and F.I. Parra}
}

@article{HIRVIJOKI2015,
author = {E. Hirvijoki and J. Candy and E. Belli and O. Embréus},
title = {{The Gaussian Radial Basis Function Method for Plasma Kinetic Theory}},
journal = {Physics Letters A},
volume = {379},
number = {42},
pages = {2735-2739},
year = {2015},
issn = {0375-9601},
doi = {https://doi.org/10.1016/j.physleta.2015.08.010}
}

@article{Rosenbluth1957,
  title = {{Fokker--Planck Equation for an Inverse-Square Force}},
  author = {Rosenbluth, Marshall N. and MacDonald, William M. and Judd, David L.},
  journal = {Phys. Rev.},
  volume = {107},
  issue = {1},
  pages = {1--6},
  numpages = {0},
  year = {1957},
  month = {Jul},
  publisher = {American Physical Society},
  doi = {10.1103/PhysRev.107.1},
}

@article{EINKEMMER2025,
title = {{Asymptotic-Preserving Dynamical Low-Rank Method for the Stiff Nonlinear Boltzmann Equation}},
journal = {Journal of Computational Physics},
volume = {538},
pages = {114112},
year = {2025},
issn = {0021-9991},
doi = {https://doi.org/10.1016/j.jcp.2025.114112},
author = {Lukas Einkemmer and Jingwei Hu and Shiheng Zhang}
}

@article{HuWang2022,
author = {Hu, Jingwei and Wang, Yubo},
title = {{An Adaptive Dynamical Low Rank Method for the Nonlinear Boltzmann Equation}},
year = {2022},
issue_date = {Aug 2022},
publisher = {Plenum Press},
address = {USA},
volume = {92},
number = {2},
issn = {0885-7474},
doi = {10.1007/s10915-022-01934-4},
journal = {J. Sci. Comput.},
month = aug,
numpages = {24}
}

@article{Dimarco2015, title={{Numerical Methods for Plasma Physics in Collisional Regimes}}, volume={81}, DOI={10.1017/S0022377814000762}, number={1}, journal={Journal of Plasma Physics}, author={Dimarco, G. and Li, Q. and Pareschi, L. and Yan, B.}, year={2015}, pages={305810106}}

@article{COUGHLIN2022,
title = {{Efficient Dynamical Low-Rank Approximation for the Vlasov--Ampère--Fokker--Planck System}},
journal = {Journal of Computational Physics},
volume = {470},
pages = {111590},
year = {2022},
issn = {0021-9991},
doi = {https://doi.org/10.1016/j.jcp.2022.111590},
author = {Jack Coughlin and Jingwei Hu}
}

@article{EINKEMMER2021,
title = {{A Mass, Momentum, and Energy Conservative Dynamical Low-Rank Scheme for the Vlasov Equation}},
journal = {Journal of Computational Physics},
volume = {443},
pages = {110495},
year = {2021},
issn = {0021-9991},
doi = {https://doi.org/10.1016/j.jcp.2021.110495},
author = {Lukas Einkemmer and Ilon Joseph}
}

@article{EINKEMMER2023,
title = {{A Robust and Conservative Dynamical Low-Rank Algorithm}},
journal = {Journal of Computational Physics},
volume = {484},
pages = {112060},
year = {2023},
issn = {0021-9991},
doi = {https://doi.org/10.1016/j.jcp.2023.112060},
author = {Lukas Einkemmer and Alexander Ostermann and Carmela Scalone}
}

@ARTICLE{Uschmajew2024,
  title    = {{Dynamical Low-Rank Approximation of the Vlasov--Poisson
              Equation with Piecewise Linear Spatial Boundary}},
  author   = "Uschmajew, Andr{\'e} and Zeiser, Andreas",
  journal  = "BIT Numerical Mathematics",
  volume   =  64,
  number   =  2,
  pages    = "19",
  month    =  apr,
  year     =  2024
}

@book{Farin2002,
    author = {Farin, G. and Hoschek, J. and Kim, M.-S.},
    title = {{Handbook of Computer Aided Geometric Design}},
    year = {2002},
    isbn = {0444511040},
    publisher = {North Holland \& IFIP},
    edition = {1st}
    }

@software{Polanco2021,
author = {Polanco, Juan Ignacio},
doi = {10.5281/zenodo.5150350},
license = {MIT},
month = jul,
title = {{BSplineKit.jl: a collection of B-spline tools in Julia}},
url = {https://github.com/jipolanco/BSplineKit.jl},
version = {0.8.0},
year = {2021}
}

@article{EINKEMMERKORMANN2025,
title = {{A Review of Low-Rank Methods for Time-Dependent Kinetic Simulations}},
journal = {Journal of Computational Physics},
volume = {538},
pages = {114191},
year = {2025},
issn = {0021-9991},
doi = {https://doi.org/10.1016/j.jcp.2025.114191},
author = {Lukas Einkemmer and Katharina Kormann and Jonas Kusch and Ryan G. McClarren and Jing-Mei Qiu}
}

@article{KuschStammer2023,
	author = {{Kusch, Jonas} and {Stammer, Pia}},
	title = {{A Robust Collision Source Method for Rank Adaptive Dynamical Low-Rank Approximation in Radiation Therapy}},
	DOI= "10.1051/m2an/2022090",
	journal = {ESAIM: M2AN},
	year = 2023,
	volume = 57,
	number = 2,
	pages = "865-891",
}

@article{EINKEMMERHUYING2021,
author = {Einkemmer, Lukas and Hu, Jingwei and Ying, Lexing},
title = {{An Efficient Dynamical Low-Rank Algorithm for the Boltzmann-BGK Equation Close to the Compressible Viscous Flow Regime}},
journal = {SIAM Journal on Scientific Computing},
volume = {43},
number = {5},
pages = {B1057-B1080},
year = {2021},
doi = {10.1137/21M1392772}
}

@article{losilla2012,
    author = {Losilla, S. A. and Sundholm, D.},
    title = {{A Divide and Conquer Real-Space Approach for All-Electron Molecular Electrostatic Potentials and Interaction Energies}},
    journal = {The Journal of Chemical Physics},
    volume = {136},
    number = {21},
    pages = {214104},
    year = {2012},
    month = {06},
    issn = {0021-9606},
    doi = {10.1063/1.4721386},
}

@article{BERTOGLIO2012,
title = {{Low-Rank Quadrature-Based Tensor Approximation of the Galerkin Projected Newton/Yukawa Kernels}},
journal = {Computer Physics Communications},
volume = {183},
number = {4},
pages = {904-912},
year = {2012},
issn = {0010-4655},
doi = {https://doi.org/10.1016/j.cpc.2011.12.016},
author = {Cristóbal Bertoglio and Boris N. Khoromskij}
}

@article{FILBET2002,
title = {{A Numerical Method for the Accurate Solution of the Fokker--Planck--Landau Equation in the Nonhomogeneous Case}},
journal = {Journal of Computational Physics},
volume = {179},
number = {1},
pages = {1-26},
year = {2002},
issn = {0021-9991},
doi = {https://doi.org/10.1006/jcph.2002.7010},
author = {Francis Filbet and Lorenzo Pareschi}
}

@article{Uschmajew2025,
  title    = {{Discontinuous Galerkin Discretization of Conservative Dynamical Low-Rank Approximation Schemes for the Vlasov--Poisson Equation}},
  author   = "Uschmajew, Andr{\'e} and Zeiser, Andreas",
  journal  = "BIT Numerical Mathematics",
  volume   =  65,
  number   =  4,
  pages    = "43",
  month    =  oct,
  year     =  2025
}

@unpublished{zhang2026,
      title={{A Separable and Asymptotic-Preserving Dynamical Low-Rank Method for the Vlasov--Poisson--Fokker--Planck system}}, 
      author={Shiheng Zhang and Jingwei Hu},
      year={2026},
      eprint={2601.11900},
      archivePrefix={arXiv},
      primaryClass={math.NA},
}

@unpublished{wang2026,
      title={{Implicit Dynamical Tensor Train Approximation for Kinetic Equations with Stiff Fokker--Planck Collisions}}, 
      author={Geshuo Wang and Jingwei Hu},
      year={2026},
      eprint={2605.15382},
      archivePrefix={arXiv},
      primaryClass={math.NA},
}

@unpublished{wen2026,
      title={{Positivity-Preserving Dynamical Low-Rank Methods for the Vlasov Equation}}, 
      author={Katharina Kormann and Murtazo Nazarov and Junjie Wen},
      year={2026},
      eprint={2606.31662},
      archivePrefix={arXiv},
      primaryClass={math.NA},
}

@article{FFTW05,
  author = 	 {Frigo, Matteo and Johnson, Steven~G.},
  title = 	 {{The Design and Implementation of FFTW3}},
  journal = 	 {Proceedings of the IEEE},
  year = 	 2005,
  volume =	 93,
  number =	 2,
  pages =	 {216--231},
  note =	 {Special issue on ``Program Generation, Optimization, and Platform Adaptation''}
}

@article{ChenEtAl2008,
author = {Chen, Yanqing and Davis, Timothy A. and Hager, William W. and Rajamanickam, Sivasankaran},
title = {{Algorithm 887: CHOLMOD, Supernodal Sparse Cholesky Factorization and Update/Downdate}},
year = {2008},
issue_date = {October 2008},
publisher = {Association for Computing Machinery},
address = {New York, NY, USA},
volume = {35},
number = {3},
issn = {0098-3500},
doi = {10.1145/1391989.1391995},
journal = {ACM Trans. Math. Softw.},
month = oct,
articleno = {22},
numpages = {14}
}

@software{TensorOperations,
	author  = {Devos, Lukas and Van Damme, Maarten and Haegeman, Jutho  and contributors},
	title   = {TensorOperations.jl},
	url     = {https://github.com/Jutho/TensorOperations.jl},
	version = {v4.0.7},
	doi		= {10.5281/zenodo.3245496},
	year    = {2023},
	month   = {10}
}

@article{LenardBernstein1958,
  title = {{Plasma Oscillations with Diffusion in Velocity Space}},
  author = {Lenard, A. and Bernstein, Ira B.},
  journal = {Phys. Rev.},
  volume = {112},
  issue = {5},
  pages = {1456--1459},
  numpages = {0},
  year = {1958},
  month = {Dec},
  publisher = {American Physical Society},
  doi = {10.1103/PhysRev.112.1456},
}

@article{Dougherty1964,
    author = {Dougherty, J. P.},
    title = {{Model Fokker--Planck Equation for a Plasma and its Solution}},
    journal = {The Physics of Fluids},
    volume = {7},
    number = {11},
    pages = {1788-1799},
    year = {1964},
    month = {11},
    issn = {0031-9171},
    doi = {10.1063/1.2746779},
}

@article{Belaouar2009,
author={Belaouar, R.
and Crouseilles, N.
and Degond, P.
and Sonnendr{\"u}cker, E.},
title={{An Asymptotically Stable Semi-Lagrangian Scheme in the Quasi-Neutral Limit}},
journal={Journal of Scientific Computing},
year={2009},
month={Dec},
day={01},
volume={41},
number={3},
pages={341-365},
issn={1573-7691},
doi={10.1007/s10915-009-9302-4},
}

@article{Zhang2021,
title = {{Developing Iterative Algorithms to Solve Sylvester Tensor Equations}},
journal = {Applied Mathematics and Computation},
volume = {409},
pages = {126403},
year = {2021},
issn = {0096-3003},
doi = {https://doi.org/10.1016/j.amc.2021.126403},
author = {Xin-Fang Zhang and Qing-Wen Wang},
}

@article{Shanker2007,
title = {{Accelerated Cartesian Expansions -- A Fast Method for Computing of Potentials of the Form $R^{-\nu}$ for all Real $\nu$}},
journal = {Journal of Computational Physics},
volume = {226},
number = {1},
pages = {732-753},
year = {2007},
issn = {0021-9991},
doi = {https://doi.org/10.1016/j.jcp.2007.04.033},
author = {B. Shanker and H. Huang},
}

@book{Pert2021,
  title     = {{Foundations of Plasma Physics for Physicists and Mathematicians}},
  author    = {Pert, Geoffrey J.},
  year      = {2021},
  publisher = {John Wiley \& Sons},
  isbn      = {9781119774259},
  url       = {https://onlinelibrary.wiley.com/doi/book/10.1002/9781119774297}
}

@article{hirschman1976,
    author = {Hirshman, S. P. and Sigmar, D. J.},
    title = {{Approximate Fokker--Planck Collision Operator for Transport Theory Applications}},
    journal = {The Physics of Fluids},
    volume = {19},
    number = {10},
    pages = {1532-1540},
    year = {1976},
    month = {10},
    issn = {0031-9171},
    doi = {10.1063/1.861356},
    url = {https://doi.org/10.1063/1.861356},
    eprint = {https://pubs.aip.org/aip/pfl/article-pdf/19/10/1532/12443403/1532_1_online.pdf},
}

@article{Francisquez2020,
doi = {10.1088/1741-4326/aba0c9},
url = {https://doi.org/10.1088/1741-4326/aba0c9},
year = {2020},
month = {aug},
publisher = {IOP Publishing},
volume = {60},
number = {9},
pages = {096021},
author = {Francisquez, M. and Bernard, T.N. and Mandell, N.R. and Hammett, G.W. and Hakim, A.},
title = {{Conservative Discontinuous Galerkin Scheme of a Gyro-Averaged Dougherty Collision Operator}},
journal = {Nuclear Fusion}
}

@article{Ulbl2023,
 title={{Collision Models for Gyrokinetic Simulations of Edge Turbulence in Fusion Plasmas}},
 abstractNote={The performance of future magnetic confinement fusion power plants depends heavily on the turbulence-influenced quality of plasma confinement and heat exhaust. This work presents a physics extension of the GENE-X code, adding collisions and enabling realistic turbulence simulations in edge plasmas. The construction of a conservative discretization and the verification in conservation and relaxation tests is presented. Collisional gyrokinetic simulations are validated against the TCV tokamak.},
 author={Ulbl, Philipp and Technische Universität München (Germany). TUM School of Computation, Information and Technology},
 year={2023},
 month={Nov}}

@article{Landau1936,
    author = "Landau, Lev Davidovich",
    editor = "ter Haar, D.",
    title = {{The Transport Equation in the Case of Coulomb Interactions}},
    doi = "10.1016/b978-0-08-010586-4.50029-8",
    journal = "Phys. Z. Sowjetunion",
    volume = "10",
    year = "1936"
}
\end{document}